\documentclass[aap]{imsart_changed}

\startlocaldefs
\RequirePackage{amsmath,amsfonts,amssymb,amsthm,mathtools}
\RequirePackage[authoryear]{natbib}
\RequirePackage{enumitem,mathrsfs,microtype}
\RequirePackage{xcolor}
\RequirePackage[colorlinks,citecolor=blue,urlcolor=blue]{hyperref}
\theoremstyle{plain}

\newtheorem{theorem}{Theorem}[section]
\newtheorem{lemma}[theorem]{Lemma}
\newtheorem{corollary}[theorem]{Corollary}
\newtheorem{proposition}[theorem]{Proposition}
\theoremstyle{definition}
\newtheorem{assumption}{Assumption}[section]
\newtheorem{remark}{Remark}
\newtheorem{example}[theorem]{Example}
\newcommand{\PP}{\mathbb P}
\newcommand{\EE}{\mathbb E}
\newcommand{\RR}{\mathbb R}
\newcommand{\II}{\mathbf 1}
\newcommand{\cA}{\mathcal A}
\newcommand{\cB}{\mathcal B}
\newcommand{\cK}{\mathcal K}
\newcommand{\cN}{\mathcal N}
\newcommand{\cR}{\mathcal R}
\newcommand{\cU}{\mathcal U}
\DeclareMathOperator{\Var}{Var}
\DeclareMathOperator{\Cov}{Cov}
\DeclareMathOperator{\Leb}{Leb}
\DeclareMathOperator*{\argmax}{arg\,max}
\newcommand{\one}{\mathbf1}
\endlocaldefs
\begin{document}
	
\begin{frontmatter}
\title{Near-Optimal Clusters in Dependent Gaussian Vectors}
\runtitle{Near-Optimal Gaussian Clusters}
\runauthor{S. Shen}
\begin{aug}
\author{\fnms{Shuting}~\snm{Shen}\ead[label=e1]{shuting\_shen@nus.edu.sg}}

\address{Department of Statistics and Data Science, National University of Singapore\printead[presep={,\ }]{e1}}

\end{aug}

\begin{abstract}
We study near-optimal clusters in dependent Gaussian vectors \(X\), namely, the event \(X_{(1)}-X_{(k)}\le\eta\) that at least \(k\) coordinates lie within \(\eta\) of the maximum. We establish two anti-concentration inequalities, both of which allow the covariance matrix of \(X\) to be singular. If the regression coefficient of \(X_i\) on \(X_j\) is less than one for every \(i\ne j\), we show that \(\sup_{t\in\RR}\PP(|X_{(1)}-X_{(k)}-t|\le\eta)\) is bounded linearly in \(\eta\), uniformly in \(k\). At \(t=0\), we obtain under separate assumptions an upper bound of order \(\eta^r\), where \(r \le k-1\) is the cardinality of a subset of the \(k-1\) larger coordinates whose covariance matrix is nonsingular conditional on the coordinate attaining \(X_{(k)}\). We give sufficient conditions for the second inequality based on either sign restrictions on the regression coefficients or a Cameron--Martin comparison for singular Gaussian measures. We illustrate the general theorem by applying it to two concrete settings, obtaining the exponent \(k-1\) in both. In each application, we assume that every \(k\times k\) principal submatrix of the covariance matrix is nonsingular. The first setting requires nonpositive off-diagonal covariances, as in Gaussian approximations to product-multinomial frequencies. The second imposes an upper bound on the sums of regression coefficients and includes least-squares residuals in linear models with independent Gaussian errors of common variance and sufficiently small leverages.
\end{abstract}


\end{frontmatter}
\section{Introduction}
Selecting the best of several alternatives on the basis of noisy scores is a basic task in statistics and stochastic optimization. When the highest score is well separated from the others, the selected alternative can be certified as the best \citep{hung2019rank}. However, when several scores lie within a small margin of it, a small perturbation of the scores can change the selection, and the highest score tends to overstate the performance of the selected alternative \citep{zrnic2025winner}. Many procedures therefore work with the set of near-optimal alternatives, those whose scores are within a prescribed tolerance of the highest one. For the sample means of several populations, this is the set retained by the subset selection rule of \citet{gupta1965multiple}, and its expected size is the classical measure of the efficiency of that rule. In these problems, the scores are usually empirical averages whose fluctuations about their population values are asymptotically Gaussian and generally dependent. Exact linear constraints on the scores, such as the requirement that frequencies sum to one or that residuals be orthogonal to the model space, make the limiting covariance matrix singular.

In light of this, we study in this paper how many coordinates of a dependent Gaussian vector lie close to its maximum. Let \(X=(X_1,\ldots,X_p)^\top\) be a Gaussian random vector with means \(\mu_j=\EE X_j\) and a possibly singular covariance matrix \(\Sigma=(\sigma_{ij})\), where \(\sigma_{ij}=\Cov(X_i,X_j)\) and \(\sigma_j^2:=\sigma_{jj}>0\) for every \(j\). Let \(X_{(1)}\ge\cdots\ge X_{(p)}\) denote the order statistics of \(X\) in descending order. For a tolerance \(\eta>0\), the \emph{near-optimal set}
\[
    \cN_\eta:=\{j:X_j\ge X_{(1)}-\eta\}
\]
consists of the indices of the coordinates that lie within \(\eta\) of the maximum. This set measures the stability of the maximizer of \(X\). Namely, it consists of all potential maximizers when each coordinate is perturbed by at most \(\eta/2\) in absolute value, that is,
\[
    \cN_\eta=\bigcup_{e\in\RR^p\,:\,\max_j|e_j|\le\eta/2}\ \argmax_{j}\,(X_j+e_j).
\]
Moreover, the event that the near-optimal set contains at least \(k\) elements admits the equivalent representation
\begin{equation}
\label{eq:intro-gap-identity}
    \{|\cN_\eta|\ge k\}=\{X_{(1)}-X_{(k)}\le\eta\},
    \qquad 2\le k\le p.
\end{equation}
Hence, studying the size of the near-optimal set is equivalent to studying the lower tails of the gaps between the maximum and the remaining order statistics. 

The event in \eqref{eq:intro-gap-identity} concerns an interval with left endpoint zero. We also study the probability that the gap lies in an arbitrary interval of a given length. For a real random variable \(\xi\), the L\'evy concentration function \citep{levy1954}
\[\varepsilon\mapsto\sup_{t\in\RR}\PP(|\xi-t|\le\varepsilon)\]
is the largest probability that the law of \(\xi\) assigns to an interval of length \(2\varepsilon\), and an anti-concentration inequality is an upper bound on this probability. When the random variable under consideration is the maximum of a Gaussian vector with arbitrary means and covariances, Nazarov's inequality \citep{nazarov2003maximal,klivans2008gaussurf,CHERNOZHUKOV20163632,cck2017aop} gives
\[
    \sup_{t\in\RR}\PP(|X_{(1)}-t|\le\varepsilon)
    \le\frac{2\varepsilon}{\min_j\sigma_j}\bigl(\sqrt{2\log p}+2\bigr).
\]
\citet{Chernozhukov2013ComparisonAA} remove the explicit dependence on the dimension: if \(X\) is centered and \(\sigma_j=\sigma\) for all \(j\), then
\[
    \sup_{t\in\RR}\PP(|X_{(1)}-t|\le\varepsilon)
    \le\frac{4\varepsilon}{\sigma}\Bigl\{\EE\max_j\frac{X_j}{\sigma}+1\Bigr\},
\]
and a similar bound with an additional term of order \(\sqrt{\log(1/\varepsilon)}\) holds when the variances differ. \citet{confidencebands2014aos} prove the same bound for suprema of separable Gaussian processes. \citet{Deng2017BeyondGA} replace \(\min_j\sigma_j\) by a function of the ordered standard deviations, and \citet{Kuchibhotla2021cltimp} and \citet{Giessing2023AnticoncentrationOS} give further dimension-free bounds in terms of the expectation or the variance of the maximum, the latter with matching lower bounds. Beyond the Gaussian maximum, anti-concentration inequalities are available for polynomials of Gaussian vectors \citep{carbery2001distributional} and for maxima of dependent non-Gaussian variables \citep{cattaneo2025sharp}.

Anti-concentration inequalities allow one to translate bounds on the Gaussian approximation error for smooth functions of a maximum into bounds on the Kolmogorov distance between the maximum and its Gaussian counterpart. Indeed, in approximating the indicator of \((-\infty,t]\) from above and below by smooth functions, the L\'evy concentration function of the Gaussian maximum controls the resulting smoothing error uniformly in \(t\). Anti-concentration is thus a key ingredient in central limit theorems and bootstrap approximations for maxima of sums of high-dimensional random vectors \citep{cck2013aos,cck2017aop}. Subsequent work has improved the dependence of the approximation rates on the dimension and sample size \citep{koike2021notesdimdep,Kuchibhotla2021cltimp,lopes2022mbsqrtn,cck2022improvedbootstrap} and established near-parametric rates under weak variance decay \citep{lopes2020decayclt}. Of particular interest, \citet{Deng2017BeyondGA} develop anti-concentration inequalities for maxima of sums of independent random vectors that allow for bootstrap approximation without requiring the validity of a Gaussian approximation. Related arguments have been developed for martingales \citep{belloni2018high}, spatial data \citep{kato2023wildbtstrp}, suprema of empirical processes \citep{CHERNOZHUKOV20163632}, and spectral statistics of random matrices \citep{zhou2018gaussiancomprandmat,yao2023bsteigen,lopes2024improved}.

In statistical inference, anti-concentration inequalities control the effect of approximation errors in critical values on coverage and rejection probabilities. In particular, \citet{confidencebands2014aos} show that an anti-concentration property of the supremum of the approximating Gaussian process suffices to dispense with the classical requirement of an extreme value limit in the construction of uniform confidence bands. Further applications include confidence bands in nonparametric and functional data analysis \citep{kato2018cbdecon,kato2019cbnonpar,kengo2019chianticon,kato2020bootstrap}, robust and quantile regression \citep{chen2020robinf,pan2021quantreg,zhou2023smoothedquantreg}, tests of many moment inequalities \citep{bai2019practical}, and combinatorial inference \citep{neykov2019combinatorial,liu2023lagrangian}. In discrete settings, the study of anti-concentration dates back to the work of Littlewood and Offord on random polynomials \citep{littlewood1938}. Subsequent developments concern sums and polynomials of independent random variables \citep{tao2006littlewood,rudelson2008littlewood,Razborov2013realadv,meka2016anticonpolyn}, subgraph counts in random graphs \citep{FOX_KWAN_SAUERMANN_2021}, and edge counts in random induced subgraphs of Ramsey graphs \citep{kwan2023anticonramsy}.

Despite these advances, existing anti-concentration bounds for a single maximum do not directly control the concentration of the gap \(X_{(1)}-X_{(k)}\) for \(1<k<p\). Both endpoints of the gap are functions of the same random vector. A fluctuation common to all coordinates shifts \(X_{(1)}\) and \(X_{(k)}\) by the same amount while leaving their difference unchanged. Thus, an anti-concentration bound for either endpoint does not, in general, carry over to the gap. A further difficulty is that, unlike the maximum, the gap is not a convex function of \(X\) for \(1<k<p\). Two lines of work do go beyond a single maximum. \citet{kozbur2021order} and \citet{Giessing2023AnticoncentrationOS} bound the concentration function of a single order statistic \(X_{(k)}\), which is one endpoint of the gap. Closer to the present problem, \citet{belloni2024difference} study the difference \(\max_{j\in B}X_j-\max_{j\in A}X_j\) between the maxima over two prescribed index sets \(A\) and \(B\); they obtain dimension-free bounds that depend on the correlations between the two sets and remain valid when \(\Sigma\) is singular. In the gap \(X_{(1)}-X_{(k)}\), however, the index attaining \(X_{(k)}\) and the \(k-1\) indices above it are themselves random. A direct union bound over the \(p\binom{p-1}{k-1}\) possible configurations would introduce a combinatorial factor and retain only a linear rate in \(\eta\). In contrast, we establish two finer bounds: one for \(\sup_{t\in\RR}\PP(|X_{(1)}-X_{(k)}-t|\le\eta)\) that is linear in \(\eta\) uniformly in \(k\), and one for the lower tail \(\PP(X_{(1)}-X_{(k)}\le\eta)\) that is a power of \(\eta\) with exponent as large as \(k-1\).

\subsection{Main results}
\label{sec:intro-results}
Our first result bounds the probability that \(X_{(1)}-X_{(k)}\) falls in an arbitrary window, at a rate linear in the width of the window. Put \(\Delta:=\min_{i\ne j}(\sigma_j-\sigma_{ij}/\sigma_j)\). We impose the condition \(\Delta>0\), namely, \(\sigma_j^{-2}\sigma_{ij}<1\) for all \(i\ne j\); that is, every coefficient in the regression of one coordinate on another is smaller than one. The condition is only pairwise and allows \(\Sigma\) to be singular. Under this condition, Theorem~\ref{thm:linear_top_gap} gives, for every \(2\le k\le p\) and \(\eta>0\),
\begin{equation}
\label{eq:intro-linear}
    \sup_{t\in\RR}\PP(|X_{(1)}-X_{(k)}-t|\le\eta)
    \le\frac{2\eta}{\Delta}\,\EE\max_{j}\frac{|X_j-\mu_j|}{\sigma_j}
    \le\frac{2\eta}{\Delta}\sqrt{2\log(2p)}.
\end{equation}
The bound does not depend on \(k\), and for fixed \(\Delta\) it depends on \(p\) only through the expected standardized maximum, as do the bounds of \citet{Chernozhukov2013ComparisonAA} for a single maximum. The proof divides the event \(\{X_{(1)}-X_{(k)}\ge u\}\) into the disjoint events \(\{X_{(1)}=X_j,\ X_j\ge T_j(u)\}\), \(1\le j\le p\), where \(T_j(u)\) is a threshold that is independent of \(X_j\) and Lipschitz in \(u\) with constant \(\sigma_j/\Delta\). We then avoid a union bound when summing over \(j\) by taking advantage of the disjointness of this decomposition.

Our second result concerns the window at zero, the one that determines \(|\cN_\eta|\), and it does not require \(\Delta>0\). At this window a rate faster than linear is possible, because the event \(\{X_{(1)}-X_{(k)}\le\eta\}\) forces the \(k-1\) coordinates above \(X_{(k)}\) into an interval of length \(\eta\). Suppose that ties occur with probability zero, let \(\iota_k\) be the index attaining \(X_{(k)}\), and let \(\cU_k:=\{j:X_j>X_{(k)}\}\) be the set of upper coordinates. A \emph{cell} is a possible value \((i,\cA)\) of the pair \((\iota_k,\cU_k)\). On the cell \((i,\cA)\), given \(X_i=x\), the gap is at most \(\eta\) if and only if all coordinates indexed by \(\cA\) lie in \((x,x+\eta]\). If \(r\) of these coordinates have a nondegenerate joint distribution conditional on \(X_i=x\), integrating their density over the cube \((x,x+\eta]^r\) yields a volume factor of \(\eta^r\). Theorem~\ref{thm:anti_con_rank_adaptive} incorporates this factor into the overall probability bound by comparing the probability of a small gap in each cell with the probability of the cell itself. When a common exponent \(r\) is available across all cells, this yields
\[
    \PP(X_{(1)}-X_{(k)}\le\eta)
    \le\eta^r\,\EE\bigl[C_{\iota_k,\cU_k}(X_{(k)})\bigr],
\]
where, for each cell \((i,\cA)\), \(x\mapsto C_{i,\cA}(x)\) is a nonnegative Borel function independent of \(\eta\).

Assumption~\ref{ass:rank_adaptive_strip_tail} specifies three conditions under which a subset of \(\cA\) can be selected to establish the comparison: \textnormal{(i)} the conditional density of the \(r\) selected coordinates in \(\cA\), given \(X_i=x\), varies by at most a fixed factor over a cube \((x,x+h]^r\), whose side length \(h = h(x)\) does not depend on \(\eta\); \textnormal{(ii)} for \(0<\eta\le h/2\), the essential supremum of the conditional probability of the remaining rank constraints over the strip \((x,x+\eta]^r\) is at most \(e^{Q(x)}\) times its essential infimum over a comparison set inside the cube; and \textnormal{(iii)} the comparison set has volume at least a fixed fraction of \((h-\eta)^r\). The last two conditions are needed only when the strip contributes positive probability. Section~\ref{subsec:lower-tail-certificates} provides sufficient certificates for these conditions in terms of \(\mu\) and \(\Sigma\). For condition~\textnormal{(i)}, Lemma~\ref{lem:active_localization} gives an explicit choice of the side length \(h\) over which the conditional density varies by at most a fixed factor. Conditions~\textnormal{(ii)} and~\textnormal{(iii)} can be verified simultaneously by exploiting the monotonicity of the conditional probability under a sign condition on the regression coefficients (Proposition~\ref{prop:signed_regression_certificate}). Alternatively, we verify condition~\textnormal{(ii)} through a Cameron--Martin comparison for possibly singular Gaussian measures and condition~\textnormal{(iii)} through a geometric volume bound obtained by convex optimization (Proposition~\ref{prop:cert-recession-LP} and Corollary~\ref{cor:cert-CM-assumption-output}).

We illustrate the use of Theorem~\ref{thm:anti_con_rank_adaptive} with two applications. In both, all \(k-1\) upper coordinates contribute, and the bound is of order \(\eta^{k-1}\). In the first, if \(\sigma_{ij}\le0\) for all \(i\ne j\) and every \(k\times k\) principal submatrix of \(\Sigma\) has smallest eigenvalue at least \(s^2>0\), then Theorem~\ref{thm:negative-correlation} gives
\begin{equation}
\label{eq:intro-negcorr}
    \PP(|\cN_\eta|\ge k)
    \le1\wedge\Bigl[\frac{2(1+e)\bar\sigma\eta}{s^2}
       \Bigl(1+\frac Ms+\sqrt{2\log(2p)}+2\sqrt{k-1}\Bigr)\Bigr]^{k-1},
\end{equation}
where \(\bar\sigma:=\max_j\sigma_j\) is the largest standard deviation and \(M:=\max_{j,\ell}|\mu_j-\mu_\ell|\) is the largest difference between two means. This bound applies to the Gaussian approximation to product-multinomial frequencies when \(k\) is smaller than the number of categories in each population (Corollary~\ref{cor:product-multinomial}).

The second application allows for both positive and negative covariances. Theorem~\ref{thm:common-level} replaces the sign condition with an upper bound on the sums of regression coefficients, and Corollary~\ref{cor:residual-vector} verifies this condition for least-squares residuals in linear models with independent Gaussian errors of common variance whenever the largest leverage is at most \(1/(4k)\). The resulting bound has the same exponent \(k-1\) and the same dependence on \(p\) as \eqref{eq:intro-negcorr}.
\subsection{Further related work}
\label{sec:intro-related}

Our results are closely related to the study of the uniqueness and stability of maximizers of Gaussian processes. A Gaussian process with continuous sample paths on a compact metric space attains its maximum at a unique point almost surely whenever its increments between distinct points are nondegenerate \citep[Lemma~2.6]{kim1990cube}. For finite index sets, bounds on \(\PP(|\cN_\eta|\ge2)\) provide a quantitative characterization of this uniqueness. More recently, \citet{ota2026sharp} established a bound on the expected squared diameter of the set of near-maximizers of a Gaussian process with drift, measured in the canonical pseudometric \(d(i,j)=\{\Var(X_i-X_j)\}^{1/2}\). Combined with Markov's inequality, this result yields an upper bound on \(\PP(|\cN_\eta|\ge k)\) that is linear in \(\eta\), provided that every set of \(k\) indices has positive diameter in \(d\) (Remark~\ref{rem:diameter-comparison}). Our results go further in two respects. Theorem~\ref{thm:linear_top_gap} allows for arbitrary shifts of the interval containing the gap, and Theorem~\ref{thm:anti_con_rank_adaptive} yields a polynomial bound in \(\eta\) with exponent as large as \(k-1\) at zero.

The connection between the number of near-maxima and the spacings of upper order statistics has also been studied extensively for independent samples. For independent and identically distributed observations, \citet{pakes1997number} studied the number of observations within a prescribed distance of the sample maximum and derived limit laws for \(X_{(1)}-X_{(k)}\) for fixed \(k\). Further limit theorems for the number of near-maxima were obtained by \citet{pakes2000near} for thin-tailed distributions. \citet{nagaraja2015spacings} established joint limit laws for spacings around an order statistic, and \citet{daly2026near} obtained total variation bounds for negative binomial approximations to the number of observations in an interval immediately below an order statistic. In the present paper, we use the independent Gaussian case to establish the sharpness of our bounds.

For dependent Gaussian fields, a complementary question is under what conditions a large number of near-maximizers occur with high probability. \citet{chatterjee2014superconcentration} and \citet{ding2015multiple} showed that superconcentration of a Gaussian field gives rise to multiple peaks, in the sense that many nearly uncorrelated coordinates attain values close to the expected maximum. More precise descriptions of the near-maxima are available for specific Gaussian fields. For the two-dimensional discrete Gaussian free field, \citet{ding2014extreme} obtained estimates for the number of near-maximal sites and the gap between the two largest values, and \citet{biskup2016extreme,biskup2018full} characterized the limiting extremal process, in which near-maximal values form clusters around well-separated local maxima. Our results provide nonasymptotic upper bounds on the probability of observing at least \(k\) near-maximizers without assuming a specific covariance structure beyond the conditions on \(\Sigma\) stated above.

\subsection*{Organization}
Section~\ref{subsec:linear_uniform_shifted_window} presents the linear anti-concentration bound \eqref{eq:intro-linear}. Section~\ref{subsec:delta_free_lower_tail} establishes the general lower-tail bound, and Section~\ref{subsec:lower-tail-certificates} provides sufficient conditions for verifying the general assumption underlying this bound. Section~\ref{sec:applications} derives bounds on the cardinality of near-optimal sets and presents the two applications. Section~\ref{sec:conclusion} concludes with a discussion of directions for future research. All proofs are deferred to Appendices~A--F of the Supplementary Material.

\subsection*{Notation}
Write \([p]:=\{1,\ldots,p\}\), \(A^c:=[p]\setminus A\) for \(A\subseteq[p]\), and \(-i:=\{i\}^c\) in subscripts. For \(A,B\subseteq[p]\), let \(\RR^A:=\prod_{i\in A}\RR\) and \(\mathbf1_A:=(1)_{i\in A}\). For a vector \(v=(v_i)_{i\in[p]}\) and a matrix \(M=(M_{ij})_{i,j\in[p]}\), write \(v_A:=(v_i)_{i\in A}\) and \(M_{A,B}:=(M_{ij})_{i\in A,\,j\in B}\). All vector inequalities are understood coordinatewise. For \(x\in\RR\) and \(s>0\), define \(C_s^A(x):=\{z\in\RR^A:x<z_i\le x+s,\ i\in A\}\).
Let \(\Leb_d\) denote Lebesgue measure on \(\RR^d\) and \(\cB(E):=\sigma\{U\subseteq E:U\text{ is open}\}\) the Borel \(\sigma\)-field on \(E\). Write \(\phi(x):=(2\pi)^{-1/2}e^{-x^2/2}\), \(\Phi(x):=\int_{-\infty}^x\phi(t)\,dt\) and \(\overline\Phi(x):=1-\Phi(x)\). For \(a,b\in\RR\), set \(a\wedge b:=\min(a,b)\), \(a\vee b:=\max(a,b)\) and \([a]_+:=\max(a,0)\).
For a vector \(v\) and a matrix \(M\), write \(\|v\|_2:=(\sum_i v_i^2)^{1/2}\) and \(\|M\|_{\rm op}:=\sup_{\|v\|_2=1}\|Mv\|_2\). For a symmetric positive semidefinite matrix \(M\) with spectral decomposition \(M=\sum_j\lambda_j u_ju_j^\top\), let \(M^\dagger:=\sum_{j:\lambda_j>0}\lambda_j^{-1}u_ju_j^\top\) denote its Moore--Penrose inverse and write \(M^{\dagger/2}:=(M^\dagger)^{1/2}\). 

\section{Main Theoretical Results}
\subsection{Uniform linear anti-concentration for Gaussian order-statistic gaps}
\label{subsec:linear_uniform_shifted_window}
The following theorem provides a linear anti-concentration bound for the gap \(X_{(1)}-X_{(k)}\), uniformly over all shifts \(t\in\RR\) and all \(2\le k\le p\).
\begin{theorem}[Linear anti-concentration for top Gaussian order-statistic gaps]
\label{thm:linear_top_gap}
Fix \(k\in\{2,\ldots,p\}\). Let \(X=(X_1,\ldots,X_p)^\top\) be a Gaussian random vector with \(\EE(X_i)=\mu_i\) and \(\Var(X_i)=\sigma_i^2>0\) for \(i\in[p]\). Define
\begin{equation}
\label{eq:linear-standardized-maximum}
    M_X:=\max_{j\in[p]}\frac{|X_j-\mu_j|}{\sigma_j}.
\end{equation}
Suppose that
\[
    \Delta
    :=
    \min_{\substack{i,j\in[p]\\ i\ne j}}
    \left(
        \sigma_j-\frac{\sigma_{ij}}{\sigma_j}
    \right)>0.
\]
Then, for every \(\varepsilon>0\),
\begin{equation}
\label{eq:thm_two_sided}
    \sup_{t\in\RR}
    \PP\left(
        |X_{(1)}-X_{(k)}-t|\le\varepsilon
    \right)
    \le
    \frac{2\varepsilon}{\Delta}\,\EE(M_X).
\end{equation}
Moreover,
\begin{equation}
\label{eq:crude_linear_final}
    \PP(X_{(1)}-X_{(k)}\le\varepsilon)
    \le
    \frac{\varepsilon}{\Delta}\,\EE(M_X).
\end{equation}
\end{theorem}

The proof is given in Appendix~\ref{sec:proof-linear-top-gap}.

\begin{remark}
As in \citet{belloni2024difference}, the conditions involve only marginal variances and pairwise covariances and allow the covariance matrix to be singular. Moreover, both bounds are independent of \(k\). The main difficulty in adapting the argument of \citet{belloni2024difference} is that \(X_{(k)}\) is the maximum over a random index set obtained by excluding the indices of the \(k-1\) largest coordinates. To avoid enumerating all possible realizations of this set, we partition the event \(\{X_{(1)}-X_{(k)}\ge u\}\) according to the index \(j\) attaining the maximum. By regressing the remaining coordinates on \(X_j\) and exploiting the Lipschitz continuity of order statistics, we express each event in the partition as \(\{X_j\ge T_j(u)\}\), where \(T_j(u)\) is independent of \(X_j\) and Lipschitz in \(u\) with a constant independent of \(k\). The disjointness of these events then allows us to sum their contributions without incurring a combinatorial factor.
\end{remark}

\subsection{General lower-tail bound with a rank-adaptive exponent}
\label{subsec:delta_free_lower_tail}
Theorem~\ref{thm:linear_top_gap} gives a bound that is linear in \(\varepsilon\) and uniform in both \(t\) and \(k\). At \(t=0\), however, the probability \(\PP(X_{(1)}-X_{(k)}\le\varepsilon)\) is nonincreasing in \(k\): it is the probability that at least \(k\) coordinates lie within \(\varepsilon\) of the maximum. This motivates a lower-tail bound whose exponent of \(\varepsilon\) reflects the dimension of a nonsingular conditional block selected from the \(k-1\) upper coordinates.

 Fix \(2\le k\le p\) and suppose that ties occur with probability zero. The construction partitions the sample space according to the coordinate attaining \(X_{(k)}\) and the set of coordinates above it. Given \(X_i=x\), the gap event requires all \(k-1\) upper coordinates to lie in \((x,x+\varepsilon]\). Selecting \(r\) of these coordinates with a nonsingular conditional covariance yields an \(r\)-dimensional box of volume \(\varepsilon^r\), which supplies the power of \(\varepsilon\) in the bound. We then condition on \(X_i\) and the selected coordinates to compute the probability that the remaining coordinates satisfy the rank constraints.

The argument compares the probability of a narrow strip with that of the corresponding upper tail. Let \(\phi_i\) denote the marginal density of \(X_i\). Partitioning according to the coordinate attaining \(X_{(k)}\) and the set of coordinates above it gives
\begin{equation}
\label{eq: decompose by X_i}
\begin{aligned}
&\PP(X_{(1)}-X_{(k)}\le\varepsilon)\\
&\quad=\sum_{i\in[p]}\sum_{\substack{\cA\subseteq\{i\}^c\\|\cA|=k-1}}\int_\RR \PP\left(X_{(\cA\cup\{i\})^c}\le x,\ x<X_\cA\le x+\varepsilon \,\middle|\,X_i=x\right)\phi_i(x)\,dx.
\end{aligned}
\end{equation}
Under suitable regularity conditions, suppose there are nonnegative Borel functions \(C_{i,\cA}\) and an integer \(1\le r\le k-1\), all independent of \(\varepsilon\), such that
\[
\begin{aligned}
&\PP\left(X_{(\cA\cup\{i\})^c}\le x,\ x<X_\cA\le x+\varepsilon \,\middle|\,X_i=x\right)\\
&\quad\le C_{i,\cA}(x)\varepsilon^r \PP\left(X_{(\cA\cup\{i\})^c}\le x,\ X_\cA>x \,\middle|\,X_i=x\right).
\end{aligned}
\]
The factor \(\varepsilon^r\) comes from selecting \(r\) upper coordinates with a nonsingular conditional covariance: their restriction to \((x,x+\varepsilon]^r\) contributes a volume of \(\varepsilon^r\). Substituting this inequality into \eqref{eq: decompose by X_i} yields
\[
\begin{aligned}
&\PP(X_{(1)}-X_{(k)}\le\varepsilon)\\
&\quad\le\varepsilon^r\sum_{i\in[p]}\sum_{\substack{\cA\subseteq\{i\}^c\\|\cA|=k-1}}\int_\RR C_{i,\cA}(x)\PP\left(X_{(\cA\cup\{i\})^c}\le x,\ X_\cA>x \,\middle|\,X_i=x\right)\phi_i(x)\,dx\\
&\quad=\varepsilon^r\EE\left[C_{\iota_k,\cU_k}(X_{(k)})\right],
\end{aligned}
\]
where \(\iota_k\) is the index attaining \(X_{(k)}\) and \(\cU_k:=\{j:X_j>X_{(k)}\}\). The last equality follows because the tail events partition the sample space according to \((\iota_k,\cU_k)\), with \(X_i=X_{(k)}\) on the corresponding cell.

To formulate this comparison, we first introduce the conditional Gaussian quantities. For \(i\in[p]\) with \(\sigma_i>0\), the conditional mean and covariance of \(X_{-i}\) given \(X_i=x\) are
\[
\mu^i(x):=\mu_{-i}+\frac{\Sigma_{-i,i}}{\sigma_i^2}(x-\mu_i),
\qquad
\Sigma^i:=\Sigma_{-i,-i}-\frac{\Sigma_{-i,i}\Sigma_{i,-i}}{\sigma_i^2}.
\]
The corresponding conditional probability kernel is
\begin{equation}
\label{eq:first-stage-canonical-kernel}
\mathsf K_i(x,B):=N(\mu^i(x),\Sigma^i)(B),
\qquad x\in\RR,\quad B\in\cB(\RR^{p-1}).
\end{equation}
Assumption~\ref{ass:rank_adaptive_strip_tail} gives sufficient conditions for this comparison in terms of bounds on the conditional density, the conditional probability of the remaining rank constraints, and the volume of the comparison set. It allows the selected block, and hence the exponent \(r\), to vary across cells.
\begin{assumption}[Comparison of conditional probabilities]
\label{ass:rank_adaptive_strip_tail}
Fix \(k\in\{2,\ldots,p\}\). A cell is a pair \((i,\cA)\) with \(i\in[p]\), \(\cA\subseteq\{i\}^c\), and \(|\cA|=k-1\). In each cell, we consider nonempty subsets \(\cR\subseteq\cA\).

Whenever \(\Sigma^i_{\cR,\cR}\succ0\), let \(f_{i,\cR}(\,\cdot\mid x)\) be the density of \(N(\mu^i_\cR(x),\Sigma^i_{\cR,\cR})\), and define
\begin{equation}
\label{eq:one_anchor_nuisance_kernel}
    \mathfrak p_x(z)
    :=\PP\left(
       X_{(\cA\cup\{i\})^c}\le x,\ X_{\cA\setminus\cR}>x
       \;\middle|\;
       X_i=x,\ X_\cR=z
    \right),
\end{equation}
for \((x,z)\in\RR\times\RR^\cR\), using the Gaussian conditional law in \eqref{eq:canonical_second_stage_kernel}. There is \(\omega>0\) such that every cell \((i,\cA)\) admits a possibly empty family \(\mathfrak R_{i,\cA}\) of nonempty subsets of \(\cA\) with the following property. For each admissible block \(\cR\in\mathfrak R_{i,\cA}\), one has \(\Sigma^i_{\cR,\cR}\succ0\), and there exist constants \(\chi_{i,\cA,\cR}\ge0\), \(\nu_{i,\cA,\cR}\in(0,1]\), and Borel functions \(h_{i,\cA,\cR}:\RR\to(0,\infty)\) and \(Q_{i,\cA,\cR}:\RR\to[0,\infty)\) satisfying the conditions below. We omit the subscripts and write \(\chi,\nu,h,Q\) for these cell-dependent quantities.
\begin{enumerate}[label=\textnormal{(\roman*)},leftmargin=2.4em]
\item \emph{Variation of the conditional density.}  For every \(x\in\RR\),
\begin{align}
    \sup_{z\in C_{h(x)}^{\cR}(x)} f_{i,\cR}(z\mid x)
    &\le
    e^{|\cR|}
    \inf_{z\in C_{h(x)}^{\cR}(x)} f_{i,\cR}(z\mid x),
    \label{eq:active_density_localization}\\
    \frac1{h(x)}
    &\le
    \frac1\omega
    \left\{1+
       \left|\frac{x-\mu_i}{\sigma_i}\right|+\chi
    \right\}.
    \label{eq:additive_witness_localization}
\end{align}

\end{enumerate}

Put \(N_x:=\{z:\mathfrak p_x(z)>0\}\).  For every \(x\in\RR\) and every \(u>0\) such that
\[
    u\le\frac12h(x),
    \qquad
    \Leb_{|\cR|}(C_u^{\cR}(x)\cap N_x)>0,
\]
there must exist a single Borel set \(D\subseteq C_{h(x)}^{\cR}(x)\cap N_x\) for which both conditions below hold:
\begin{enumerate}[label=\textnormal{(\roman*)},leftmargin=2.4em]
\setcounter{enumi}{1}
\item \emph{Conditional probability of the remaining rank constraints.}
\begin{equation}
\label{eq:two_region_domination}
    \operatorname*{ess\,sup}_{z\in C_u^{\cR}(x)}\mathfrak p_x(z)
    \le
    e^{Q(x)}
    \operatorname*{ess\,inf}_{z\in D}\mathfrak p_x(z).
\end{equation}

\item \emph{Volume of the comparison set $D$.}
\begin{equation}
\label{eq:two_region_volume_floor}
    \Leb_{|\cR|}(D)
    \ge
    \nu\{h(x)-u\}^{|\cR|}.
\end{equation}
\end{enumerate}
The essential extrema are taken with respect to \(\Leb_{|\cR|}\).
\end{assumption}

\begin{remark}
Condition~\textnormal{(i)} controls the variation of the conditional density of \(X_\cR\) given \(X_i=x\) over the cube \(C_{h(x)}^{\cR}(x)\). For any two Borel subsets of this cube, the ratio of their conditional probabilities is at most \(e^{|\cR|}\) times the ratio of their volumes, provided that the denominator is positive. The second inequality limits how rapidly the side length \(h(x)\) can decrease as \(|x-\mu_i|\) increases. The additive term \(\chi\) allows the intercept in the upper bound on \(1/h(x)\) to vary across cells without increasing the common coefficient of \(|x-\mu_i|/\sigma_i\). In particular, this allows us to accommodate large differences in the coordinate means without introducing an additional multiplicative dependence on the mean diameter in the final probability bound. Condition~\textnormal{(ii)} bounds the essential supremum of \(\mathfrak p_x\) over \(C_u^\cR(x)\) by \(e^{Q(x)}\) times its essential infimum over \(D\). Condition~\textnormal{(iii)} ensures that the same set \(D\) retains sufficient volume even in the presence of deterministic rank constraints. Since \(C_u^\cR(x)\) has volume \(u^{|\cR|}\) and \(D\) has volume at least \(\nu\{h(x)-u\}^{|\cR|}\), the ratio of their volumes preserves the power \(|\cR|\) of \(u\) in the probability bound.
\end{remark}

The three conditions in Assumption~\ref{ass:rank_adaptive_strip_tail} together contribute a multiplicative factor of \(e^{|\cR|+Q(x)}/\nu\) to the probability comparison. For each \(\cR\in\mathfrak R_{i,\cA}\), we define the corresponding factor per selected coordinate by
\begin{equation}
\label{eq:effective-certificate-cost}
    \Lambda_{i,\cA,\cR}(x)
    :=
    \exp\left(
       1
       +\frac{Q_{i,\cA,\cR}(x)}{|\cR|}
    \right)
    \nu_{i,\cA,\cR}^{-1/|\cR|}.
\end{equation}
With this notation, we are ready to state the general lower-tail bound.
\begin{theorem}[Lower-tail bound with a variable exponent]
\label{thm:anti_con_rank_adaptive}
Let \(X\sim N_p(\mu,\Sigma)\), with \(\Var(X_i)=\sigma_i^2>0\) for every \(i\). Suppose that, for every \(i\ne j\),
\begin{equation}
\label{eq:no_pairwise_ties}
    \Var(X_i-X_j)>0
    \quad\text{or}\quad
    \mu_i\ne\mu_j,
\end{equation}
and that Assumption~\ref{ass:rank_adaptive_strip_tail} holds. Let \(\iota_k\) denote the index attaining \(X_{(k)}\), and set
\[
    \cU_k:=\{j:X_j>X_{(k)}\}.
\]
On the null tie event, use any fixed convention for \((\iota_k,\cU_k)\). Then, for every \(\varepsilon>0\),
\begin{align}
&\PP(X_{(1)}-X_{(k)}\le\varepsilon) \nonumber\\
&\quad\le
\EE\Bigg[
   1\wedge
   \inf_{\cR\in\mathfrak R_{\iota_k,\cU_k}}
   \Bigg(
      \frac{\varepsilon}
           {h_{\iota_k,\cU_k,\cR}(X_{(k)})}
      \bigl[1+\Lambda_{\iota_k,\cU_k,\cR}(X_{(k)})\bigr]
   \Bigg)^{|\cR|}
\Bigg]
\label{eq:delta_free_exact_bound}\\
&\quad\le
\EE\Bigg[
   1\wedge
   \inf_{\cR\in\mathfrak R_{\iota_k,\cU_k}}
   \Bigg[
      \frac{\varepsilon}{\omega}\,
      \bigl[1+\Lambda_{\iota_k,\cU_k,\cR}(X_{(k)})\bigr]
      \left\{
         1+
         \left|
            \frac{X_{(k)}-\mu_{\iota_k}}
                 {\sigma_{\iota_k}}
         \right|
         +\chi_{\iota_k,\cU_k,\cR}
      \right\}
   \Bigg]^{|\cR|}
\Bigg].
\label{eq:delta_free_relaxed_bound}
\end{align}
Here \(\inf\varnothing:=+\infty\).
\end{theorem}

The proof is given in Appendix~\ref{sec:proof-rank-adaptive}. Theorem~\ref{thm:anti_con_rank_adaptive} is formulated under Assumption~\ref{ass:rank_adaptive_strip_tail} in sufficient generality to accommodate a variety of dependence structures. In Section~\ref{subsec:lower-tail-certificates}, we provide concrete certificates for verifying this assumption and derive explicit expressions for the quantities appearing in the bounds in terms of \(\mu\) and \(\Sigma\).

The following corollary is an immediate consequence of Theorem~\ref{thm:anti_con_rank_adaptive} under uniform bounds on the cell-specific quantities \( |\cR_{i,\cA}| \), \( \Lambda_{i,\cA,\cR}(x) \), and \( \chi_{i,\cA,\cR} \).

\begin{corollary}[Uniform polynomial lower-tail rate]
\label{cor:uniform_additive_offset}
Under the conditions of Theorem~\ref{thm:anti_con_rank_adaptive}, suppose that there are constants
\[
    r_0\in\{1,\ldots,k-1\},\qquad
    \Lambda_0\in[1,\infty),\qquad
    \bar\chi\ge0
\]
such that every cell \((i,\cA)\) admits a selected block \(\cR_{i,\cA}\in\mathfrak R_{i,\cA}\) such that
\[
    |\cR_{i,\cA}|\ge r_0,\qquad
    \Lambda_{i,\cA,\cR_{i,\cA}}(x)\le\Lambda_0,\qquad
    \chi_{i,\cA,\cR_{i,\cA}}\le\bar\chi
\]
for every \(x\in\RR\). Then, for every \(\varepsilon>0\),
\begin{align}
    \PP(X_{(1)}-X_{(k)}\le\varepsilon)
    &\le
    \EE\left[
       1\wedge
       \left\{
          \frac{(1+\Lambda_0)\varepsilon}{\omega}
          (1+\left|
       \frac{X_{(k)}-\mu_{\iota_k}}
            {\sigma_{\iota_k}}
    \right|+\bar\chi)
       \right\}^{r_0}
    \right],
    \label{eq:uniform_additive_clipped}\\
    &\le
    1\wedge
    \left(\frac{(1+\Lambda_0)\varepsilon}{\omega}\right)^{r_0}
    \EE\left(1+\left|
       \frac{X_{(k)}-\mu_{\iota_k}}
            {\sigma_{\iota_k}}
    \right|+\bar\chi\right)^{r_0}.
    \label{eq:uniform_additive_moment}
\end{align}
\end{corollary}

The proof is given in Appendix~\ref{sec:proof-uniform-polynomial}.

\begin{remark}[Dependence on \(k\)]
For fixed \(\omega,\Lambda_0,\bar\chi\), let \(r_0(k)\) be the largest exponent allowed by Corollary~\ref{cor:uniform_additive_offset} at rank \(k\), whenever such an exponent exists. Throughout this remark, we require admissible blocks to satisfy the bounds on \(\Lambda\) and \(\chi\) in Corollary~\ref{cor:uniform_additive_offset}. If every admissible block \(\cR\) remains admissible when one coordinate is added to \(\cA\), then every cell at rank \(k+1\) inherits an admissible block of size at least \(r_0(k)\) from a cell at rank \(k\). Hence \(r_0(k+1)\ge r_0(k)\). When the full block \(\cR=\cA\) is admissible in every cell, \(r_0(k)=|\cA|=k-1\). Increasing the rank from \(k\) to \(k+1\) then changes the power of \(\varepsilon\) in the lower-tail bound from \(\varepsilon^{k-1}\) to \(\varepsilon^k\), reflecting the additional coordinate that must lie within \(\varepsilon\) of the maximum.
\end{remark}

\subsection{Sufficient conditions for Assumption~\ref{ass:rank_adaptive_strip_tail}}
\label{subsec:lower-tail-certificates}
The following subsections provide sufficient conditions for verifying parts~\textnormal{(i)}--\textnormal{(iii)} of Assumption~\ref{ass:rank_adaptive_strip_tail}.
\subsubsection{Bounds on the conditional density}\label{sec: localization suff certi}

 The following lemma verifies condition~\textnormal{(i)} of Assumption~\ref{ass:rank_adaptive_strip_tail} using quantities determined by the mean vector and covariance matrix of \(X\).
\begin{lemma}[Variation of the conditional density on a cube]
\label{lem:active_localization}
Fix \(\chi\ge0\), a cell \((i,\cA)\), and a nonempty subset \(\cR\subseteq\cA\) with \(\Sigma^i_{\cR,\cR}\succ0\). Set
\begin{equation}
\label{eq:cert-active-quantities}
    \lambda:=\lambda_{\min}^{1/2}(\Sigma^i_{\cR,\cR}),
    \qquad
    t_x:=|\cR|^{-1/2}\left\|(\Sigma^i_{\cR,\cR})^{-1/2}\{x\mathbf1_\cR-\mu^i_\cR(x)\}\right\|_2.
\end{equation}
For the pair \((i,\cR)\), define
\begin{equation}
\label{eq:cert-active-scale-constant}
\begin{split}
    c_{i,\cR}(\chi):=\max\Bigg(&
    \frac{\sigma_i}{\sqrt{|\cR|}}\left\|(\Sigma^i_{\cR,\cR})^{-1/2}\left(\mathbf1_\cR-\frac{\Sigma_{\cR,i}}{\sigma_i^2}\right)\right\|_2,\\
    &1+
    \frac{\left\|(\Sigma^i_{\cR,\cR})^{-1/2}(\mu_i\mathbf1_\cR-\mu_\cR)\right\|_2}{\sqrt{|\cR|}(1+\chi)}
    \Bigg).
\end{split}
\end{equation}
Then condition~\textnormal{(i)} of Assumption~\ref{ass:rank_adaptive_strip_tail} holds with
\begin{equation}
\label{eq:cert-active-only-choices}
    h(x)=\frac{\lambda}{1+t_x},
    \qquad
    0<\omega\le\frac{\lambda}{c_{i,\cR}(\chi)}.
\end{equation}
More generally, the same condition holds for any Borel function \(h:\RR\to(0,\infty)\) and any \(\omega>0\) satisfying
\begin{equation}
\label{eq:cert-auxiliary-localization}
    \frac{\omega}{1+|(x-\mu_i)/\sigma_i|+\chi}
    \le h(x)\le\frac{\lambda}{1+t_x},
    \qquad x\in\RR.
\end{equation}
\end{lemma}
\begin{remark}
The quantity \(t_x\) is the Mahalanobis distance from \(x\mathbf1_\cR\) to the conditional mean of \(X_\cR\) given \(X_i=x\), divided by \(\sqrt{|\cR|}\). The choice \(h(x)=\lambda/(1+t_x)\) reduces the side length of the cube as \(t_x\) increases, limiting the variation of the conditional density. The constant \(c_{i,\cR}(\chi)\) controls the growth of \(1+t_x\) relative to \(1+|(x-\mu_i)/\sigma_i|+\chi\).
\end{remark}
The proof of Lemma~\ref{lem:active_localization} is given in Appendix~\ref{sec:proof-active-localization}. The following corollary bounds \(c_{i,\cR}(\chi)\) in terms of the marginal variances and the differences between the marginal means, thereby verifying condition~\textnormal{(i)} of Assumption~\ref{ass:rank_adaptive_strip_tail} with explicit constants.

\begin{corollary}[Bound in terms of marginal means and variances]
\label{cor:mean-diameter-localization}
Fix \(\chi\ge0\). Then
\begin{equation}
\label{eq:transparent-active-cost}
    c_{i,\cR}(\chi)
    \le
    \max\left(
       \frac{\sigma_i+\max_{j\in\cR}\sigma_j}{\lambda},
       1+\frac{\max_{j\in\cR}|\mu_i-\mu_j|}{\lambda(1+\chi)}
    \right).
\end{equation}
Consequently, the side length \(h(x)=\lambda/(1+t_x)\) satisfies condition~\textnormal{(i)} of Assumption~\ref{ass:rank_adaptive_strip_tail} for every
\begin{equation}
\label{eq:mean-diameter-composite-scale}
    0<\omega\le
    \frac{\lambda^2}
         {\max(\sigma_i+\max_{j\in\cR}\sigma_j,
          \lambda+\max_{j\in\cR}|\mu_i-\mu_j|/(1+\chi))}.
\end{equation}
For smaller widths, the direct bounds in \eqref{eq:cert-auxiliary-localization} apply.
\end{corollary}

The proof is given in Appendix~\ref{sec:proof-mean-diameter}.

\subsubsection{Sign conditions on the regression coefficients}
The following sign conditions on the Gaussian regression coefficients provide a sufficient certificate for both parts~\textnormal{(ii)} and~\textnormal{(iii)} of Assumption~\ref{ass:rank_adaptive_strip_tail}.

For \(j,\ell\in\{i\}^c\), recall that
\[
    \Sigma^i_{j\ell}
    =\operatorname{Cov}(X_j,X_\ell\mid X_i)
    =\sigma_{j\ell}-\frac{\sigma_{ji}\sigma_{i\ell}}{\sigma_i^2}.
\]

\begin{proposition}[Sign conditions on the regression coefficients]
\label{prop:signed_regression_certificate}
Fix a cell \((i,\cA)\) and a nonempty subset \(\cR\subseteq\cA\) with \(\Sigma^i_{\cR,\cR}\succ0\), and define
\begin{equation}
\label{eq:cert-regression-matrix}
    B:=B^i_{(\cR\cup\{i\})^c,\cR}
      :=\Sigma^i_{(\cR\cup\{i\})^c,\cR}
        (\Sigma^i_{\cR,\cR})^{-1}.
\end{equation}
Suppose, entrywise, that
\begin{equation}
\label{eq:cert-regression-signs}
    B_{(\cA\cup\{i\})^c,\cR}\le0,
    \qquad
    B_{\cA\setminus\cR,\cR}\ge0.
\end{equation}
Then, for every Borel \(h:\mathbb R\to(0,\infty)\), every \(x\), and every \(0<u<h(x)\) for which \(\Leb_{|\cR|}(C_u^{\cR}(x)\cap N_x)>0\), the set
\begin{equation}
\label{eq:cert-sign-witness}
    D_{x,u}:=(x+u,x+h(x)]^{\cR}
\end{equation}
is contained in \(C_{h(x)}^{\cR}(x)\cap N_x\) and satisfies
\begin{align}
    \operatorname*{ess\,sup}_{z\in C_u^{\cR}(x)}\mathfrak p_x(z)
    &\le
    \operatorname*{ess\,inf}_{z\in D_{x,u}}\mathfrak p_x(z),
    \label{eq:cert-sign-oscillation}\\
    \Leb_{|\cR|}(D_{x,u})
    &=\{h(x)-u\}^{|\cR|}.
    \label{eq:cert-sign-volume}
\end{align}
Here \(\mathfrak p_x\) is defined in \eqref{eq:one_anchor_nuisance_kernel}, and \(N_x=\{z:\mathfrak p_x(z)>0\}\) as in Assumption~\ref{ass:rank_adaptive_strip_tail}. Thus the set in \eqref{eq:cert-sign-witness} verifies conditions~\textnormal{(ii)} and \textnormal{(iii)} of Assumption~\ref{ass:rank_adaptive_strip_tail} with \(Q(x)=0\) and \(\nu=1\).
\end{proposition}

The proof is given in Appendix~\ref{sec: proof prop:signed_regression_certificate}.
\begin{remark}
The sign conditions in \eqref{eq:cert-regression-signs} have a natural interpretation in terms of the remaining rank constraints. Given \(X_i=x\), an increase in any one of the selected coordinates, with the others held fixed, can only decrease the conditional means of the coordinates required to lie below \(x\) and increase those of the coordinates required to exceed \(x\). Since the conditional covariance matrix remains unchanged, the probability of satisfying the remaining rank constraints is nondecreasing in each selected coordinate.

Such sign conditions arise naturally in models with a conserved total. Consider, for instance, the Gaussian approximation to the relative frequencies of \(p\) equiprobable categories in a multinomial sample. Taking \(\cR=\cA\) and \(k<p\), exchangeability and the constraint that the frequencies sum to one imply that, given \(X_i=x\) and \(X_\cA=z\), each of the remaining \(p-k\) coordinates has conditional mean \((1-x-\sum_{\ell\in\cA}z_\ell)/(p-k)\). Thus every entry of \(B\) equals \(-1/(p-k)\), and the second sign condition is vacuous. More generally, Theorem~\ref{thm:negative-correlation} shows that \eqref{eq:cert-regression-signs} holds in every cell with \(\cR=\cA\) whenever the off-diagonal covariances are nonpositive and every \(k\times k\) principal submatrix of \(\Sigma\) is nonsingular.
\end{remark}
The following corollary provides verifiable sufficient conditions for \eqref{eq:cert-regression-signs} in terms of the conditional covariances and combines Proposition~\ref{prop:signed_regression_certificate} with Lemma~\ref{lem:active_localization} to verify Assumption~\ref{ass:rank_adaptive_strip_tail}.

\begin{corollary}[Sign conditions on the conditional covariances]
\label{cor:pairwise_stieltjes_certificate}
Fix a cell \((i,\cA)\) and a nonempty subset \(\cR\subseteq\cA\). Suppose that
\begin{equation}
\label{eq:cert-orthogonal-cross-signs}
    \Sigma^i_{j\ell}\le0
    \quad(j\in(\cA\cup\{i\})^c,\ \ell\in\cR),
    \qquad
    \Sigma^i_{j\ell}\ge0
    \quad(j\in\cA\setminus\cR,\ \ell\in\cR).
\end{equation}
Assume also that at least one of the following conditions holds.
\begin{enumerate}[label=\textnormal{(\roman*)},leftmargin=2.2em]
\item The selected conditional covariance matrix \(\Sigma^i_{\cR,\cR}\) is diagonal with strictly positive diagonal entries: \(\Sigma^i_{\ell\ell}>0\) for \(\ell\in\cR\) and \(\Sigma^i_{\ell j}=0\) for distinct \(\ell,j\in\cR\).
\item For some \(\tau_0>0\),
\begin{equation}
\label{eq:cert-stieltjes-conditions}
\begin{gathered}
    \Sigma^i_{\ell j}\le0\quad(\ell\ne j,\ \ell,j\in\cR),
    \qquad
    \Sigma^i_{\ell\ell}
    -\sum_{\substack{j\in\cR\\j\ne\ell}}|\Sigma^i_{\ell j}|
    \ge\tau_0^2\quad(\ell\in\cR).
\end{gathered}
\end{equation}
\end{enumerate}
Then \(\Sigma^i_{\cR,\cR}\succ0\), and the matrix \(B\) defined in \eqref{eq:cert-regression-matrix} satisfies \eqref{eq:cert-regression-signs}. Consequently, Assumption~\ref{ass:rank_adaptive_strip_tail} holds for \((i,\cA,\cR)\) with
\begin{equation}
\label{eq:signed-certificate-output}
    h(x)=\frac{\lambda}{1+t_x},
    \qquad
    \omega=\frac{\lambda}{c_{i,\cR}(0)},
    \qquad
    \chi=Q=0,\quad \nu=1.
\end{equation}
Here \(\lambda\), \(t_x\), and \(c_{i,\cR}(0)\) are defined in \eqref{eq:cert-active-quantities} and \eqref{eq:cert-active-scale-constant}.
\end{corollary}

The proof is given in Appendix~\ref{sec:proof-conditional-signs}.

\subsubsection{Cameron--Martin comparison for singular Gaussian measures}
The sign conditions in Proposition~\ref{prop:signed_regression_certificate} suffice to verify conditions~\textnormal{(ii)} and~\textnormal{(iii)} of Assumption~\ref{ass:rank_adaptive_strip_tail} simultaneously. In this subsection, we provide an alternative certificate for condition~\textnormal{(ii)} that does not require these sign conditions. The key idea is to bound the change in the probability of a Borel set under a Cameron--Martin shift of a possibly singular Gaussian measure.

Fix a cell \((i,\cA)\) and a nonempty subset \(\cR\subseteq\cA\) with \(\Sigma^i_{\cR,\cR}\succ0\). Let \(B\) be the conditional regression matrix defined in \eqref{eq:cert-regression-matrix}. Then the Gaussian regression decomposition gives
\[
    X_{(\cR\cup\{i\})^c}
    =\mu^i_{(\cR\cup\{i\})^c}(X_i)
      +B\{X_\cR-\mu^i_\cR(X_i)\}
      +\zeta_{(\cR\cup\{i\})^c},
\]
where \(\zeta_{(\cR\cup\{i\})^c}\sim N(0,\Gamma)\) is the centered Gaussian regression residual, independent of \((X_i,X_\cR)\). Its covariance \(\Gamma\) is the conditional covariance of \(X_{(\cR\cup\{i\})^c}\) given \(X_i\) and \(X_\cR\):
\begin{equation}
\label{eq:cert-residual-covariance}
\begin{split}
    \Gamma
    &:=\Sigma^i_{(\cR\cup\{i\})^c,(\cR\cup\{i\})^c}
      -\Sigma^i_{(\cR\cup\{i\})^c,\cR}
      (\Sigma^i_{\cR,\cR})^{-1}
      \Sigma^i_{\cR,(\cR\cup\{i\})^c}.
\end{split}
\end{equation}
For \(m\in(\cR\cup\{i\})^c\), define the corresponding residual threshold by
\begin{equation}
\label{eq:cert-affine-thresholds}
    c_m(x,z)
    :=x-\mu^i_m(x)-B_{m,\cR}\{z-\mu^i_\cR(x)\}.
\end{equation}
For any subset \(U\subseteq(\cR\cup\{i\})^c\), write \(c_U(x,z)=(c_m(x,z))_{m\in U}\). The conditional probability in \eqref{eq:one_anchor_nuisance_kernel} then admits the equivalent representation
\[
\begin{aligned}
    \mathfrak p_x(z)
    &=\PP\left(
       X_{(\cA\cup\{i\})^c}\le x,\quad X_{\cA\setminus\cR}>x
       \;\middle|\;
       X_i=x,\ X_\cR=z
    \right)\\
    &=\PP\left(
       \zeta_{(\cA\cup\{i\})^c}\le c_{(\cA\cup\{i\})^c}(x,z),\quad
       \zeta_{\cA\setminus\cR}>c_{\cA\setminus\cR}(x,z)
    \right).
\end{aligned}
\]

Let \(H_0\) and \(H\) index the remaining coordinates in \((\cR\cup\{i\})^c\) with zero and positive conditional variances, respectively:
\[
    H_0:=\{m\in(\cR\cup\{i\})^c:\Gamma_{mm}=0\},
    \qquad
    H:=(\cR\cup\{i\})^c\setminus H_0
      =(\cR\cup\{i\}\cup H_0)^c.
\]
Since \(\zeta_m=0\) almost surely for every \(m\in H_0\), the rank constraints on these coordinates reduce to deterministic inequalities in \(z\) given \(X_i=x\) and \(X_\cR=z\). For each \(x\in\RR\), these inequalities define the feasible set
\begin{equation}
\label{eq:cert-feasible-region}
    F_x
    :=\left\{z\in\RR^\cR:
       c_m(x,z)\ge0\ (m\in H_0\setminus\cA),\quad
       c_m(x,z)<0\ (m\in H_0\cap\cA)
    \right\}.
\end{equation}

To verify condition~\textnormal{(ii)} of Assumption~\ref{ass:rank_adaptive_strip_tail}, we first factor the conditional probability \(\mathfrak p_x(z)\) by separating the coordinates with zero conditional variance from those with positive conditional variance given \(X_i\) and \(X_\cR\):
\[
    \mathfrak p_x(z)=\mathbf1_{F_x}(z)\mathfrak p_{x,H}(z),
\]
where
\[
    \mathfrak p_{x,H}(z)
    :=\PP\left(
       \zeta_{H\setminus\cA}\le c_{H\setminus\cA}(x,z),\quad
       \zeta_{H\cap\cA}>c_{H\cap\cA}(x,z)
    \right).
\]
We set \(\mathfrak p_{x,H}(z)=1\) if \(H=\varnothing\). The factorization is proved in Lemma~\ref{lem:cert-factorization} in Appendix~\ref{sec:proof-factorization}.

The indicator \(\mathbf1_{F_x}(z)\) restricts \(z\) to the feasible set \(F_x\), whose volume inside the cube is studied below. Since \(\mathfrak p_x=\mathfrak p_{x,H}\) on \(F_x\) and \(\mathfrak p_x=0\) outside \(F_x\), it suffices to establish the uniform bound
\begin{equation}\label{eq: Q_star}
    \mathfrak p_{x,H}(z)\le e^{Q_*(x)}\mathfrak p_{x,H}(z'),
    \qquad z,z'\in C_{h(x)}^\cR(x)\cap F_x,
\end{equation}
to verify condition~\textnormal{(ii)} with \(Q(x)=Q_*(x)\). In this subsection, we derive a bound on \(Q_*(x)\) by controlling changes in \(\mathfrak p_{x,H}(z)\) under Cameron--Martin shifts of the Gaussian residual \(\zeta_H\). The following lemma gives a sharp lower bound on the probability of a translated Borel set under a possibly singular Gaussian law, in terms of its original probability and the Cameron--Martin norm of the shift.

\begin{lemma}[Sharp bound for translates of Gaussian measures]\label{lm: sharp CM lower bd}
Let \(Y\sim N(0,C)\), where \(C\in\RR^{m\times m}\) is symmetric and positive semidefinite. Let \(A\subseteq\RR^m\) be Borel with \(\alpha=\PP(Y\in A)>0\), and let \(s\in\operatorname{range}(C)\). Then
\begin{equation}\label{eq:sharp-shift}
    \PP(Y\in A-s)\ge\Phi(\Phi^{-1}(\alpha)-\|C^{\dagger/2}s\|_2).
\end{equation}
At \(\alpha=1\), the right-hand side is defined by continuity as \(1\). If \(s\ne0\) and \(0<\alpha<1\), equality is attained by the halfspace within the Gaussian support given by
$$
    A=\{y\in\operatorname{range}(C):s^\top C^\dagger y\le\|C^{\dagger/2}s\|_2\Phi^{-1}(\alpha)\}.
$$
\end{lemma}

The proof is given in Appendix~\ref{sec:proof-sharp-CM}. Lemma~\ref{lm: sharp CM lower bd} controls the change in Gaussian probability under a shift \(s\in\operatorname{range}(C)\) in terms of its Cameron--Martin norm \(\|C^{\dagger/2}s\|_2\). In particular, it yields the logarithmic probability ratio bound
\begin{equation}\label{eq: crude ratio bd}
    \log\frac{\PP(Y\in A)}{\PP(Y\in A-s)}
    \le\log\frac{\alpha}{\Phi(\Phi^{-1}(\alpha)-\|C^{\dagger/2}s\|_2)},
\end{equation}
which we use to derive an explicit choice of \(Q(x)\) in condition~\textnormal{(ii)} of Assumption~\ref{ass:rank_adaptive_strip_tail}. Lemma~\ref{lm: CM rt bd} below makes the dependence of the logarithmic ratio on the shift norm \(\|C^{\dagger/2}s\|_2\) explicit through a first-order expansion with a quadratic bound on the remainder, and shows that this ratio is nonincreasing in \(\alpha\) for each fixed shift norm.
\begin{lemma}[Bound on a Gaussian probability ratio]
\label{lm: CM rt bd}
Define
\[
    L(p):=\frac{\phi(\Phi^{-1}(p))}{p}\quad(0<p<1),
    \qquad L(1):=0.
\]
For every \(p\in(0,1]\) and \(a\ge0\),
\begin{equation}\label{eq: CM rt bd}
    \log\frac{p}{\Phi(\Phi^{-1}(p)-a)}
    \le aL(p)+\tfrac12a^2,
\end{equation}
where the left-hand side is interpreted as \(0\) at \(p=1\) by continuity. For each fixed \(a\ge0\), the logarithmic ratio on the left-hand side is nonincreasing in \(p\in(0,1]\).
\end{lemma}

The proof is given in Appendix~\ref{sec:proof-CM-ratio}. For \(0<p<1\), \(L(p)\) is the derivative of \(\log\Phi(t)\) evaluated at \(t=\Phi^{-1}(p)\). Since \(L\) is decreasing, the upper bound in \eqref{eq: CM rt bd} increases as \(p\) decreases for any fixed \(a>0\). We exploit this monotonicity to bound the ratio \(\mathfrak p_{x,H}(z)/\mathfrak p_{x,H}(z')\) uniformly over \(z,z'\in C_{h(x)}^\cR(x)\) in terms of a single reference probability that depends only on \(x\). For this comparison, we take
\begin{equation}\label{eq: p_x}
 p_x:=\mathfrak p_{x,H}(x\mathbf1_\cR),   
\end{equation}
the conditional probability of the rank constraints on \(H\) at the corner \(z=x\mathbf1_\cR\), as the reference probability.

To control \(L(p_x)\) as \(x\) varies, we start from the probability
\begin{equation}\label{eq: p_mui}
     p_{\mu_i}=\mathfrak p_{\mu_i,H}(\mu_i\mathbf1_\cR)=\PP\left(
       \begin{array}{l}
       \zeta_{H\setminus\cA}\le c_{H\setminus\cA}(\mu_i,\mu_i\mathbf1_\cR),\\
       \zeta_{H\cap\cA}>c_{H\cap\cA}(\mu_i,\mu_i\mathbf1_\cR)
       \end{array}\right),
\end{equation}
obtained by setting \(x=\mu_i\). If \(p_{\mu_i}>0\), Lemma~\ref{lm: depth propagation} bounds the growth of \(L(p_x)\) as \(x\) moves away from \(\mu_i\). Corollary~\ref{col: nuisance ratio} then bounds the ratios of the conditional probabilities uniformly over the cube.

Specifically, we seek a bound of the form
\[
    L(p_x)\le L_0+K_s|x-\mu_i|,
\]
where \(L_0=L(p_{\mu_i})\). To determine \(K_s\), we minimize the Cameron--Martin norm of a shift subject to the coordinatewise inequalities that ensure the event inclusion needed to apply Lemma~\ref{lm: sharp CM lower bd}. For \(q\in\RR^H\), define
\begin{equation}
\label{eq:cert-support-gauge}
    \kappa_H(q)
    :=\min\left\{
       \|\Gamma_{H,H}^{\dagger/2}s\|_2:
       \begin{array}{l}
       s\in\operatorname{range}(\Gamma_{H,H}),\\
       s_{H\setminus\cA}\ge q_{H\setminus\cA},\\
       s_{H\cap\cA}\le q_{H\cap\cA}
       \end{array}
    \right\},
\end{equation}
with value \(+\infty\) if the feasible set is empty. Thus, \(\kappa_H(q)\) is the minimum Cameron--Martin norm for the prescribed threshold displacement \(q\). The function $\kappa_H(q)$ is positively homogeneous and subadditive (see Lemma~\ref{lem:cert-support-gauge-properties} in the Appendix). To account for both directions of a unit change in \(x\), define
\begin{equation}
\label{eq:cert-reference-quantities}
    K_s:=\max_{\epsilon\in\{-1,1\}}\kappa_H\!\left[
       \epsilon\left\{
       \mathbf1_H-\frac{\Sigma_{H,i}}{\sigma_i^2}
       -B_{H,\cR}\left(
          \mathbf1_\cR-\frac{\Sigma_{\cR,i}}{\sigma_i^2}
       \right)
       \right\}\right].
\end{equation}
When \(H=\varnothing\), set \(p_x=p_{\mu_i}=1\) and \(K_s=0\). The following lemma bounds \(L(p_x)\) by an affine function of \(|x-\mu_i|\) with slope \(K_s\).

\begin{lemma}[Dependence of \(p_x\) and \(L(p_x)\) on \(x\)]
\label{lm: depth propagation}
Let \(p_x\), \(p_{\mu_i}\), and \(K_s\) be defined by \eqref{eq: p_x}, \eqref{eq: p_mui}, and \eqref{eq:cert-reference-quantities}, respectively. Suppose \(p_{\mu_i}>0\) and \(K_s<\infty\). Then, for every \(x\in\RR\),
\begin{align}
    p_x
    &\ge
    \Phi(\Phi^{-1}(p_{\mu_i})-K_s|x-\mu_i|)>0,
    \label{eq:cert-reference-propagation}\\
    L(p_x)&\le L_0+K_s|x-\mu_i|,
    \label{eq:cert-reference-depth}
\end{align}
where \(L_0:=L(p_{\mu_i})\). When \(p_{\mu_i}=1\), the right-hand side of \eqref{eq:cert-reference-propagation} is interpreted as one by continuity.
\end{lemma}
The proof is given in Appendix~\ref{sec:proof-CM-depth}. Combining Lemmas~\ref{lm: CM rt bd} and~\ref{lm: depth propagation}, we now bound \(Q_*(x)\) in \eqref{eq: Q_star}, which controls ratios of conditional probabilities uniformly over the cube. For a shift \(s\in\operatorname{range}(\Gamma_{H,H})\), these lemmas give
\[
    \log\frac{p_x}
    {\Phi(\Phi^{-1}(p_x)-\|\Gamma_{H,H}^{\dagger/2}s\|_2)}
    \le
    \|\Gamma_{H,H}^{\dagger/2}s\|_2
    \{L_0+K_s|x-\mu_i|\}
    +\frac12\|\Gamma_{H,H}^{\dagger/2}s\|_2^2.
\]
To obtain a bound on \(Q_*(x)\), it remains to relate the required shift norm $\|\Gamma_{H,H}^{\dagger/2}s\|_2$ to the side length \(h(x)\). Replacing \(z\) by \(z'\) shifts the residual thresholds by \(-B_{H,\cR}(z'-z)\). The quantity \(\kappa_H(B_{H,\cR}(z'-z))\) is the minimum Cameron--Martin norm among all shifts satisfying the coordinatewise inequalities that ensure the desired event inclusion. To bound this norm per unit displacement in the selected coordinates, define
\begin{equation}
\label{eq:cert-KB}
    \bar\kappa_B
    :=\sup_{\substack{\delta\in\RR^\cR\\\|\delta\|_2\le1}}
       \kappa_H(B_{H,\cR}\delta).
\end{equation}
When \(\bar\kappa_B<\infty\), the required shift norm is at most \(\bar\kappa_B\|z'-z\|_2\), and hence at most \(\sqrt{|\cR|}\,\bar\kappa_Bh(x)\) for two points in the cube. Whenever \(\kappa_H(q)<\infty\), the minimum in \eqref{eq:cert-support-gauge} is attained by Lemma~\ref{lem:cert-support-gauge-properties}. If \(H=\varnothing\), use the zero-dimensional convention \(\kappa_H(0)=0\), so that \(\bar\kappa_B=0\).

The coefficient \(K_s\) in \eqref{eq:cert-reference-quantities} controls the growth of \(L(p_x)\) as \(x\) varies with \(z=x\mathbf1_\cR\). In contrast, \(\bar\kappa_B\) bounds the required Cameron--Martin norm per unit change in \(z\) at fixed \(x\). The following corollary compares \(\mathfrak p_{x,H}(z)\) and \(\mathfrak p_{x,H}(z')\) uniformly over the cube. On the feasible set \(F_x\), this gives \(Q(x)=Q_*(x)\) in condition~\textnormal{(ii)} of Assumption~\ref{ass:rank_adaptive_strip_tail}.
\begin{corollary}[Comparison of conditional probabilities on a cube]
\label{col: nuisance ratio}
Let \(p_{\mu_i}\), \(K_s\), and \(\bar\kappa_B\) be defined by \eqref{eq: p_mui}, \eqref{eq:cert-reference-quantities}, and \eqref{eq:cert-KB}, respectively, and set \(L_0:=L(p_{\mu_i})\). Suppose \(p_{\mu_i}>0\), \(K_s<\infty\), and \(\bar\kappa_B<\infty\). Then, for every \(x\in\RR\) and every side length \(h(x)>0\),
\begin{equation}
\label{eq:cert-nuisance-ratio}
    \mathfrak p_{x,H}(z)
    \le e^{Q_*(x)}\mathfrak p_{x,H}(z'),
    \qquad z,z'\in C_{h(x)}^\cR(x),
\end{equation}
where
\begin{equation}\label{eq:new-Q}
    Q_*(x)
    :=\sqrt{|\cR|}
      \{L_0+K_s|x-\mu_i|\}\{\bar\kappa_Bh(x)\}
      +\tfrac12|\cR|\{\bar\kappa_Bh(x)\}^2.
\end{equation}
Moreover, \(\mathfrak p_{x,H}(z)>0\) for every \(z\in C_{h(x)}^\cR(x)\).
\end{corollary}

The proof is given in Appendix~\ref{sec:proof-CM-nuisance-ratio}. Corollary~\ref{col: nuisance ratio} expresses \(Q_*(x)\) in terms of \(K_s\), \(\bar\kappa_B\), and \(L_0\). The following lemma bounds these quantities from above and \(p_{\mu_i}\) from below when \(\Gamma_{H,H}\) dominates a rank-one matrix \(\ell\ell^\top\) and the entries of \(\ell\) have the prescribed signs.

\begin{lemma}[A rank-one lower bound on the conditional covariance matrix]
\label{cor:cert-explicit-rates}
Fix a cell \((i,\cA)\) and a nonempty subset \(\cR\subseteq\cA\) with \(\sigma_i^2>0\), \(\Sigma^i_{\cR,\cR}\succ0\), and \(H\ne\varnothing\). Suppose there exist \(\ell\in\RR^H\) and \(\ell_0>0\) such that
\begin{equation}\label{eq: signed factor condition}
   \Gamma_{H,H}\succeq\ell\ell^\top,
    \qquad
    \ell_m\ge\ell_0\quad(m\in H\setminus\cA),
    \qquad
    \ell_m\le-\ell_0\quad(m\in H\cap\cA).  
\end{equation}
Set \(r:=|\cR|\) and \(\mathcal J:=\cR\cup\{i\}\), and define
\[
\begin{aligned}
    \bar\delta_H
    &:=\max_{m\in H}\sqrt{\Sigma^i_{mm}-\Gamma_{mm}},
    &\qquad
    \bar\sigma_H
    &:=\max_{m\in H}\sqrt{\Sigma_{mm}},\\
    \lambda
    &:=\lambda_{\min}^{1/2}(\Sigma^i_{\cR,\cR}),
    &
    \lambda_{\mathcal J}
    &:=\lambda_{\min}^{1/2}(\Sigma_{\mathcal J,\mathcal J}).
\end{aligned}
\]
Then \(\lambda_{\mathcal J}>0\), and
\begin{equation}
\label{eq:cert-K-anchor}
    \bar\kappa_B
    \le\frac{\bar\delta_H}{\ell_0\lambda},
    \qquad
    K_s\le
    \frac1{\ell_0}
    \left(
        1+\frac{\bar\sigma_H\sqrt{r+1}}{\lambda_{\mathcal J}}
    \right).
\end{equation}
Moreover, define
\[
\begin{aligned}
    \tau_H^2
    &:=\max_{m\in H}(\Gamma_{mm}-\ell_m^2),\\
    D_0
    &:=\max\Bigl(
       \max_{m\in H\setminus\cA}
       [-c_m(\mu_i,\mu_i\mathbf1_\cR)]_+, \quad
       \max_{m\in H\cap\cA}
       [c_m(\mu_i,\mu_i\mathbf1_\cR)]_+
    \Bigr),
\end{aligned}
\]
where \(\tau_H\ge0\) and maxima over empty index sets are taken to be zero. Then
\begin{align}
    p_{\mu_i}
    &\ge
    \frac12\Phi\left(
        -\frac{D_0+\tau_H\sqrt{2\log(2|H|)}}{\ell_0}
    \right)>0,
    \label{eq:cert-reference-factor-floor}\\
    L_0
    &\le
    L(1/4)+\frac{D_0}{\ell_0}
    +\frac{\tau_H}{\ell_0}\sqrt{2\log(2|H|)},
    \label{eq:cert-reference-factor-depth}
\end{align}
where \(L_0:=L(p_{\mu_i})\).
\end{lemma}
    The proof is given in Appendix~\ref{sec:proof-lm-cert-finite-checks}.
\begin{remark}
The quantity \(\bar\delta_H^2=\max_{m\in H}(\Sigma^i_{mm}-\Gamma_{mm})\) is the largest reduction in conditional variance from additionally conditioning on \(X_\cR\), after conditioning on \(X_i\). When \(B_{H,\cR}=0\), equivalently when \(X_H\) and \(X_\cR\) are conditionally independent given \(X_i\), one has \(\Sigma^i_{mm}-\Gamma_{mm}=0\) for every \(m\in H\). Thus \(\bar\delta_H=0\), and \eqref{eq:cert-K-anchor} gives \(\bar\kappa_B=0\), consistently with its definition. In \eqref{eq:new-Q}, the contributions of \(L_0\) and \(K_s\) are multiplied by \(\bar\kappa_B h(x)\). For i.i.d.\ \(N(0,\sigma^2)\) coordinates, the largest value of \(\ell_0\) satisfying \eqref{eq: signed factor condition} is \(\sigma/\sqrt{|H|}\), while \(K_s\asymp\sqrt{|H|}/\sigma\), \(p_{\mu_i}=2^{-|H|}\), and \(L_0\sim\sqrt{2|H|\log2}\) as \(|H|\to\infty\). Nevertheless, independence gives \(B_{H,\cR}=0\) and hence \(\bar\kappa_B=0\), so \(Q_*(x)=0\) for every \(x\). Thus the growth of \(K_s\) and \(L_0\) does not affect the bound. This is consistent with the final i.i.d.\ rate in Corollary~\ref{cor:iid_gaussian_top_gap}, which depends on \(p\) only through logarithmic factors for fixed \(k\).
\end{remark}

\subsubsection{Volume of the feasible set}
The simplest case is when every coordinate outside \(\cR\cup\{i\}\) has positive conditional variance given \(X_i\) and \(X_\cR\). The following proposition gives a sufficient condition for \(N_x\) to contain the entire cube \(C_{h(x)}^\cR(x)\), in which case the volume bound holds with \(\nu=1\).

\begin{proposition}[Positive conditional marginal variances]
\label{prop:cert-positive-conditional-variance}
Suppose \(\bar\kappa_B<\infty\) and \(\Gamma_{mm}=\Var(X_m\mid X_i,X_\cR)>0\) for every \(m\in(\cR\cup\{i\})^c\), so that \(H_0=\varnothing\). For every \(x\in\RR\) and \(0<u<h(x)\) such that \(\Leb_{|\cR|}(C_u^\cR(x)\cap N_x)>0\), we have \(C_{h(x)}^\cR(x)\subseteq N_x\) and
\begin{equation}
\label{eq:cert-full-cube-volume}
    \Leb_{|\cR|}(C_{h(x)}^\cR(x))=h(x)^{|\cR|}\ge\{h(x)-u\}^{|\cR|}.
\end{equation}
Thus \(D=C_{h(x)}^\cR(x)\) satisfies the volume bound in Assumption~\ref{ass:rank_adaptive_strip_tail}\textnormal{(iii)} with \(\nu=1\).
\end{proposition}
The proof is given in Appendix~\ref{sec:proof-positive-conditional-variance}.

When some coordinates have zero conditional variance, the volume fraction is controlled by \(\nu_B\). The following proposition gives the corresponding geometric volume bound and a convex optimization problem for finding an inscribed axis-aligned box of maximum volume.
\begin{proposition}[Volume bound using the recession cone]
\label{prop:cert-recession-LP}
For every \(x\in\RR\) and \(0<u<h(x)\) such that \(C_u^\cR(x)\cap F_x\ne\varnothing\), the Borel set
\begin{equation}
\label{eq:cert-volume-witness}
    D:=C_{h(x)}^\cR(x)\cap F_x
\end{equation}
satisfies
\begin{equation}
\label{eq:cert-LP-witness-volume}
    \Leb_{|\cR|}(D)\ge\nu_B\{h(x)-u\}^{|\cR|},
\end{equation}
where \(U=(U_\ell)_{\ell\in\cR}\) has independent \(\operatorname{Unif}(0,1)\) coordinates and
\begin{equation}
\label{eq:cert-oriented-row}
    \nu_B:=\PP(B_{H_0\setminus\cA,\cR}U\le0,\ B_{H_0\cap\cA,\cR}U\ge0).
\end{equation}
For a center \(v\in\RR^\cR\) and a vector of halfwidths \(\eta\in\RR^\cR\), consider the constraints
\begin{equation}
\label{eq:cert-box-constraints}
\begin{aligned}
    0\le\eta_\ell\le v_\ell\le1-\eta_\ell,
       &\qquad \ell\in\cR,\\
    B_{m,\cR}v\le-|B_{m,\cR}|\eta,
       &\qquad m\in H_0\setminus\cA,\\
    B_{m,\cR}v\ge|B_{m,\cR}|\eta,
       &\qquad m\in H_0\cap\cA,
\end{aligned}
\end{equation}
where \(|B_{m,\cR}|\) denotes entrywise absolute value. Every pair satisfying \eqref{eq:cert-box-constraints} gives
\begin{equation}
\label{eq:cert-box-volume}
    \nu_B\ge\prod_{\ell\in\cR}2\eta_\ell.
\end{equation}
Define the largest such box volume by
\begin{equation}
\label{eq:cert-box-optimum}
    \eta_B:=\max_{\substack{v,\eta\in\RR^\cR\\
                  \text{\eqref{eq:cert-box-constraints} holds}}}
       \prod_{\ell\in\cR}2\eta_\ell
       \le\nu_B.
\end{equation}
The maximum is attained, and
\begin{equation}
\label{eq:cert-recession-equivalence}
    \nu_B>0\quad\Longleftrightarrow\quad\eta_B>0.
\end{equation}
When \(\eta_B>0\), it can equivalently be computed from the attained convex optimization problem
\begin{equation}
\label{eq:cert-box-log-program}
    \log\eta_B
    =\max_{\substack{v,\eta\in\RR^\cR\\
                     \text{\eqref{eq:cert-box-constraints} holds}\\
                     \eta_\ell>0\ (\ell\in\cR)}}
       \sum_{\ell\in\cR}\log(2\eta_\ell).
\end{equation}
\end{proposition}
The proof is given in Appendix~\ref{sec:proof-recession-LP}. 
\begin{remark}\label{rmk: H empty nu}
If \(B_{H_0,\cR}=0\), including \(H_0=\varnothing\), then \eqref{eq:cert-oriented-row} gives \(\nu_B=1\). The row constraints in \eqref{eq:cert-box-constraints} are then vacuous, and the choice \(v=\eta=\one_\cR/2\) gives a feasible box of volume one. Together with \(\eta_B\le\nu_B\) from \eqref{eq:cert-box-optimum}, this yields \(\eta_B=\nu_B=1\).
\end{remark}

\subsubsection{Lower-tail bounds by Cameron--Martin comparison}
We now combine the preceding results to verify all three conditions of Assumption~\ref{ass:rank_adaptive_strip_tail} simultaneously. The main task is to choose a common side length \(h(x)\) that controls both the variation of the conditional density and that of the conditional probability of the remaining rank constraints. Since the resulting lower-tail bound depends inversely on \(h(x)\), the choice of the side length also determines the dependence of the bound on the model parameters. The following corollary gives an explicit choice of these quantities in terms of \(\mu\) and \(\Sigma\).
\begin{corollary}[Sufficient conditions based on Gaussian shifts]
\label{cor:cert-CM-assumption-output}
Fix a cell \((i,\cA)\) and a nonempty subset \(\cR\subseteq\cA\) with \(\sigma_i>0\) and \(\Sigma^i_{\cR,\cR}\succ0\). Put
\[
    r:=|\cR|,\qquad
    \lambda:=\lambda_{\min}^{1/2}(\Sigma^i_{\cR,\cR}),\qquad
    m_i(x):=\left|\frac{x-\mu_i}{\sigma_i}\right|.
\]
Set \(\mathcal J:=\cR\cup\{i\}\) and \(\lambda_{\mathcal J} :=\lambda_{\min}^{1/2}(\Sigma_{\mathcal J,\mathcal J})\). The assumptions imply \(\lambda_{\mathcal J}>0\).

If \(H\ne\varnothing\), suppose \eqref{eq: signed factor condition} holds, and use the quantities \(\ell_0,\bar\delta_H,\bar\sigma_H,\tau_H,D_0\) defined in Lemma~\ref{cor:cert-explicit-rates}. If \(H=\varnothing\), set
\[
    \bar\delta_H=\bar\sigma_H=\tau_H=D_0=0,
    \qquad \ell_0=\lambda.
\]
Suppose \(\nu_B>0\), where \(\nu_B\) is defined in \eqref{eq:cert-oriented-row}. Define
\begin{equation}
\label{eq:cert-CM-affine-coefficients}
\begin{aligned}
    b_0
    &:=\max\Bigg(
       \frac{\lambda+\max_{j\in\cR}|\mu_i-\mu_j|}{\lambda^2},\\
    &\hspace{3em}\frac{\bar\delta_H}{\ell_0\lambda}
       \left(
          1+\frac{L(1/4)}{\sqrt r}
          +\frac{D_0+\tau_H\sqrt{2\log(2(|H|\vee1))}}
                 {\ell_0\sqrt r}
       \right)
       \Bigg),\\
    b_1
    &:=\max\Bigg(
       \frac{\max_{j\in\cR}|\sigma_i^2-\sigma_{ij}|}
            {\sigma_i\lambda^2},\frac{\bar\delta_H\sigma_i}{\ell_0^2\lambda\sqrt r}
       \left(
          1+\frac{\bar\sigma_H\sqrt{r+1}}{\lambda_{\mathcal J}}
       \right)
       \Bigg).
\end{aligned}
\end{equation}
Then \(b_0\ge\lambda^{-1}>0\) and \(b_1\ge0\). Set
\begin{equation}
\label{eq:cert-CM-scale}
\begin{aligned}
    h(x)&:=\frac{1}{b_0+b_1m_i(x)},
    &\qquad
    \omega&:=\frac1{\max(\lambda^{-1},b_1)},\\
    \chi&:=[\omega b_0-1]_+,
    &
    Q(x)&:=r \II(\bar\delta_H > 0).
\end{aligned}
\end{equation}
With \(\nu=\nu_B\), the choices in \eqref{eq:cert-CM-scale} satisfy conditions~\textnormal{(i)}--\textnormal{(iii)} of Assumption~\ref{ass:rank_adaptive_strip_tail} for the block \(\cR\) in cell \((i,\cA)\). In particular, \eqref{eq:effective-certificate-cost} gives
\begin{equation}
\label{eq:cert-CM-assumption-parameters}
    \Lambda(x)
    =e^{1+\II(\bar\delta_H>0)}\nu_B^{-1/r}
    \le e^2\nu_B^{-1/r},
    \qquad x\in\RR.
\end{equation}
\end{corollary}
The proof is given in Appendix~\ref{sec:proof-complete-CM}.
Corollary~\ref{cor:cert-CM-assumption-output} verifies Assumption~\ref{ass:rank_adaptive_strip_tail} for an individual selected block. To derive an explicit lower-tail bound, we further impose uniform conditions on the mean differences, the relevant covariance matrices and the volume fractions across cells. The following corollary makes explicit the dependence of the resulting bound on the dimension \(p\) and the minimum selected block size \(r_0\).
\begin{corollary}[Uniform Cameron--Martin lower-tail rate]
\label{cor:cert-uniform-rate}
Let \(X\sim N_p(\mu,\Sigma)\), with \(\sigma_i^2>0\) for every \(i\), and fix \(k\in\{2,\ldots,p\}\). Suppose \eqref{eq:no_pairwise_ties} holds. For every cell \((i,\cA)\), let \(\cR\) satisfy Corollary~\ref{cor:cert-CM-assumption-output}. In that cell, write
\[
    r_{(i,\cA)}:=|\cR|,
    \qquad
    \mathcal J:=\cR\cup\{i\},
\]
and use the corresponding volume fraction \(\nu_B\) defined in \eqref{eq:cert-oriented-row}. Set
\[
    r_0:=\min_{(i,\cA)}r_{(i,\cA)},
    \qquad
    \bar\sigma:=\max_{j\in[p]}\sigma_j.
\]
Suppose that constants \(M\ge0\), \(s>0\), \(K\ge1\), and \(0<\rho\le1\) satisfy
\begin{equation}
\label{eq:cert-uniform-mean-spectrum-volume}
\begin{gathered}
    \max_{j,\ell\in[p]}|\mu_j-\mu_\ell|\le M,\\
    \lambda_{\min}(\Sigma_{\mathcal J,\mathcal J})\ge s^2,
    \qquad
    \nu_B\ge\rho^{r_{(i,\cA)}},
    \qquad\text{in every cell }(i,\cA).
\end{gathered}
\end{equation}
In every cell with \(H\ne\varnothing\), suppose also that
\begin{equation}
\label{eq:cert-uniform-covariance-condition}
    \bar\delta_H\,\bar\sigma\le K\ell_0^2,
\end{equation}
where \(\bar\delta_H\) and \(\ell_0\) are the quantities used in Lemma~\ref{cor:cert-explicit-rates} for that cell. Then, for every \(\varepsilon>0\),
\begin{align}
&\PP(X_{(1)}-X_{(k)}\le\varepsilon)\nonumber\\
&\quad\le
1\wedge\left[
   (1+e^2)\varepsilon
   \left(\sqrt{2\log(2p)}+2\sqrt{r_0}\right)
   \frac{4K(\bar\sigma+M)}{\rho s^2}
\right]^{r_0}.
\label{eq:cert-uniform-explicit-rate}
\end{align}
\end{corollary}

The proof is given in Appendix~\ref{sec:proof-uniform-CM}.

\begin{remark}[Size of the constant \(K\)]
\label{rem:CM-constant-growth}
In general, the constant \(K\) in \eqref{eq:cert-uniform-covariance-condition} may grow with the dimension. Suppose that in every cell with \(H\ne\varnothing\), condition \eqref{eq: signed factor condition} holds with \(\ell_0\ge c\bar\sigma\) for some \(c\in(0,1]\) independent of the cell and of \(p\). Since \(\bar\delta_H\le\bar\sigma\), we may then take \(K=c^{-2}\). 
\end{remark}
For independent Gaussian coordinates, the preceding bound can be sharpened considerably, particularly when \(k\) increases with \(p\). The following corollary makes the resulting dependence on \(k\) and \(p\) explicit.
\begin{corollary}[Independent Gaussian coordinates]
\label{cor:iid_gaussian_top_gap}
Fix \(2\le k\le p\). Suppose that \(X_1,\ldots,X_p\) are independent and that \(X_j\sim N(0,\sigma_j^2)\) with \(\sigma_j>0\) for every \(j\in[p]\).  Put
\[
    \underline\sigma:=\min_{j\in[p]}\sigma_j,
    \qquad
    \bar\sigma:=\max_{j\in[p]}\sigma_j,
\]
and take \(\cR=\cA\) in every cell.  Then
\begin{equation}
\label{eq:iid-certificate-parameters}
\begin{gathered}
    |\cR|=k-1,\qquad
    \Sigma^i_{\cR,\cR}=\operatorname{diag}(\sigma_j^2:j\in\cR),\qquad
    B_{H,\cR}=0,\\
    \lambda=\min_{j\in\cR}\sigma_j,\qquad
    t_x=|x|\Bigl(\frac1{k-1}\sum_{j\in\cR}\sigma_j^{-2}\Bigr)^{1/2},
\end{gathered}
\end{equation}
and Assumption~\ref{ass:rank_adaptive_strip_tail} holds with
\[
    h(x)=\frac{\lambda}{1+t_x},\qquad
    \omega=\frac{\underline\sigma^2}{\bar\sigma},\qquad
    \chi=Q=0,\qquad
    \nu=1.
\]
Consequently, for every \(\varepsilon>0\),
\begin{equation}
\label{eq:iid_exact_clipped_bound}
    \PP(X_{(1)}-X_{(k)}\le\varepsilon)
    \le
    \EE\left[
       1\wedge
       \left\{
          \frac{e\varepsilon}{\underline\sigma}
          \left(1+\frac{|X_{(k)}|}{\underline\sigma}\right)
       \right\}^{k-1}
    \right].
\end{equation}
In particular,
\begin{align}
\label{eq:iid_moment_bound}
    \PP(X_{(1)}-X_{(k)}\le\varepsilon)
    &\le
    1\wedge
    \left(\frac{e\varepsilon}{\underline\sigma}\right)^{k-1}
    \EE\left(1+\frac{|X_{(k)}|}{\underline\sigma}\right)^{k-1},\\
    \PP(X_{(1)}-X_{(k)}\le\varepsilon)
    &\le
    1\wedge
    \left[
       \frac{e\bar\sigma\varepsilon}{\underline\sigma^2}
       \left\{
          1+\sqrt{2\log\left(\frac{ep}{k \wedge (p-k+1)}\right)}
       \right.
    \right.
    \nonumber\\
\label{eq:iid_explicit_order_moment_bound}
    &\hspace{7em}
    \left.
       \left.
          {}+C\sqrt{\frac{k-1}{k \wedge (p-k+1)}}
       \right\}
    \right]^{k-1},
\end{align}
where \(C\) is universal.  For fixed \(k\), the last display is
\[
    O\left[
       \left\{
          \frac{\bar\sigma\varepsilon\sqrt{\log p}}{\underline\sigma^2}
       \right\}^{k-1}
    \right].
\]
\end{corollary}

The proof is given in Appendix~\ref{sec:proof-iid-CM}.

\section{Applications}
\label{sec:applications}
We first use the gap bounds to control the cardinality of near-optimal sets. We then apply Theorem~\ref{thm:anti_con_rank_adaptive} to Gaussian vectors with nonpositive off-diagonal covariances, including Gaussian approximations to product-multinomial frequencies, and to least-squares residuals. The first application uses sign conditions on the regression coefficients and the second uses the Cameron--Martin comparison.
\subsection{Cardinality of near-optimal sets}
\label{sec:near_optimal_cardinality}
For \(\eta\ge0\), recall the near-optimal set
\[
    \mathcal N_\eta
    :=
    \{i\in[p]:X_i\ge X_{(1)}-\eta\}.
\]
Its cardinality is related to the order-statistic gap by
\begin{equation}
\label{eq:near_optimal_gap_identity}
    \{|\mathcal N_\eta|\ge k\}
    =
    \{X_{(1)}-X_{(k)}\le\eta\},
    \qquad 2\le k\le p.
\end{equation}
For every \(\eta>0\) and each \(k\) satisfying the conditions of Theorem~\ref{thm:anti_con_rank_adaptive}, define
\begin{align*}
    \mathfrak B_k(\eta)
    &:={}
    \EE\Bigg[
       1\wedge
       \inf_{\cR\in\mathfrak R_{\iota_k,\cU_k}}
       \Bigg(
          \frac{\eta\bigl[1+\Lambda_{\iota_k,\cU_k,\cR}(X_{(k)})\bigr]}{\omega}
          \left(
             1+
             \left|
                \frac{X_{(k)}-\mu_{\iota_k}}
                     {\sigma_{\iota_k}}
             \right|
             +\chi_{\iota_k,\cU_k,\cR}
          \right)
       \Bigg)^{|\cR|}
    \Bigg].
\end{align*}
Here \((\iota_k,\cU_k)\) is the order-statistic cell defined in Theorem~\ref{thm:anti_con_rank_adaptive}, and \(\inf\varnothing:=+\infty\). Applying Theorem~\ref{thm:anti_con_rank_adaptive} gives the following straightforward tail bound for the cardinality of the near-optimal set.

\begin{corollary}[Near-optimal set cardinality]
\label{cor:near_optimal_cardinality}
Fix \(k\in\{2,\ldots,p\}\). Under the conditions of Theorem~\ref{thm:anti_con_rank_adaptive} at rank \(k\), for every \(\eta>0\),
\[
    \PP(|\mathcal N_\eta|\ge k)
    \le
    \mathfrak B_k(\eta).
\]
If these conditions hold for every \(k\in\{2,\ldots,p\}\), then, for \(\delta\in(0,1)\), let
\[
    q_\delta(\eta)
    :=
    \inf\{j\in\{1,\ldots,p-1\}:
           \mathfrak B_{j+1}(\eta)\le\delta\},
\]
with \(q_\delta(\eta)=p\) if the set is empty.  Then
\[
    \PP(|\mathcal N_\eta|\le q_\delta(\eta))\ge1-\delta.
\]
\end{corollary}

The proof is given in Appendix~\ref{sec:proof-near-optimal-cardinality}.

Combining this corollary with \eqref{eq:crude_linear_final} from Theorem~\ref{thm:linear_top_gap}, when both sets of hypotheses hold, gives
\begin{equation}
\label{eq:singleton_combined_bound}
    \PP(|\mathcal N_\eta|\ge2)
    \le
    \mathfrak B_2(\eta)
    \wedge
    \frac{\eta}{\Delta}\EE(M_X),
\end{equation}
where \(M_X\) is defined in \eqref{eq:linear-standardized-maximum}. Taking complements gives a lower bound on the probability that the near-optimal set \(\mathcal N_\eta\) is a singleton.

\begin{remark}[Comparison with diameter bounds]
\label{rem:diameter-comparison}
For a centered Gaussian process with continuous paths on a compact index set and an arbitrary continuous drift, \citet{ota2026sharp} bounds the expected squared diameter of the set of near-maximizers in the canonical pseudometric of the process.  For the finite vector \(X\), the bound reads
\[
    \EE\Bigl(\max_{i,j\in\cN_\eta}\Var(X_i-X_j)\Bigr)
    \le8\eta\,\EE\max_{j\in[p]}(X_j-\mu_j).
\]
For \(2\le k\le p\), put
\[
    \mathfrak d_k^2
    :=\min_{\substack{\mathcal J\subseteq[p]\\|\mathcal J|=k}}
       \max_{i,j\in\mathcal J}\Var(X_i-X_j).
\]
On \(\{|\cN_\eta|\ge k\}\), the squared diameter of \(\cN_\eta\) is at least \(\mathfrak d_k^2\).  If \(\mathfrak d_k>0\), Markov's inequality therefore gives
\begin{equation}
\label{eq:diameter-markov}
\begin{aligned}
     \PP(|\cN_\eta|\ge k)
    & \le\PP(\max_{i,j\in\cN_\eta}\Var(X_i-X_j)\ge\mathfrak d_k^2)
   \\
   &\le\frac{\EE(\max_{i,j\in\cN_\eta}\Var(X_i-X_j))}{\mathfrak d_k^2}
    \le\frac{8\eta}{\mathfrak d_k^2}\,
       \EE\max_{j\in[p]}(X_j-\mu_j).
\end{aligned}
\end{equation}
The results of Sections~\ref{subsec:linear_uniform_shifted_window} and~\ref{subsec:delta_free_lower_tail} go beyond \eqref{eq:diameter-markov} in two respects.  First, \eqref{eq:thm_two_sided} bounds the probability that the gap \(X_{(1)}-X_{(k)}\) lies in an arbitrary window \([t-\varepsilon,t+\varepsilon]\), uniformly in \(t\) and \(k\), whereas a bound on the diameter of \(\cN_\eta\) concerns only the window at zero.  Second, the diameter of a set is attained by a pair of its points, and \eqref{eq:diameter-markov} is accordingly linear in \(\eta\) at every rank \(k\). In Theorem~\ref{thm:anti_con_rank_adaptive}, the exponent \(|\cR|\) equals \(k-1\) whenever \(\cR=\cA\) is admissible in every cell (see Theorem~\ref{thm:negative-correlation}).
\end{remark}

\subsection{Negatively correlated vectors and conservation laws}
\label{sec:negative-correlation}

This subsection applies Theorem~\ref{thm:anti_con_rank_adaptive} to Gaussian vectors whose covariances \(\sigma_{ij}\), \(i\ne j\), are nonpositive. Such vectors are negatively associated \citep{joagdev1983negative}. This covariance structure arises naturally in models where the coordinates sum to a fixed total, as in Gaussian approximations to multinomial frequencies, net positions under pairwise exchange, row-sum scores in paired comparisons, and deviations from group means. If, in addition, every \(k\times k\) principal submatrix of \(\Sigma\) is nonsingular, the sign conditions of Proposition~\ref{prop:signed_regression_certificate} hold with \(\cR=\cA\) in every cell \((i,\cA)\). Consequently, we obtain a lower-tail bound with exponent \(k-1\), as stated in the following theorem.

\begin{theorem}[Negatively correlated Gaussian vectors]
\label{thm:negative-correlation}
Let \(X\sim N_p(\mu,\Sigma)\), with \(\sigma_i^2>0\) for every \(i\), and fix \(k\in\{2,\ldots,p\}\).  Suppose that, for some \(s>0\),
\begin{equation}
\label{eq:negcorr-hypotheses}
    \sigma_{ij}\le0\quad(i\ne j),
    \qquad
    \lambda_{\min}(\Sigma_{\mathcal J,\mathcal J})\ge s^2
    \quad\text{for every }\mathcal J\subseteq[p]
    \text{ with }|\mathcal J|=k.
\end{equation}
Put
\begin{equation}
\label{eq:negcorr-parameters}
\begin{aligned}
    \bar\sigma&:=\max_{j\in[p]}\sigma_j,
    &\qquad
    M&:=\max_{j,\ell\in[p]}|\mu_j-\mu_\ell|,\\
    \omega&:=\frac{s^2}{2\bar\sigma},
    &
    \chi_{i,\cA}&:=\frac1s\max_{j\in\cA}|\mu_i-\mu_j|
\end{aligned}
\end{equation}
for every cell \((i,\cA)\).  Then the following hold.
\begin{enumerate}[label=\textnormal{(\alph*)},leftmargin=2.2em]
\item The no-tie condition \eqref{eq:no_pairwise_ties} holds.  In every cell \((i,\cA)\), the matrix \(\Sigma^i_{\cA,\cA}\) is positive definite with \(s\le\lambda_{\min}^{1/2}(\Sigma^i_{\cA,\cA})\le\bar\sigma\), and the regression matrix \eqref{eq:cert-regression-matrix} with \(\cR=\cA\) satisfies \(B^i_{(\cA\cup\{i\})^c,\cA}\le0\) entrywise.
\item Assumption~\ref{ass:rank_adaptive_strip_tail} holds at rank \(k\) with the constant \(\omega\) in \eqref{eq:negcorr-parameters}, the families \(\mathfrak R_{i,\cA}=\{\cA\}\), and
\[
    h(x)=\frac{\lambda}{1+t_x},
    \qquad
    \chi=\chi_{i,\cA},
    \qquad
    Q\equiv0,
    \qquad
    \nu=1
\]
in every cell, where \(\lambda\) and \(t_x\) are defined in \eqref{eq:cert-active-quantities} with \(\cR=\cA\).  In particular, \(\Lambda_{i,\cA,\cA}\equiv e\) in \eqref{eq:effective-certificate-cost}.
\item For every \(\varepsilon>0\),
\begin{align}
    &\PP(|\cN_\varepsilon|\ge k)
    =\PP(X_{(1)}-X_{(k)}\le\varepsilon)\nonumber\\
    &\quad\le
    \EE\Biggl[
       1\wedge
       \Biggl\{
          \frac{(1+e)\varepsilon}{\omega}
          \Biggl(
             1+\left|\frac{X_{(k)}-\mu_{\iota_k}}{\sigma_{\iota_k}}\right|
             +\chi_{\iota_k,\cU_k}
          \Biggr)
       \Biggr\}^{k-1}
    \Biggr]
    \label{eq:negcorr-cellwise-bound}\\
    &\quad\le
    1\wedge
    \Biggl[
       \frac{2(1+e)\bar\sigma\varepsilon}{s^2}
       \Biggl(
          1+\frac Ms+\sqrt{2\log(2p)}+2\sqrt{k-1}
       \Biggr)
    \Biggr]^{k-1}.
    \label{eq:negcorr-explicit-bound}
\end{align}
\end{enumerate}
\end{theorem}

The proof is given in Appendix~\ref{sec:proof-negative-correlation}. The expectation in \eqref{eq:negcorr-cellwise-bound} is the quantity \(\mathfrak B_k(\varepsilon)\) of Section~\ref{sec:near_optimal_cardinality} for this class, so Corollary~\ref{cor:near_optimal_cardinality} applies at every rank at which \eqref{eq:negcorr-hypotheses} holds.  The proof uses the sign condition in \eqref{eq:negcorr-hypotheses} to verify hypothesis \eqref{eq:cert-regression-signs} of Proposition~\ref{prop:signed_regression_certificate}, from which the bounds follow.  Under this sign condition alone, \(\sigma_j-\sigma_{ij}/\sigma_j\ge\sigma_j\) for \(i\ne j\), so \(\Delta\ge\min_j\sigma_j>0\), and Theorem~\ref{thm:linear_top_gap} also applies, at every rank and for every shifted window. 

We illustrate Theorem~\ref{thm:negative-correlation} with a concrete singular model.  Let \(V_1,\ldots,V_m\) be a partition of \([p]\) into blocks of sizes \(p_b:=|V_b|\ge2\), let \(n_1,\ldots,n_m>0\) be integers, and let \(\pi_j>0\), \(j\in[p]\), satisfy \(\sum_{j\in V_b}\pi_j=1\) for every \(b\in[m]\).  Write \(\pi_{V_b}:=(\pi_j)_{j\in V_b}\), and let \(X\sim N_p(\mu,\Sigma)\), where \(\Sigma\) is block diagonal with respect to this partition, with diagonal blocks
\begin{equation}
\label{eq:multinomial-covariance}
    \Sigma_{V_b,V_b}
    =n_b^{-1}\bigl\{\operatorname{diag}(\pi_{V_b})
        -\pi_{V_b}\pi_{V_b}^\top\bigr\},
    \qquad b\in[m].
\end{equation}
Thus \(\sigma_j^2=n_b^{-1}\pi_j(1-\pi_j)\) and \(\sigma_{j\ell}=-n_b^{-1}\pi_j\pi_\ell\) for distinct \(j,\ell\in V_b\), and coordinates in different blocks are independent. Since there are $m$ blocks, \(\Sigma\) has rank \(p-m\). Under product-multinomial sampling \citep{bishop1975discrete}, independent samples of sizes \(n_1,\ldots,n_m\) are drawn from \(m\) populations, with category probabilities \(\pi_{V_b}\) in population \(b\). The vector of relative frequencies in \(V_b\) has mean \(\pi_{V_b}\), covariance \(\Sigma_{V_b,V_b}\) in \eqref{eq:multinomial-covariance}, and is asymptotically normal as \(n_b\to\infty\). Thus, with \(\mu_j=\pi_j\), \(X\) provides a Gaussian approximation to the observed relative frequencies. The event \(\{|\cN_\varepsilon|\ge k\}\) represents a near-tie for the lead, with at least \(k\) categories within \(\varepsilon\) of the largest frequency \(X_{(1)}\). For \(m=1\), this is the classical multinomial selection problem of identifying the most probable category by the largest observed frequency \citep{bechhofer1959single}. Applications include ranking candidates or parties in opinion polls \citep{hung2019rank,bazylik2025finite} and selecting the system most likely to win in simulation experiments \citep{miller1998efficient}. Corollary~\ref{cor:product-multinomial} bounds the Gaussian probability of such a near-tie by a multiple of \(\varepsilon^{k-1}\) for fixed \(k\) smaller than the number of categories in each block.

\begin{corollary}[Product-multinomial limits]
\label{cor:product-multinomial}
Let \(X\sim N_p(\mu,\Sigma)\) with \(\Sigma\) as in \eqref{eq:multinomial-covariance}, and put
\[
    \pi_{b,*}:=\min_{j\in V_b}\pi_j,
    \qquad
    p_*:=\min_{b\in[m]}p_b.
\]
\begin{enumerate}[label=\textnormal{(\roman*)},leftmargin=2.2em]
\item Let \(2\le k\le p_*-1\).  Then \eqref{eq:negcorr-hypotheses} holds with
\begin{equation}
\label{eq:multinomial-scale}
    s^2=\min_{b\in[m]}\frac{(p_b-k)\pi_{b,*}^2}{n_b},
\end{equation}
and \eqref{eq:negcorr-cellwise-bound} and \eqref{eq:negcorr-explicit-bound} hold with this \(s\).
\item Let \(m=1\), \(\pi_j=1/p\) for every \(j\in[p]\), and \(\mu=0\). Fix \(k\ge2\) and \(t>0\), and put \(\varepsilon_p:=t/\sqrt{2n_1p\log p}\), where \(n_1>0\) may depend on \(p\).  Then, as \(p\to\infty\),
\begin{equation}
\label{eq:multinomial-sharpness}
    \PP(|\cN_{\varepsilon_p}|\ge k)
    \longrightarrow(1-e^{-t})^{k-1},
\end{equation}
while the right-hand side of \eqref{eq:negcorr-explicit-bound}, evaluated at \(\varepsilon=\varepsilon_p\) with \(s\) as in \eqref{eq:multinomial-scale}, converges to \(1\wedge\{2(1+e)t\}^{k-1}\).
\end{enumerate}
\end{corollary}

The proof is given in Appendix~\ref{sec:proof-product-multinomial}. Part~\textnormal{(i)} applies Theorem~\ref{thm:anti_con_rank_adaptive} to a covariance of rank \(p-m\).  The limit in part~\textnormal{(ii)} shows that the exponent \(k-1\) and the factor \(\sqrt{\log p}\) in \eqref{eq:negcorr-explicit-bound} cannot be improved in general.

\subsection{Overlapping linear constraints and least-squares residuals}
\label{sec:residual-vectors}

Theorem~\ref{thm:negative-correlation} requires every off-diagonal covariance to be nonpositive.  This fails for many singular Gaussian vectors, such as the residuals of a least-squares fit, whose off-diagonal covariances may have either sign.  This subsection treats such vectors using the Cameron--Martin bound in Corollary~\ref{cor:cert-uniform-rate}. Theorem~\ref{thm:common-level} replaces the sign condition by a condition on regression coefficients: when any coordinate is regressed on any \(k\) others, the coefficients sum to at most a constant smaller than one.  Together with a uniform positive lower bound on the smallest eigenvalues of all \(k\times k\) principal submatrices of \(\Sigma\), as in Theorem~\ref{thm:negative-correlation}, this again gives exponent \(k-1\), with \(p\) entering only through \(\sqrt{\log p}\).  Corollary~\ref{cor:residual-vector} verifies the two conditions for least-squares residuals when \(k\) times the largest leverage is at most \(1/4\).

\begin{theorem}[Gap bound under a condition on sums of regression coefficients]
\label{thm:common-level}
Let \(X\sim N_p(\mu,\Sigma)\) and fix \(k\in\{2,\ldots,p\}\).  Suppose that, for some \(s>0\) and \(\eta\in(0,1]\), every \(\mathcal J\subseteq[p]\) with \(|\mathcal J|=k\) satisfies
\begin{equation}
\label{eq:common-level-hypotheses}
    \lambda_{\min}(\Sigma_{\mathcal J,\mathcal J})\ge s^2,
    \qquad
    \Sigma_{m,\mathcal J}\Sigma_{\mathcal J,\mathcal J}^{-1}
    \mathbf 1_{\mathcal J}\le1-\eta
    \quad\text{for every }m\in[p]\setminus\mathcal J.
\end{equation}
Put \(\bar\sigma:=\max_{j\in[p]}\sigma_j\) and \(M:=\max_{j,\ell\in[p]}|\mu_j-\mu_\ell|\).  Let \(G\sim N(0,1)\) be independent of \(X\), and put \(\widetilde X:=X+(\bar\sigma s/\sqrt k)^{1/2}G\mathbf 1_{[p]}\). Then the following hold.
\begin{enumerate}[label=\textnormal{(\alph*)},leftmargin=2.2em]
\item For \(\widetilde X\), the block \(\cR=\cA\) satisfies the hypotheses of Corollary~\ref{cor:cert-CM-assumption-output} in every cell \((i,\cA)\).  Every coordinate outside \(\cA\cup\{i\}\) has positive conditional variance given \((\widetilde X_i,\widetilde X_\cA)\), so that \(H_0=\varnothing\), \(H=(\cA\cup\{i\})^c\), \(H\cap\cA=\varnothing\), and \(\nu_B=1\). When \(H\ne\varnothing\), \eqref{eq: signed factor condition} holds with
\begin{equation}
\label{eq:common-level-margin}
    \ell_0^2
    =\frac{\eta^2\,\bar\sigma s/\sqrt k}{1+\sqrt k\,\bar\sigma/s}.
\end{equation}
\item The vector \(\widetilde X\) satisfies the hypotheses of Corollary~\ref{cor:cert-uniform-rate} with \(r_0=k-1\), \(\rho=1\), the constants \(M\) and \(s\), and \(\eta^{-2}(1+\sqrt k\,\bar\sigma/s)^2\) in place of \(K\). Consequently, for every \(\varepsilon>0\),
\begin{align}
    &\PP(|\cN_\varepsilon|\ge k)
    =\PP(X_{(1)}-X_{(k)}\le\varepsilon)\nonumber\\
    &\quad\le
    1\wedge
    \Biggl[
       \frac{4(1+e^2)(\sqrt2\,\bar\sigma+M)\varepsilon}{\eta^2s^2}
       \Bigl(1+\frac{\sqrt k\,\bar\sigma}{s}\Bigr)^2\Bigl(\sqrt{2\log(2p)}+2\sqrt{k-1}\Bigr)
    \Biggr]^{k-1}.
    \label{eq:common-level-bound}
\end{align}
\end{enumerate}
\end{theorem}

The proof is given in Appendix~\ref{sec:proof-common-level}.  The second condition in \eqref{eq:common-level-hypotheses} concerns the linear regression of one coordinate on \(k\) others: a common unit displacement of the \(k\) conditioning coordinates raises the conditional mean of every other coordinate by at most \(1-\eta\). The condition holds with \(\eta=1\) when the coordinates are independent, because then \(\Sigma_{m,\mathcal J}=0\).  It also holds with \(\eta=1\) under the sign condition in \eqref{eq:negcorr-hypotheses}.  Indeed, \(\Sigma_{\mathcal J,\mathcal J}\) is then positive definite with nonpositive off-diagonal entries, so \(\Sigma_{\mathcal J,\mathcal J}^{-1}\) is entrywise nonnegative by Lemma~\ref{lem:stieltjes-inverse}, and \(\sigma_{mj}\le0\) for every \(j\in\mathcal J\) because \(m\notin\mathcal J\).  Hence
\[
    \Sigma_{m,\mathcal J}\Sigma_{\mathcal J,\mathcal J}^{-1}
    \mathbf 1_{\mathcal J}
    =\sum_{j,\ell\in\mathcal J}
      \sigma_{mj}\,(\Sigma_{\mathcal J,\mathcal J}^{-1})_{j\ell}
    \le0.
\]
In general, since \(\|\Sigma_{\mathcal J,\mathcal J}^{-1}\mathbf 1_{\mathcal J}\|_2 \le\sqrt k/s^2\), it holds whenever
\begin{equation}
\label{eq:common-level-sufficient}
    \sqrt k\,\|\Sigma_{m,\mathcal J}\|_2\le(1-\eta)s^2
    \qquad\text{for every }m\in[p]\setminus\mathcal J.
\end{equation}

We apply Theorem~\ref{thm:common-level} to residual vectors.  Let \(\mathcal L\subseteq\RR^p\) be a linear subspace of dimension \(d\), let \(\Pi\) be the orthogonal projection onto \(\mathcal L\), let \(\sigma_0>0\), and let
\begin{equation}
\label{eq:residual-law}
    X\sim N_p\bigl(\mu,\ \sigma_0^2(I_p-\Pi)\bigr).
\end{equation}
This is the law of the residual vector \(Y-\Pi Y\) of the least-squares fit of \(Y\sim N_p(\theta,\sigma_0^2I_p)\) to the model space \(\mathcal L\), with \(\mu=(I_p-\Pi)\theta\).  The diagonal entries \(\Pi_{jj}\) are the leverages of the fit, and \(\sum_{j\in[p]}\Pi_{jj}=d\). The covariance has rank \(p-d\), and its off-diagonal entries \(-\sigma_0^2\Pi_{j\ell}\) take both signs in general.  The set \(\cN_\varepsilon\) consists of the cases whose residuals lie within \(\varepsilon\) of the largest residual; these are the candidates for the most outlying case.

\begin{corollary}[Residuals of a linear fit]
\label{cor:residual-vector}
Let \(X\) have the law \eqref{eq:residual-law}, put \(\Pi_{\max}:=\max_{j\in[p]}\Pi_{jj}\), and let \(k\in\{2,\ldots,p\}\) satisfy \(k\Pi_{\max}\le1/4\).  Then \(\bar\sigma := \max_{j\in[p]}\sigma_j\le\sigma_0\), and \eqref{eq:common-level-hypotheses} holds with
\begin{equation}
\label{eq:residual-constants}
    s^2=\sigma_0^2(1-k\Pi_{\max})\ge\frac34\sigma_0^2,
    \qquad
    \eta=\frac{1-2k\Pi_{\max}}{1-k\Pi_{\max}}\ge\frac23.
\end{equation}
Consequently, for every \(\varepsilon>0\),
\begin{equation}
\label{eq:residual-bound}
    \PP(|\cN_\varepsilon|\ge k)
    \le
    1\wedge
    \Biggl[
       c_k
       \Bigl(\sqrt2+\frac M{\sigma_0}\Bigr)
       \frac{\varepsilon}{\sigma_0}
       \Bigl(\sqrt{2\log(2p)}+2\sqrt{k-1}\Bigr)
    \Biggr]^{k-1},
\end{equation}
where \(c_k:=12(1+e^2)(1+2\sqrt{k/3})^2\) and \(M=\max_{j,\ell\in[p]}|\mu_j-\mu_\ell|\).
\end{corollary}

The proof is given in Appendix~\ref{sec:proof-residual-vector}.  Since \(\sum_{j\in[p]}\Pi_{jj}=d\), the condition \(k\Pi_{\max}\le1/4\) allows \(d\) as large as \(p/(4k)\), so for fixed \(k\) the number of linear constraints may be proportional to \(p\).  The bound \eqref{eq:residual-bound} is uniform over all model spaces with \(k\Pi_{\max}\le1/4\), and it depends on \(\theta\) only through the largest absolute difference \(M\) between entries of \((I_p-\Pi)\theta\); in particular \(M=0\) when \(\theta\in\mathcal L\). The following example specializes Corollary~\ref{cor:residual-vector} to the residuals of the additive fit to a \(p_1\times p_2\) table with independent \(N(\theta_{ab},\sigma_0^2)\) entries.
\begin{example}[Two-way layout]
\label{ex:two-way-layout}
Let \(p=p_1p_2\) with \(p_1,p_2\ge2\), index the coordinates by the cells \((a,b)\in[p_1]\times[p_2]\) of a table, and let \(Y=(Y_{ab})\) be a table with independent entries \(Y_{ab}\sim N(\theta_{ab},\sigma_0^2)\). The residuals of the additive fit to \(Y\) are \(X_{ab}=Y_{ab}-\bar Y_{a\cdot}-\bar Y_{\cdot b}+\bar Y_{\cdot\cdot}\), where bars denote averages over the indices replaced by dots, and
\begin{equation}
\label{eq:two-way-covariance}
    \Cov(X_{ab},X_{a'b'})
    =\sigma_0^2
     \Bigl(\II(a=a')-\frac1{p_1}\Bigr)
     \Bigl(\II(b=b')-\frac1{p_2}\Bigr).
\end{equation}
Two distinct cells in the same row or in the same column are negatively correlated, and two cells in different rows and different columns have covariance \(\sigma_0^2/(p_1p_2)>0\).  Every leverage equals \((p_1+p_2-1)/(p_1p_2)<1/p_1+1/p_2\).  Hence \eqref{eq:residual-bound} holds, with \(p=p_1p_2\), at every rank \(2\le k\le\min(p_1,p_2)/8\).  
\end{example}
The verification is given in Appendix~\ref{sec:proof-residual-vector}.
\section{Conclusion}
\label{sec:conclusion}
We have studied the probability that at least \(k\) coordinates of a Gaussian vector lie within a prescribed distance of its maximum, or equivalently, the lower tail of the gap \(X_{(1)}-X_{(k)}\), allowing for a singular covariance matrix. When the regression coefficient of any one coordinate on another is less than one, Theorem~\ref{thm:linear_top_gap} bounds the probability that the gap lies in an arbitrary interval linearly in the length of the interval, uniformly in \(k\). For intervals of the form \([0,\eta]\), Theorem~\ref{thm:anti_con_rank_adaptive} establishes a polynomial lower-tail bound under more general conditions, without imposing this restriction on the regression coefficients. The exponent of \(\eta\) is determined by the size of an admissible subset of the \(k-1\) coordinates above the \(k\)th largest value and may vary across cells. We provide two alternative certificates for verifying the general assumption in terms of the mean vector and covariance matrix, based on sign conditions on the regression coefficients and a Cameron--Martin comparison, respectively. As applications of the general theorem, we obtain the exponent \(k-1\) for Gaussian vectors with nonpositive off-diagonal covariances and nonsingular \(k\times k\) principal submatrices of the covariance matrix, as well as for least-squares residuals with independent Gaussian errors of common variance and sufficiently small leverages. The Gaussian model for equiprobable multinomial categories shows that neither the exponent \(k-1\) nor the factor \(\sqrt{\log p}\) in the former bound can be improved in general.

We mention three directions for further work. The first is to extend our results to the statistics that the Gaussian vectors approximate, such as multinomial frequencies or least-squares residuals with non-Gaussian errors. In high-dimensional central limit theorems \citep{cck2013aos,cck2022improvedbootstrap}, anti-concentration inequalities for the approximating Gaussian statistic allow one to translate bounds on the approximation error for smooth test functions into bounds in Kolmogorov distance. The bounds obtained here could serve a similar purpose for gaps between order statistics, much as the anti-concentration inequalities for differences of maxima in \citet{belloni2024difference} were used to establish a central limit theorem for maximizers of discrete empirical processes. The second direction concerns other functionals of the order statistics. Our decomposition, which conditions on the coordinate attaining \(X_{(k)}\), may be adapted to gaps \(X_{(j)}-X_{(k)}\) for \(1<j<k\), where the \(j-1\) coordinates above \(X_{(j)}\) impose additional rank constraints, and to the joint distribution of several gaps. The third direction is to extend our results to Gaussian processes on infinite index sets, where a natural analogue of the cardinality of the set of near-maximizers is its covering number in the canonical pseudometric. Such bounds would complement the diameter bounds of \citet{ota2026sharp}.

\begin{acks}[Acknowledgments]
The author formulated the research problem and wrote the original proofs of the main results. AI tools, including ChatGPT and Claude, were then used to improve these proofs, to help develop the applications and their proofs, and to revise the exposition. The author has proofread, verified, and revised all proofs, and assumes full responsibility for the content of the paper.
\end{acks}
\begin{supplement}
\stitle{Supplement to ``Near-optimal clusters in dependent Gaussian vectors''}
\sdescription{The supplement consists of Appendices A--F. It contains the proofs of all results stated in this paper, together with the auxiliary lemmas used in these proofs.}
\end{supplement}

\bibliographystyle{imsart-nameyear}
\bibliography{sn-bibliography}

\clearpage
\begin{center}
{\large\bfseries SUPPLEMENT TO ``NEAR-OPTIMAL CLUSTERS IN DEPENDENT GAUSSIAN VECTORS''\par}
\vspace{2ex}
{\scshape By Shuting Shen\par}
\vspace{1ex}
{\itshape Department of Statistics and Data Science, National University of Singapore\par}
\end{center}
\vspace{2ex}

\noindent This supplement contains the proofs of the results stated in the main text. Appendix~\ref{app:kernel-preliminaries} collects measurability properties of Gaussian kernels. Appendices~\ref{app:linear-proofs}, \ref{app:lower-tail-proofs} and~\ref{app:certificate-proofs} prove the results of Sections~\ref{subsec:linear_uniform_shifted_window}, \ref{subsec:delta_free_lower_tail} and~\ref{subsec:lower-tail-certificates}, respectively. Appendix~\ref{app:application-proofs} proves the results of Section~\ref{sec:applications}, and Appendix~\ref{app:auxiliary-claim-proofs} proves the auxiliary lemmas.

\appendix
\section{Measurable Gaussian kernels}
\label{app:kernel-preliminaries}
\begin{lemma}[Measurable sections and parameterized kernel integrals]
\label{lem:measurable-kernel-sections}
Let \(E\subseteq\RR^a\) and \(F\subseteq\RR^b\) be Borel sets, and let \(\mathsf K\) be a probability kernel from \(E\) to \(F\).  If \(H\in\cB(E\times F)\) and \(H_x=\{y\in F:(x,y)\in H\}\), then
\[
    x\longmapsto\mathsf K(x,H_x)
\]
is Borel.  If \(g:E\times F\to[0,\infty]\) is Borel, then
\[
    x\longmapsto\int_F g(x,y)\,\mathsf K(x,dy)
\]
is Borel.
\end{lemma}
\begin{lemma}[Canonical conditional Gaussian kernel]
\label{lem:canonical-Gaussian-kernel}
Let \((Y,Z)\) be jointly Gaussian, with means \((\mu_Y,\mu_Z)\), and suppose \(\Sigma_{YY}:=\operatorname{Cov}(Y)\succ0\).  Define
\[
    m(z):=\mu_Z+\Sigma_{ZY}\Sigma_{YY}^{-1}(z-\mu_Y),
    \qquad
    V:=\Sigma_{ZZ}-\Sigma_{ZY}\Sigma_{YY}^{-1}\Sigma_{YZ},
\]
and \(\mathsf K(z,\cdot)=N(m(z),V)\).  Then \(\mathsf K\) is a probability kernel and a regular conditional distribution of \(Z\) given \(Y=z\).
\end{lemma}
\subsection{Proof of Lemma~\ref{lem:measurable-kernel-sections}}
The product Borel sigma-field satisfies
\[
    \cB(E\times F)
    =\sigma\{C\times D:C\in\cB(E),\ D\in\cB(F)\}.
\]
Moreover, for each \(x\in E\), the map \(y\mapsto(x,y)\) is continuous, so \(H_x\in\cB(F)\) whenever \(H\in\cB(E\times F)\). Thus \(\mathsf K(x,H_x)\) is well defined.

Define
\[
    \mathscr D
    :=\{H\in\cB(E\times F):
         x\mapsto\mathsf K(x,H_x)\text{ is Borel}\}.
\]
We first show that \(\mathscr D\) is a Dynkin system. Since \(\mathsf K(x,F)=1\), we have \(E\times F\in\mathscr D\). For \(H\in\mathscr D\), taking complements relative to \(E\times F\) gives
\[
    \mathsf K(x,(H^c)_x)
    =\mathsf K(x,F\setminus H_x)
    =1-\mathsf K(x,H_x),
\]
and hence \(H^c\in\mathscr D\). If \((H_n)_{n\ge1}\) are pairwise disjoint members of \(\mathscr D\), then, for each \(x\in E\), the sections \(((H_n)_x)_{n\ge1}\) are pairwise disjoint, and countable additivity yields
\[
    \mathsf K\left(x,\left(\bigcup_{n\ge1}H_n\right)_x\right)
    =\sum_{n\ge1}\mathsf K(x,(H_n)_x).
\]
The right-hand side is Borel as the pointwise limit of its Borel partial sums. Therefore \(\bigcup_{n\ge1}H_n\in\mathscr D\), proving the Dynkin property.

For \(C\in\cB(E)\) and \(D\in\cB(F)\),
\[
    \mathsf K(x,(C\times D)_x)
    =\mathbf1_C(x)\mathsf K(x,D),
\]
which is Borel by the defining measurability property of the kernel. Thus \(\mathscr D\) contains the measurable rectangles, a \(\pi\)-system generating \(\cB(E\times F)\). The \(\pi\)--\(\lambda\) theorem gives \(\mathscr D=\cB(E\times F)\), proving the first assertion.

For the second assertion, if \(g=\mathbf1_H\) with \(H\in\cB(E\times F)\), then
\[
    \int_F g(x,y)\,\mathsf K(x,dy)=\mathsf K(x,H_x),
\]
which is Borel by the first assertion. By linearity, the same conclusion holds for every nonnegative Borel simple function. For a general nonnegative Borel function \(g\), choose nonnegative Borel simple functions \(g_n\uparrow g\). For every \(x\in E\), the monotone convergence theorem gives
\[
    \int_F g(x,y)\,\mathsf K(x,dy)
    =\lim_{n\to\infty}\int_F g_n(x,y)\,\mathsf K(x,dy).
\]
The right-hand side is a pointwise limit of Borel functions and is therefore Borel.

\subsection{Proof of Lemma~\ref{lem:canonical-Gaussian-kernel}}
Let
\[
    R:=Z-\mu_Z-\Sigma_{ZY}\Sigma_{YY}^{-1}(Y-\mu_Y).
\]
The pair \((R,Y)\) is jointly Gaussian and
\[
    \operatorname{Cov}(R,Y)
    =\Sigma_{ZY}-\Sigma_{ZY}\Sigma_{YY}^{-1}\Sigma_{YY}=0.
\]
Direct covariance calculation gives
\begin{equation}
\label{eq:canonical-residual-covariance}
    \operatorname{Cov}(R)
    =\Sigma_{ZZ}-\Sigma_{ZY}\Sigma_{YY}^{-1}\Sigma_{YZ}=V,
    \qquad Z=m(Y)+R.
\end{equation}
Joint Gaussianity and zero covariance imply that \(R\) and \(Y\) are independent. Equation~\eqref{eq:canonical-residual-covariance} also gives \(R\sim N(0,V)\).

Let \(\gamma_V\) be the centered Gaussian probability measure with covariance \(V\).  For \(B\in\cB(\RR^{\dim Z})\),
\begin{equation}
\label{eq:canonical-kernel-residual-integral}
    \mathsf K(z,B)
    =\int\mathbf1_B(m(z)+r)\,\gamma_V(dr).
\end{equation}
For each fixed \(z\), this is a probability measure in \(B\).  The map \((z,r)\mapsto\mathbf1_B(m(z)+r)\) is Borel because \(m\) is affine; Lemma~\ref{lem:measurable-kernel-sections} makes \(z\mapsto\mathsf K(z,B)\) Borel.  Thus \(\mathsf K\) is a probability kernel.

For Borel sets \(A\subseteq\RR^{\dim Y}\) and \(B\subseteq\RR^{\dim Z}\), independence of \(Y\) and \(R\), followed by Tonelli's theorem, yields
\begin{align}
\label{eq:canonical-kernel-disintegration}
    \PP(Y\in A,Z\in B)
    &=\EE(\mathbf1_A(Y)\mathbf1_B(m(Y)+R)) \nonumber\\
    &=\int_A\int
       \mathbf1_B(m(y)+r)\,\gamma_V(dr)\,\PP_Y(dy) \nonumber\\
    &=\int_A\mathsf K(y,B)\,\PP_Y(dy).
\end{align}
Equation~\eqref{eq:canonical-kernel-disintegration} is the defining identity of a regular conditional distribution.

\section{Proofs for the linear anti-concentration bound}
\label{app:linear-proofs}
The proof of Theorem~\ref{thm:linear_top_gap} proceeds by decomposing the gap event according to the coordinate attaining the maximum. Gaussian regression then expresses each component as an upper-tail event for the corresponding coordinate, with a threshold independent of that coordinate. We first establish two lemmas: the first justifies integration over such thresholds, and the second establishes the threshold representation.

\begin{lemma}[Integration over an independent Gaussian threshold]
\label{lem:linear-independent-threshold}
Let \(Y\sim N(\mu,\sigma^2)\), where \(\sigma>0\), and let \(W\) be an \(\RR^d\)-valued random vector independent of \(Y\). Let \(\phi_Y\) and \(\overline\Phi_Y\) denote the density and survival function of \(Y\).  Suppose that \(T:[0,\infty)\times\RR^d\to\RR\) is Borel and, for every \(w\in\RR^d\), the function \(u\mapsto T(u,w)\) is nondecreasing and \(L\)-Lipschitz, where \(L<\infty\) is independent of \(w\). Then the functions
\[
    u\longmapsto\EE(\overline\Phi_Y(T(u,W))),
    \qquad
    u\longmapsto\EE(\phi_Y(T(u,W)))
\]
are Borel.  For every \(u\ge0\),
\begin{align}
    \PP(Y\ge T(u,W))
    &=\EE(\overline\Phi_Y(T(u,W))),
    \label{eq:linear-independent-threshold-tail}\\
    \EE(\phi_Y(T(u,W)))
    &=\EE\left[
       \frac{Y-\mu}{\sigma^2}\,
       \II(Y\ge T(u,W))
    \right].
    \label{eq:linear-independent-threshold-moment}
\end{align}
Moreover, for every \(0\le a<b\),
\begin{align}
    0
    &\le
    \EE(\overline\Phi_Y(T(a,W))
          -\overline\Phi_Y(T(b,W)))\le
    L\int_a^b\EE(\phi_Y(T(u,W)))\,du.
    \label{eq:linear-independent-threshold-interval}
\end{align}
\end{lemma}

\begin{proof}
The functions \((u,w)\mapsto\overline\Phi_Y(T(u,w))\) and \((u,w)\mapsto\phi_Y(T(u,w))\) are nonnegative and Borel. Lemma~\ref{lem:measurable-kernel-sections}, applied to the law \(\PP_W\) of \(W\), shows that \(u\mapsto\EE[\overline\Phi_Y(T(u,W))]\) and \(u\mapsto\EE[\phi_Y(T(u,W))]\) are Borel measurable. For fixed \(u\), the set
\[
    \{(y,w):y\ge T(u,w)\}
\]
is Borel.  Independence between $W$ and $Y$, followed by Tonelli's theorem, gives
\[
    \PP(Y\ge T(u,W))
    =\int_{\RR^d}\int_{T(u,w)}^\infty
       \phi_Y(y)\,dy\,\PP_W(dw),
\]
which is \eqref{eq:linear-independent-threshold-tail}.

Since \(\phi_Y'(y)=-(y-\mu)\phi_Y(y)/\sigma^2\) and \(\phi_Y(y)\to0\) as \(y\to\infty\),
\begin{equation}
\label{eq:linear-Gaussian-tail-first-moment}
    \int_c^\infty\frac{y-\mu}{\sigma^2}\phi_Y(y)\,dy
    =\phi_Y(c),
    \qquad c\in\RR.
\end{equation}
The signed integrand is absolutely integrable under the product law, because
\[
    \int_{\RR^d}\int_{\RR}
       \left|\frac{y-\mu}{\sigma^2}\right|
       \II(y\ge T(u,w))\phi_Y(y)\,dy\,\PP_W(dw)
    \le\frac1\sigma\sqrt{\frac2\pi}<\infty.
\]
Fubini's theorem therefore applies to this signed integral.  In particular, by independence, a version of the conditional expectation given \(W\) is
\[
\begin{aligned}
    &\EE\left[
       \frac{Y-\mu}{\sigma^2}\,
       \II(Y\ge T(u,W))
       \,\middle|\,W
    \right]\\
    &\qquad=
    \int_{T(u,W)}^\infty
       \frac{y-\mu}{\sigma^2}\phi_Y(y)\,dy
    =\phi_Y(T(u,W)).
\end{aligned}
\]
Taking expectations proves \eqref{eq:linear-independent-threshold-moment}.

For the last assertion \eqref{eq:linear-independent-threshold-interval}, fix \(w\in\RR^d\).  On \([a,b]\), the function \(T(\,\cdot\,,w)\) is absolutely continuous, and its derivative belongs to \([0,L]\) at Lebesgue-almost every point. The chain rule for absolutely continuous functions and the fundamental theorem of calculus yield
\[
\begin{aligned}
    0
    &\le\overline\Phi_Y(T(a,w))
          -\overline\Phi_Y(T(b,w))\\
    &=\int_a^b
       \phi_Y(T(u,w))\,\frac{d}{du}T(u,w)\,du\\
    &\le L\int_a^b\phi_Y(T(u,w))\,du.
\end{aligned}
\]
This inequality holds for every \(w\).  Taking expectations and applying Tonelli's theorem proves \eqref{eq:linear-independent-threshold-interval}.  
\end{proof}

\begin{lemma}[Thresholds for the gap when a given coordinate attains the maximum]
\label{lem:linear-maximum-threshold}
Under the assumptions of Theorem~\ref{thm:linear_top_gap}, fix \(k\in\{2,\ldots,p\}\).  For \(j\in[p]\) and \(i\ne j\), put
\begin{equation}
\label{eq:linear-regression-threshold-coordinates}
    a_{ij}:=1-\frac{\sigma_{ij}}{\sigma_j^2},
    \qquad
    \Delta_j:=\min_{i\ne j}a_{ij},
    \qquad
    W_i^{\,j}:=
       \frac{X_i-(1-a_{ij})X_j}{a_{ij}}.
\end{equation}
Then \(a_{ij}\ge\Delta_j>0\), \(\Delta=\min_j\sigma_j\Delta_j\), and the vector \(W^{\,j}=(W_i^{\,j}:i\ne j)\) is independent of \(X_j\). Let \(J\) be the index attaining \(X_{(1)}\), taking the smallest index in case of a tie.  For \(u\ge0\) and \(w\in\RR^{\{j\}^c}\), define
\begin{equation}
\label{eq:linear-maximum-anchor-threshold}
\begin{aligned}
    T_j(u,w)
    &:=\max\left(
       \max_{i\ne j}w_i,
       \left(w_i+\frac{u}{a_{ij}}:i\ne j\right)_{(k-1)}
    \right),\\
    T_j(u)&:=T_j(u,W^{\,j}),
\end{aligned}
\end{equation}
where the order statistic is taken in decreasing order.  The map \((u,w)\mapsto T_j(u,w)\) is continuous, and, for every \(w\) and \(0\le u\le v\),
\begin{equation}
\label{eq:linear-threshold-Lipschitz}
    0\le T_j(v,w)-T_j(u,w)
       \le\frac{v-u}{\Delta_j}.
\end{equation}
Outside a single null set, the coordinates of \(X\) are pairwise distinct and, simultaneously for every \(j\in[p]\) and \(u\ge0\),
\begin{equation}
\label{eq:linear-maximum-anchor-event}
    \{J=j,\ X_{(1)}-X_{(k)}\ge u\}
    =\{X_j\ge T_j(u)\}.
\end{equation}
Moreover, \(X_{(1)}-X_{(k)}>0\) almost surely, and its law has no atoms.
\end{lemma}

\begin{proof}
The definition of \(\Delta>0\) gives, for \(i\ne j\),
\[
    \sigma_i^2-\sigma_{ij}>0,
    \qquad
    \sigma_j^2-\sigma_{ij}>0.
\]
Consequently,
\[
    \Var(X_i-X_j)
    =(\sigma_i^2-\sigma_{ij})+(\sigma_j^2-\sigma_{ij})>0.
\]
Each difference is therefore a nondegenerate Gaussian variable. Hence the coordinates are pairwise distinct on an event \(\Omega_0\) of probability one.  In particular, on the event \(\Omega_0\), \(J\) is unique and \(X_{(1)}-X_{(k)}>0\).  The index \(J\), with the stated tie convention, is measurable because each event \(\{J=j\}\) is specified by finitely many strict or nonstrict comparisons of coordinates. For every fixed \(u\in\RR\),
\[
    \{X_{(1)}-X_{(k)}=u\}
    \subseteq
    \bigcup_{i\ne j}\{X_j-X_i=u\}.
\]
Every event on the right has probability zero, proving the absence of atoms.

The vector \((W^{\,j},X_j)\) is jointly Gaussian, and
\[
    \Cov(W_i^{\,j},X_j)
    =\frac{\sigma_{ij}-(1-a_{ij})\sigma_j^2}{a_{ij}}=0
    \qquad(i\ne j).
\]
Therefore, \(W^{\,j}\) and \(X_j\) are independent. The definition also gives the pathwise identity
\begin{equation}
\label{eq:linear-coordinate-gap-factorization}
    X_j-X_i=a_{ij}(X_j-W_i^{\,j}),
    \qquad i\ne j.
\end{equation}

For a vector \(v\) with a finite coordinate index set \(I\), its \(r\)-th largest coordinate has the representation
\[
    v_{(r)}
    =\max_{\substack{A\subseteq I\\|A|=r}}
       \min_{i\in A}v_i.
\]
Thus it is a continuous, coordinatewise nondecreasing function of \(v\).  If \(\|v-v'\|_\infty\le\eta\), then \(v-\eta\mathbf1\le v'\le v+\eta\mathbf1\); monotonicity gives \(|v_{(r)}-v'_{(r)}|\le\eta\). Applying these properties to the affine coordinates in \eqref{eq:linear-maximum-anchor-threshold} proves joint continuity. Equation~\eqref{eq:linear-threshold-Lipschitz} follows directly because each affine coordinate is nondecreasing and \(\Delta_j^{-1}\)-Lipschitz in \(u\), and these properties are preserved under order statistics and finite maxima. In particular, \((u,\omega)\mapsto T_j(u,W^{\,j}(\omega))\) is measurable with respect to the product $\sigma$-field.

It remains to establish the event identity.  Work on \(\Omega_0\), and fix any \(u\ge0\).  Equation \eqref{eq:linear-coordinate-gap-factorization} and \(a_{ij}>0\) give
\[
    J=j
    \quad\Longleftrightarrow\quad X_j - X_i \ge 0, \ \forall i\ne j\quad\Longleftrightarrow\quad
    X_j\ge\max_{i\ne j}W_i^{\,j}.
\]
On this event, the coordinate \(X_{(k)}\) is the \((k-1)\)-st largest of \((X_i:i\ne j)\), and hence
\begin{align*}
    X_{(1)}-X_{(k)}\ge u
    &\quad\Longleftrightarrow\quad
       \left|\{i: \ i\ne j, \ X_i>X_j-u\}\right|\le k-2\\
    &\quad\Longleftrightarrow\quad
       \left|\{i:\ i\ne j,\ W_i^{\,j}+u/a_{ij}>X_j\}\right|\le k-2\\
    &\quad\Longleftrightarrow\quad
       \left(W_i^{\,j}+u/a_{ij}:i\ne j\right)_{(k-1)}\le X_j.
\end{align*}
Combining these two conditions proves \eqref{eq:linear-maximum-anchor-event}.  
\end{proof}

\subsection{Proof of Theorem~\ref{thm:linear_top_gap}}
\label{sec:proof-linear-top-gap}
Fix \(k\in\{2,\ldots,p\}\), and use the quantities in Lemma~\ref{lem:linear-maximum-threshold}. The standardized maximum \(M_X\) defined in \eqref{eq:linear-standardized-maximum} is integrable, since
\begin{equation}
\label{eq:linear-standardized-maximum-integrable}
    \EE M_X
    \le\sum_{j=1}^p
       \EE\left|\frac{X_j-\mu_j}{\sigma_j}\right|
    =p\sqrt{\frac2\pi}<\infty.
\end{equation}
Let \(\phi_j\) and \(\overline\Phi_j\) be the density and survival function of \(N(\mu_j,\sigma_j^2)\).

\emph{Step 1: Partition according to the maximizing index.} For every \(u\ge0\), Lemma~\ref{lem:linear-maximum-threshold} and \eqref{eq:linear-independent-threshold-tail} give
\begin{align}
    \PP(X_{(1)}-X_{(k)}\ge u)
    &=\sum_{j=1}^p
       \PP(J=j,\ X_{(1)}-X_{(k)}\ge u)\nonumber\\
    &=\sum_{j=1}^p\EE(\overline\Phi_j(T_j(u))).
    \label{eq:linear-threshold-tail-partition}
\end{align}
The events in the first sum are disjoint.   For \(0\le a<b\), the absence of atoms established in Lemma~\ref{lem:linear-maximum-threshold} implies
\begin{align}
    \PP(a<X_{(1)}-X_{(k)}\le b)
    &=\sum_{j=1}^p
       \EE(\overline\Phi_j(T_j(a))
              -\overline\Phi_j(T_j(b)))\nonumber\\
    &\le\int_a^b
       \sum_{j=1}^p\frac1{\Delta_j}
          \EE(\phi_j(T_j(u)))\,du.
    \label{eq:linear-threshold-window-integral}
\end{align}
Here we applied \eqref{eq:linear-independent-threshold-interval} with \(Y=X_j\), \(W=W^{\,j}\), and \(L=\Delta_j^{-1}\). The finite sum and integral may be interchanged by Tonelli's theorem.

\emph{Step 2: The Gaussian tail first moment.} For every \(j\) and \(u\ge0\), \eqref{eq:linear-independent-threshold-moment} gives
\begin{align}
    \EE(\phi_j(T_j(u)))
    &=\EE\left[
       \int_{T_j(u)}^\infty
          \frac{x-\mu_j}{\sigma_j^2}\phi_j(x)\,dx
    \right]\nonumber\\
    &=\EE\left[
       \frac{X_j-\mu_j}{\sigma_j^2}
       \II(X_j\ge T_j(u))
    \right]\nonumber\\
    &=\EE\left[
       \frac{X_j-\mu_j}{\sigma_j^2}
       \II(J=j,\ X_{(1)}-X_{(k)}\ge u)
    \right].
    \label{eq:linear-threshold-score-identity}
\end{align}
The middle equality uses independence of \(X_j\) and \(W^{\,j}\), and the last uses \eqref{eq:linear-maximum-anchor-event}. There is exactly one maximizing index, so pointwise outside the null tie event,
\[
\begin{aligned}
    &\left|
       \sum_{j=1}^p
       \frac{X_j-\mu_j}{\sigma_j^2\Delta_j}
       \II(J=j,\ X_{(1)}-X_{(k)}\ge u)
    \right|\\
    &\qquad=
    \frac{|X_J-\mu_J|}{\sigma_J^2\Delta_J}
       \II(X_{(1)}-X_{(k)}\ge u)\\
    &\qquad\le
    \frac{M_X}{\Delta}
       \II(X_{(1)}-X_{(k)}\ge u),
\end{aligned}
\]
where the last inequality uses \(\sigma_J\Delta_J\ge\Delta\). Consequently, \eqref{eq:linear-threshold-score-identity} implies
\begin{align}
    \sum_{j=1}^p\frac1{\Delta_j}
       \EE(\phi_j(T_j(u)))
    &\le\frac1\Delta
       \EE\left[M_X\II(X_{(1)}-X_{(k)}\ge u)\right]\nonumber\\
    &\le\frac1\Delta\EE(M_X).
    \label{eq:linear-maximum-anchor-bound}
\end{align}
Substituting this bound into \eqref{eq:linear-threshold-window-integral} gives
\begin{equation}
\label{eq:linear-gap-window-final-bound}
    \PP(a<X_{(1)}-X_{(k)}\le b)
    \le\frac{b-a}{\Delta}\EE(M_X),
    \qquad 0\le a<b.
\end{equation}

\emph{Step 3: Shifted windows and the lower tail.} Fix \(t\in\RR\) and \(\varepsilon>0\). If \(t+\varepsilon\le0\), the probability in \eqref{eq:thm_two_sided} is zero because \(X_{(1)}-X_{(k)}>0\) almost surely.  Otherwise put
\[
    a:=\max(0,t-\varepsilon),
    \qquad b:=t+\varepsilon.
\]
Then \(0\le a<b\) and \(b-a\le2\varepsilon\). Equation~\eqref{eq:linear-gap-window-final-bound} therefore gives
\[
    \PP(|X_{(1)}-X_{(k)}-t|\le\varepsilon)
    \le\frac{2\varepsilon}{\Delta}\EE(M_X).
\]
Taking the supremum over \(t\) proves \eqref{eq:thm_two_sided}. Finally, take \(a=0\) and \(b=\varepsilon\) in \eqref{eq:linear-gap-window-final-bound}; positivity of the gap gives \eqref{eq:crude_linear_final}.

\section{Proofs for the general lower-tail bound}
\label{app:lower-tail-proofs}

\subsection{Decomposition according to the indices of the largest coordinates}
\label{sec:proof-one-anchor}
The following lemma establishes the measurability properties and decomposition identities needed for the proof of Theorem~\ref{thm:anti_con_rank_adaptive}.

\begin{lemma}[Decomposition according to the \(k\)th largest coordinate]
\label{lem:one_anchor_decomposition}
Suppose \(X\) is Gaussian with positive marginal variances and satisfies \eqref{eq:no_pairwise_ties}. Let \(\phi_i\) denote the marginal density of \(X_i\).  For \(i\in[p]\) and \(\cA\subseteq\{i\}^c\) with \(|\cA|=k-1\), regard the coordinates of \(y\in\RR^{p-1}\) as indexed by \(\{i\}^c\), and with \(\mathsf K_i\) as in \eqref{eq:first-stage-canonical-kernel}, define, for \(\varepsilon\ge0\),
\begin{align}
    S^\varepsilon_{i,\cA}(x)
    &:={}
    \mathsf K_i\left(
        x,
        \left\{y:
        y_{(\cA\cup\{i\})^c}\le x,\quad
        x<y_\cA\le x+\varepsilon
        \right\}
    \right),
    \label{eq:one_anchor_strip_kernel}\\
    T_{i,\cA}(x)
    &:={}
    \mathsf K_i\left(
        x,
        \left\{y:
        y_{(\cA\cup\{i\})^c}\le x,\quad
        y_\cA>x
        \right\}
    \right).
    \label{eq:one_anchor_tail_kernel}
\end{align}
Empty coordinate inequalities are understood as void.  Then the following statements hold.
\begin{enumerate}[label=\textnormal{(\roman*)},leftmargin=2.4em]
\item The maps \(x\mapsto S^\varepsilon_{i,\cA}(x)\) and \(x\mapsto T_{i,\cA}(x)\) are Borel measurable.

\item For every \(\varepsilon\ge0\),
\begin{equation}\label{eq:one_anchor_decomposition}
    \PP(X_{(1)}-X_{(k)}\le\varepsilon)
    =
    \sum_{i=1}^p
    \sum_{\substack{
        \cA\subseteq\{i\}^c\\
        |\cA|=k-1
    }}
    \int_\RR
        S^\varepsilon_{i,\cA}(x)\phi_i(x)\,dx.
\end{equation}

\item For arbitrary nonnegative Borel functions \(w_{i,\cA}:\RR\to[0,\infty]\),
\begin{align}
&\sum_{i=1}^p
    \sum_{\substack{
        \cA\subseteq\{i\}^c\\
        |\cA|=k-1
    }}
    \int_\RR
        w_{i,\cA}(x)T_{i,\cA}(x)\phi_i(x)\,dx =
    \EE\left[
        w_{\iota_k,\cU_k}(X_{(k)})
    \right].
\label{eq:weighted_one_anchor_partition}
\end{align}
In particular,
\begin{equation}
\label{eq:unweighted_one_anchor_partition}
    \sum_{i=1}^p
    \sum_{\substack{
        \cA\subseteq\{i\}^c\\
        |\cA|=k-1
    }}
    \int_\RR T_{i,\cA}(x)\phi_i(x)\,dx
    =1.
\end{equation}
\end{enumerate}
\end{lemma}

\begin{proof}
Fix \(i\). Since \((X_i,X_{-i})\) is jointly Gaussian and \(\operatorname{Var}(X_i)=\sigma_i^2>0\), Lemma~\ref{lem:canonical-Gaussian-kernel}, applied with \((Y,Z)=(X_i,X_{-i})\), shows that \(\mathsf K_i\) in \eqref{eq:first-stage-canonical-kernel} is a probability kernel and a regular conditional distribution of \(X_{-i}\) given \(X_i=x\). We first establish that, for every nonnegative Borel function \(f:\RR\times\RR^{p-1}\to[0,\infty]\),
\begin{equation}
\label{eq:one_anchor_disintegration}
    \EE f(X_i,X_{-i})
    =
    \int_\RR\int_{\RR^{p-1}}
        f(x,y)\,\mathsf K_i(x,dy)\,\phi_i(x)\,dx,
\end{equation}
where the inner integral is Borel in \(x\) by Lemma~\ref{lem:measurable-kernel-sections}. 

For \(H\in\cB(\RR\times\RR^{p-1})\), write \(H_x:=\{y:(x,y)\in H\}\), and define
\[
    \mathsf P_i(H):=\PP((X_i,X_{-i})\in H),
    \qquad
    \mathsf Q_i(H):=
    \int_\RR\mathsf K_i(x,H_x)\phi_i(x)\,dx.
\]
The integral defining \(\mathsf Q_i\) is well defined by Lemma~\ref{lem:measurable-kernel-sections}. Clearly, \(\mathsf Q_i(\RR\times\RR^{p-1})=1\). If \(H_1,H_2,\ldots\) are pairwise disjoint Borel sets, their sections \((H_n)_x\) are pairwise disjoint for every \(x\). Countable additivity of \(\mathsf K_i(x,\cdot)\) and monotone convergence therefore give
\[
    \mathsf Q_i\left(\bigcup_{n\ge1}H_n\right)
    =
    \int_\RR\sum_{n\ge1}
        \mathsf K_i\bigl(x,(H_n)_x\bigr)\phi_i(x)\,dx
    =
    \sum_{n\ge1}\mathsf Q_i(H_n).
\]
Thus \(\mathsf P_i\) and \(\mathsf Q_i\) are probability measures on \(\RR\times\RR^{p-1}\).

For \(A\in\cB(\RR)\) and \(B\in\cB(\RR^{p-1})\), the defining property of the regular conditional distribution \(\mathsf K_i\), together with \(\PP_{X_i}(dx)=\phi_i(x)\,dx\), yields
\[
    \mathsf P_i(A\times B)
    =
    \PP(X_i\in A,X_{-i}\in B)
    =
    \int_A\mathsf K_i(x,B)\phi_i(x)\,dx
    =
    \mathsf Q_i(A\times B).
\]
Since measurable rectangles form a \(\pi\)-system generating \(\cB(\RR\times\RR^{p-1})\), uniqueness of probability measures gives \(\mathsf P_i=\mathsf Q_i\). This proves \eqref{eq:one_anchor_disintegration} for every Borel indicator and, by linearity, for every nonnegative Borel simple function.

Finally, for a nonnegative Borel function \(f\), choose nonnegative Borel simple functions \(f_n\uparrow f\). Applying monotone convergence to the expectation and to both integrals gives
\[
\begin{aligned}
    \EE f(X_i,X_{-i})
    &=\lim_{n\to\infty}\EE f_n(X_i,X_{-i})\\
    &=\lim_{n\to\infty}
      \int_\RR\int_{\RR^{p-1}}
      f_n(x,y)\,\mathsf K_i(x,dy)\phi_i(x)\,dx\\
    &=\int_\RR\int_{\RR^{p-1}}
      f(x,y)\,\mathsf K_i(x,dy)\phi_i(x)\,dx,
\end{aligned}
\]
establishing \eqref{eq:one_anchor_disintegration}.

Define
\begin{align*}
    \Gamma^\varepsilon_{i,\cA}
    &:={}
    \left\{
        (x,y):
        y_\ell\le x\ \text{for }\ell\in(\cA\cup\{i\})^c,\quad
        x<y_\ell\le x+\varepsilon\ \text{for }\ell\in\cA
    \right\},\\
    \Theta_{i,\cA}
    &:={}
    \left\{
        (x,y):
        y_\ell\le x\ \text{for }\ell\in(\cA\cup\{i\})^c,\quad
        y_\ell>x\ \text{for }\ell\in\cA
    \right\}.
\end{align*}
Both sets are Borel, being finite intersections of inverse images of open or closed subsets of \(\RR\) under continuous maps of the form \((x,y)\mapsto y_\ell-x\). Applying Lemma~\ref{lem:measurable-kernel-sections} to \(\mathsf K_i\) and these two sets shows that the maps
\[
    x\longmapsto S^\varepsilon_{i,\cA}(x)
    =\mathsf K_i\bigl(x,(\Gamma^\varepsilon_{i,\cA})_x\bigr),
    \qquad
    x\longmapsto T_{i,\cA}(x)
    =\mathsf K_i\bigl(x,(\Theta_{i,\cA})_x\bigr)
\]
are Borel, proving part~\emph{(i)}.

Next, we prove part~\emph{(ii)}. Let
\[
    \Omega_0
    :=
    \bigcap_{1\le \ell<j\le p}\{X_\ell\ne X_j\}.
\]
For \(\ell\ne j\), condition \eqref{eq:no_pairwise_ties} says either that \(X_\ell-X_j\) is a nondegenerate Gaussian, hence atomless, or that it is a nonzero constant.  Thus \(\PP(X_\ell=X_j)=0\); the finiteness of \(p\) gives \(\PP(\Omega_0)=1\).  For every \(\ell\ne i\), \eqref{eq:one_anchor_disintegration} gives
\begin{equation}
\label{eq:one-anchor-integrated-boundary-nullity}
    \int_\RR
        \mathsf K_i\bigl(x,\{y:y_\ell=x\}\bigr)
        \phi_i(x)\,dx
    =\PP(X_\ell=X_i)=0.
\end{equation}

Introduce the Borel events
\begin{align*}
    E^\varepsilon_{i,\cA}
    &:={}
    \left\{
        X_{(\cA\cup\{i\})^c}\le X_i,\quad
        X_i<X_\cA\le X_i+\varepsilon
    \right\},\\
    F_{i,\cA}
    &:={}
    \left\{
        X_{(\cA\cup\{i\})^c}\le X_i,\quad
        X_\cA>X_i
    \right\}.
\end{align*}
On \(\Omega_0\), uniqueness of the ranks gives
\begin{align}
\label{eq:one-anchor-strip-cell-identification}
    \Omega_0\cap E^\varepsilon_{i,\cA}
    &=\Omega_0\cap
      \{\iota_k=i,\ \cU_k=\cA,\ X_{(1)}-X_{(k)}\le\varepsilon\},\\
\label{eq:one-anchor-tail-cell-identification}
    \Omega_0\cap F_{i,\cA}
    &=\Omega_0\cap\{\iota_k=i,\ \cU_k=\cA\}.
\end{align}
We have the literal disjoint-union identity
\begin{equation}
\label{eq:OA_event_partition}
    \Omega_0\cap\{X_{(1)}-X_{(k)}\le\varepsilon\}
    =
    \mathop{\dot\bigcup}_{i=1}^p
    \mathop{\dot\bigcup}_{\substack{
        \cA\subseteq\{i\}^c\\
        |\cA|=k-1
    }}
    \bigl(\Omega_0\cap E^\varepsilon_{i,\cA}\bigr).
\end{equation}
Indeed, for an outcome in the event on the left, let \(i\) be the unique index such that \(X_i=X_{(k)}\) and let \(\cA:=\{\ell:X_\ell>X_i\}\).  Then \(|\cA|=k-1\), every coordinate in \((\cA\cup\{i\})^c\) is below \(X_i\), and \(X_\ell\le X_{(1)}\le X_i+\varepsilon\) for every \(\ell\in\cA\).  Conversely, on \(\Omega_0\cap E^\varepsilon_{i,\cA}\), exactly the \(k-1\) coordinates in \(\cA\) exceed \(X_i\), so \(X_i=X_{(k)}\).  Since \(k\ge2\), the set \(\cA\) is nonempty, and \(X_{(1)}=\max_{\ell\in\cA}X_\ell\le X_i+\varepsilon\).  Uniqueness of the \(k\)-th coordinate and its upper set proves \eqref{eq:one-anchor-strip-cell-identification}, and hence the disjointness in \eqref{eq:OA_event_partition}.

Because the union in \eqref{eq:OA_event_partition} is finite and \(\PP(\Omega_0^c)=0\),
\begin{equation}
\label{eq:one-anchor-strip-cell-sum}
    \PP(X_{(1)}-X_{(k)}\le\varepsilon)
    =
    \sum_{i=1}^p
    \sum_{\substack{
        \cA\subseteq\{i\}^c\\
        |\cA|=k-1
    }}
    \PP(E^\varepsilon_{i,\cA}).
\end{equation}
Applying \eqref{eq:one_anchor_disintegration} to \(\II_{\Gamma^\varepsilon_{i,\cA}}\) yields
\begin{equation}
\label{eq:one-anchor-strip-cell-disintegration}
    \PP(E^\varepsilon_{i,\cA})
    =
    \int_\RR S^\varepsilon_{i,\cA}(x)\phi_i(x)\,dx.
\end{equation}
Substituting \eqref{eq:one-anchor-strip-cell-disintegration} into \eqref{eq:one-anchor-strip-cell-sum} proves \eqref{eq:one_anchor_decomposition}.  When \(\varepsilon=0\), both sides vanish: \(\cA\ne\varnothing\) makes the strip empty, while \(X_{(1)}-X_{(k)}>0\) on \(\Omega_0\).

Finally, we prove part~\emph{(iii)}. The identities \eqref{eq:one-anchor-tail-cell-identification} over all admissible pairs \((i,\cA)\) give
\begin{equation}
\label{eq:OA_tail_event_partition}
    \Omega_0
    =
    \mathop{\dot\bigcup}_{i=1}^p
    \mathop{\dot\bigcup}_{\substack{
        \cA\subseteq\{i\}^c\\
        |\cA|=k-1
    }}
    \bigl(\Omega_0\cap F_{i,\cA}\bigr).
\end{equation}
In particular, each outcome in \(\Omega_0\) belongs to exactly one cell \((i,\cA)\), where \(X_i=X_{(k)}\) and \(\cA=\{j:X_j>X_i\}\).

The identity
\begin{equation}
\label{eq:one-anchor-order-statistic-lattice-formula}
    X_{(k)}
    =\max_{\substack{A\subseteq[p]\\|A|=k}}
       \min_{j\in A}X_j
\end{equation}
expresses \(X_{(k)}\) as a finite maximum of finite minima of coordinate maps; hence it is continuous, and therefore Borel, as a function of \(X\).  The fixed tie convention in Theorem~\ref{thm:anti_con_rank_adaptive} makes \((\iota_k,\cU_k)\) Borel measurable.  To see this explicitly, let \(\cA_0:=\{2,\ldots,k\}\).  The preimage of a cell \((i,\cA)\) is
\begin{equation}
\label{eq:one-anchor-cell-selector-preimage}
\{(\iota_k,\cU_k)=(i,\cA)\}
=
\begin{cases}
(\Omega_0\cap F_{1,\cA_0})\cup\Omega_0^c,
   &(i,\cA)=(1,\cA_0),\\
\Omega_0\cap F_{i,\cA},&(i,\cA)\ne(1,\cA_0),
\end{cases}
\end{equation}
under the fixed convention \((\iota_k,\cU_k)=(1,\cA_0)\) on \(\Omega_0^c\).  Any other fixed convention changes only which Borel preimage contains \(\Omega_0^c\).  The sets in \eqref{eq:one-anchor-cell-selector-preimage} are Borel and the range is finite.  Since \(X_{(k)}\) is Borel by \eqref{eq:one-anchor-order-statistic-lattice-formula}, so is \(w_{\iota_k,\cU_k}(X_{(k)})\) for every Borel family \(w_{i,\cA}\).

Suppose first that all nonnegative Borel functions \(w_{i,\cA}\) are bounded.  By \eqref{eq:one_anchor_disintegration},
\begin{equation}
\label{eq:one-anchor-weighted-cell-disintegration}
    \int_\RR
        w_{i,\cA}(x)T_{i,\cA}(x)\phi_i(x)\,dx
    =
    \EE(w_{i,\cA}(X_i)\II(F_{i,\cA})).
\end{equation}
Equation~\eqref{eq:OA_tail_event_partition} and \(\PP(\Omega_0)=1\) imply
\begin{equation}
\label{eq:one-anchor-weighted-cell-selection}
    \sum_{i,\cA}
        w_{i,\cA}(X_i)\II(F_{i,\cA})
    =
    w_{\iota_k,\cU_k}(X_{(k)})
    \qquad\text{almost surely}.
\end{equation}
Summing \eqref{eq:one-anchor-weighted-cell-disintegration} over this finite family and applying \eqref{eq:one-anchor-weighted-cell-selection} proves \eqref{eq:weighted_one_anchor_partition} for bounded weights.  For general nonnegative Borel weights, apply the bounded result to \(w^{(n)}_{i,\cA}:=w_{i,\cA}\wedge n\).  Since
\[
    w^{(n)}_{i,\cA}(x)\uparrow w_{i,\cA}(x),
    \qquad
    w^{(n)}_{\iota_k,\cU_k}(X_{(k)})
    \uparrow w_{\iota_k,\cU_k}(X_{(k)}),
\]
the monotone convergence theorem on both sides proves \eqref{eq:weighted_one_anchor_partition}.  Taking \(w_{i,\cA}\equiv1\) in that identity proves \eqref{eq:unweighted_one_anchor_partition} and completes the proof.
\end{proof}

\subsection{Proof of Theorem~\ref{thm:anti_con_rank_adaptive}}
\label{sec:proof-rank-adaptive}

Fix a cell \((i,\cA)\), a block \(\cR\in\mathfrak R_{i,\cA}\), and \(x\in\RR\), and suppress the remaining subscripts.  With \(S^u_{i,\cA}\) and \(T_{i,\cA}\) as in Lemma~\ref{lem:one_anchor_decomposition}, define
\begin{equation}
    \widetilde S^u_{i,\cA,\cR}(x)
    :=
    \mathsf K_i\left(
        x,
        \left\{y:
        \begin{array}{l}
        y_{(\cA\cup\{i\})^c}\le x,\\
        y_{\cA\setminus\cR}>x,\quad x<y_\cR\le x+u
        \end{array}\right\}
    \right).
    \label{eq:one_anchor_hybrid_kernel}
\end{equation}
Because \(\cA=\cR\mathbin{\dot\cup}(\cA\setminus\cR)\), the events defining \(S^u_{i,\cA}(x)\), \(\widetilde S^u_{i,\cA,\cR}(x)\), and \(T_{i,\cA}(x)\) satisfy
\begin{align*}
&\{y:y_{(\cA\cup\{i\})^c}\le x,\ x<y_\cR\le x+u,\ x<y_{\cA\setminus\cR}\le x+u\}\\
&\quad\subseteq
\{y:y_{(\cA\cup\{i\})^c}\le x,\ x<y_\cR\le x+u,\ y_{\cA\setminus\cR}>x\}\\
&\quad\subseteq
\{y:y_{(\cA\cup\{i\})^c}\le x,\ y_\cR>x,\ y_{\cA\setminus\cR}>x\}.
\end{align*}
Applying the same probability kernel \(\mathsf K_i(x,\cdot)\) to these sets gives
\begin{equation}
\label{eq:strip-hybrid-tail-containment}
    0\le S^u_{i,\cA}(x)
    \le\widetilde S^u_{i,\cA,\cR}(x)
    \le T_{i,\cA}(x).
\end{equation}
When \(\cR=\cA\), the first inclusion is an equality. Under the first-stage law \(\mathsf K_i(x,\cdot)\), define the regression residual of \(X_{(\cR\cup\{i\})^c}\) on \(X_\cR\) by
\[
    \zeta_{(\cR\cup\{i\})^c}
    :=X_{(\cR\cup\{i\})^c}
    -\mu^i_{(\cR\cup\{i\})^c}(x)
    -B^i_{(\cR\cup\{i\})^c,\cR}\{X_\cR-\mu^i_\cR(x)\},
\]
where
\[
    B^i_{(\cR\cup\{i\})^c,\cR}
    :=\Sigma^i_{(\cR\cup\{i\})^c,\cR}
    (\Sigma^i_{\cR,\cR})^{-1}
\]
is the corresponding regression matrix. Gaussianity implies that \(\zeta_{(\cR\cup\{i\})^c}\) and \(X_\cR\) are independent. For every \((x,z)\in\RR\times\RR^\cR\), realize the canonical conditional law of \(X_{(\cR\cup\{i\})^c}\) given \((X_i,X_\cR)=(x,z)\) by
\begin{equation}
\label{eq:canonical_second_stage_kernel}
\begin{aligned}
    X_{(\cR\cup\{i\})^c}(x,z)
    &:=\mu^i_{(\cR\cup\{i\})^c}(x)
       +B^i_{(\cR\cup\{i\})^c,\cR}
       \{z-\mu^i_\cR(x)\}+\zeta_{(\cR\cup\{i\})^c},
\end{aligned}
\end{equation}
where the centered Gaussian residual has covariance
\[
\begin{aligned}
    \Gamma
    &=\Sigma^i_{(\cR\cup\{i\})^c,(\cR\cup\{i\})^c}-\Sigma^i_{(\cR\cup\{i\})^c,\cR}
       \bigl(\Sigma^i_{\cR,\cR}\bigr)^{-1}
       \Sigma^i_{\cR,(\cR\cup\{i\})^c}.
\end{aligned}
\]
This covariance does not depend on \((x,z)\), so the same residual can be used for all conditioning values. For \(U\subseteq(\cR\cup\{i\})^c\), write \(X_U(x,z)\) for the corresponding subvector of this realization; \(X_U\) without arguments continues to denote the original score subvector. Let \(\mathsf N_\Gamma\) denote the centered Gaussian law of \(\zeta_{(\cR\cup\{i\})^c}\).  Then
\begin{equation}
\label{eq:rank-nuisance-residual-integral}
    \mathfrak p_x(z)=\int
       \mathbf1\left(
       \begin{array}{l}
       \xi_m\le x-\mu^i_m(x)-B^i_{m,\cR}\{z-\mu^i_\cR(x)\}\\
       \hfill(m\in(\cA\cup\{i\})^c),\\
       \xi_m>x-\mu^i_m(x)-B^i_{m,\cR}\{z-\mu^i_\cR(x)\}\\
       \hfill(m\in\cA\setminus\cR)
       \end{array}
       \right)\,
       \mathsf N_\Gamma(d\xi).
\end{equation}
The integrand is jointly Borel in \((x,z,\xi)\), because its thresholds are affine in \((x,z)\).  Lemma~\ref{lem:measurable-kernel-sections} therefore makes \((x,z)\mapsto \mathfrak p_x(z)\) Borel.  Independence and Tonelli's theorem give, for every \(x\),
\begin{align}
    \widetilde S^u_{i,\cA,\cR}(x)
    &=
    \int_{C_u^{\cR}(x)}\mathfrak p_x(z)f_{i,\cR}(z\mid x)\,dz,
    \label{eq:hybrid_strip_disintegration}\\
    T_{i,\cA}(x)
    &=
    \int_{(x,\infty)^\cR}
    \mathfrak p_x(z)f_{i,\cR}(z\mid x)\,dz.
    \label{eq:tail_disintegration}
\end{align}

Fix \(u>0\), and define
\begin{equation}
\label{eq:rank-cell-coefficient}
    a^u_{i,\cA,\cR}(x)
    :=
    \frac{u}{h(x)}\,
    \{1+\Lambda_{i,\cA,\cR}(x)\}.
\end{equation}
Equation~\eqref{eq:effective-certificate-cost}, together with \(Q(x)\ge0\) and \(0<\nu\le1\), gives \(\Lambda_{i,\cA,\cR}(x)\ge e\). Suppose first that \(a^u_{i,\cA,\cR}(x)<1\).  By \eqref{eq:rank-cell-coefficient},
\[
    \frac{u}{h(x)}
    <\frac{1}{1+\Lambda_{i,\cA,\cR}(x)}\le\frac12.
\]
If \(\Leb_{|\cR|}(C_u^{\cR}(x)\cap N_x)=0\), then \(\mathfrak p_x=0\) \(\Leb_{|\cR|}\)-a.e.\ on \(C_u^{\cR}(x)\), so \eqref{eq:hybrid_strip_disintegration} gives \(\widetilde S^u_{i,\cA,\cR}(x)=0\).  Otherwise, let \(D\) be a Borel set satisfying conditions~\textnormal{(ii)} and~\textnormal{(iii)} of Assumption~\ref{ass:rank_adaptive_strip_tail}.  Since
\[
    C_u^{\cR}(x)\cap N_x
    =
    \bigcup_{n\ge1}
    \{z\in C_u^{\cR}(x):\mathfrak p_x(z)>1/n\},
\]
the positive measure of this set implies \(\operatorname*{ess\,sup}_{C_u^{\cR}(x)}\mathfrak p_x>0\).  By \eqref{eq:two_region_domination}, this also implies \(\operatorname*{ess\,inf}_{D}\mathfrak p_x>0\). The inequalities defining these essential extrema hold outside \(\Leb_{|\cR|}\)-null sets. Removing those sets from the integrals does not alter their values.  The disintegration identities \eqref{eq:hybrid_strip_disintegration}--\eqref{eq:tail_disintegration}, the density bound \eqref{eq:active_density_localization}, and \eqref{eq:two_region_domination}--\eqref{eq:two_region_volume_floor} therefore give
\begin{align}
    S^u_{i,\cA}(x)
    &\le \widetilde S^u_{i,\cA,\cR}(x) \le
    \left(\operatorname*{ess\,sup}_{C_u^{\cR}(x)}\mathfrak p_x\right)
    u^{|\cR|}\sup_{C_{h(x)}^{\cR}(x)}f_{i,\cR}(\,\cdot\mid x),
    \label{eq:rank-hybrid-strip-integral-bound}\\
    T_{i,\cA}(x)
    &\ge
    \left(\operatorname*{ess\,inf}_{D}\mathfrak p_x\right)
    \nu\{h(x)-u\}^{|\cR|}
    \inf_{C_{h(x)}^{\cR}(x)}f_{i,\cR}(\,\cdot\mid x).
    \label{eq:rank-tail-integral-bound}
\end{align}
Equation~\eqref{eq:two_region_domination} gives
\[
    \operatorname*{ess\,inf}_{D}\mathfrak p_x
    \ge e^{-Q(x)}
       \operatorname*{ess\,sup}_{C_u^{\cR}(x)}\mathfrak p_x>0,
\]
and \(\nu\{h(x)-u\}^{|\cR|}\ge\nu\{h(x)/2\}^{|\cR|}>0\).  Moreover,
\[
    \inf_{z\in C_{h(x)}^{\cR}(x)}f_{i,\cR}(z\mid x)
    \ge
    \min_{z\in[x,x+h(x)]^\cR}f_{i,\cR}(z\mid x)>0,
\]
because \(\Sigma^i_{\cR,\cR}\succ0\) makes the Gaussian density continuous and strictly positive on the compact cube.  Dividing \eqref{eq:rank-hybrid-strip-integral-bound} by \eqref{eq:rank-tail-integral-bound}, and then applying \eqref{eq:active_density_localization} and \eqref{eq:two_region_domination}, gives
\begin{equation}
\label{eq:rank-hybrid-tail-ratio}
    \widetilde S^u_{i,\cA,\cR}(x)
    \le
    \frac{e^{Q(x)}}{\nu}
    \left\{\frac{e u}{h(x)-u}\right\}^{|\cR|}
    T_{i,\cA}(x).
\end{equation}
By \eqref{eq:effective-certificate-cost} and \eqref{eq:rank-cell-coefficient}, the inequality \(a^u_{i,\cA,\cR}(x)<1\) implies
\begin{equation}
\label{eq:rank-sharp-coefficient-comparison}
\begin{aligned}
    \Lambda_{i,\cA,\cR}(x)^{|\cR|}
    &=e^{|\cR|+Q(x)}\nu^{-1},\\
    \frac{\Lambda_{i,\cA,\cR}(x)u}{h(x)-u}
    &\le\frac{u}{h(x)}\{1+\Lambda_{i,\cA,\cR}(x)\}
     =a^u_{i,\cA,\cR}(x).
\end{aligned}
\end{equation}
Substituting \eqref{eq:rank-sharp-coefficient-comparison} into \eqref{eq:rank-hybrid-tail-ratio}, and then applying \eqref{eq:strip-hybrid-tail-containment}, yields
\begin{equation}
\label{eq:rank-unclipped-cell-bound}
    S^u_{i,\cA}(x)
    \le
    \{a^u_{i,\cA,\cR}(x)\}^{|\cR|}T_{i,\cA}(x).
\end{equation}
Equation~\eqref{eq:rank-unclipped-cell-bound} also holds in the zero-measure case because \eqref{eq:strip-hybrid-tail-containment} then gives \(S^u_{i,\cA}(x)=0\).  In every case the strip event is contained in the tail event, so \(S^u_{i,\cA}(x)\le T_{i,\cA}(x)\).  Taking the smaller of this bound and \eqref{eq:rank-unclipped-cell-bound} truncates the coefficient of \(T_{i,\cA}(x)\) at one.

If \(a^u_{i,\cA,\cR}(x)\ge1\), the truncated coefficient is one, and \eqref{eq:strip-hybrid-tail-containment} gives the required bound directly.  Thus, for every admissible block and every \(u>0\),
\begin{equation}
\label{eq:direct-cellwise-power-bound}
    S^u_{i,\cA}(x)
    \le
    \left[1\wedge
       \{a^u_{i,\cA,\cR}(x)\}^{|\cR|}
    \right]T_{i,\cA}(x).
\end{equation}

For a fixed cell, set
\begin{equation}
\label{eq:rank-cell-weight}
    w^u_{i,\cA}(x)
    :=
    1\wedge
    \inf_{\cR\in\mathfrak R_{i,\cA}}
       \{a^u_{i,\cA,\cR}(x)\}^{|\cR|},
    \qquad \inf\varnothing:=+\infty.
\end{equation}
The family \(\mathfrak R_{i,\cA}\) is finite.  Each function \(a^u_{i,\cA,\cR}\) is Borel because both \(h_{i,\cA,\cR}\) and \(Q_{i,\cA,\cR}\), and hence \(\Lambda_{i,\cA,\cR}\), are Borel.  Consequently, \(w^u_{i,\cA}\) is a Borel function with values in \([0,1]\).  If $\mathfrak R_{i,\cA} \ne \varnothing$, taking the infimum in \eqref{eq:direct-cellwise-power-bound} gives \(S^u_{i,\cA}\le w^u_{i,\cA}T_{i,\cA}\); if $\mathfrak  R_{i,\cA} = \varnothing$, the same inequality follows from \eqref{eq:strip-hybrid-tail-containment} because \(w^u_{i,\cA}=1\).

For \(\varepsilon>0\), apply Lemma~\ref{lem:one_anchor_decomposition}(ii)--(iii) with the bounded Borel weights \(w^\varepsilon_{i,\cA}\).  This gives
\begin{align}
&\PP(X_{(1)}-X_{(k)}\le\varepsilon) \nonumber\\
&\quad=
    \sum_{i=1}^p
    \sum_{\substack{
        \cA\subseteq\{i\}^c\\
        |\cA|=k-1
    }}
    \int_\RR S^\varepsilon_{i,\cA}(x)\phi_i(x)\,dx \nonumber\\
&\quad\le
    \sum_{i=1}^p
    \sum_{\substack{
        \cA\subseteq\{i\}^c\\
        |\cA|=k-1
    }}
    \int_\RR
        w^\varepsilon_{i,\cA}(x)
        T_{i,\cA}(x)\phi_i(x)\,dx \nonumber\\
&\quad=
    \EE\left[
       w^\varepsilon_{\iota_k,\cU_k}(X_{(k)})
    \right].
    \label{eq:rank-integrated-cell-bound}
\end{align}
By \eqref{eq:rank-cell-coefficient} and \eqref{eq:rank-cell-weight}, the expectation in \eqref{eq:rank-integrated-cell-bound} equals
\[
\EE\Bigg[
   1\wedge
   \inf_{\cR\in\mathfrak R_{\iota_k,\cU_k}}
   \Bigg(
      \frac{\varepsilon}
           {h_{\iota_k,\cU_k,\cR}(X_{(k)})}
      \bigl[1+\Lambda_{\iota_k,\cU_k,\cR}(X_{(k)})\bigr]
   \Bigg)^{|\cR|}
\Bigg],
\]
which is the right-hand side of \eqref{eq:delta_free_exact_bound}.  For each admissible block, \eqref{eq:additive_witness_localization} gives
\[
    \frac{\varepsilon}{h_{i,\cA,\cR}(x)}
       \{1+\Lambda_{i,\cA,\cR}(x)\}
    \le
    \frac{\varepsilon}{\omega}
       \{1+\Lambda_{i,\cA,\cR}(x)\}
       \left\{1+\left|\frac{x-\mu_i}{\sigma_i}\right|
                    +\chi_{i,\cA,\cR}\right\}.
\]
Raise both sides to the power \(|\cR|\) and take the infimum over \(\cR\). Truncating both sides at one and taking expectations gives \eqref{eq:delta_free_relaxed_bound}.

\subsection{Proof of Corollary~\ref{cor:uniform_additive_offset}}
\label{sec:proof-uniform-polynomial}
 In each cell \((i,\cA)\), bound the infimum in \eqref{eq:delta_free_relaxed_bound} by the term corresponding to \(\cR_{i,\cA}\). Replacing \(\Lambda_{i,\cA,\cR_{i,\cA}}(x)\) and \(\chi_{i,\cA,\cR_{i,\cA}}\) by their upper bounds \(\Lambda_0\) and \(\bar\chi\) can only increase this term. For \(a\ge0\) and \(r\ge r_0\),
 \[
    1\wedge a^r\le 1\wedge a^{r_0},
\]
since \(a^r\le a^{r_0}\) for \(a\le1\), whereas both sides equal one for \(a>1\). Applying this inequality with \(r=|\cR_{i,\cA}|\) and taking expectations gives \eqref{eq:uniform_additive_clipped}. The expectation is bounded by both one and the corresponding moment before truncation, which gives \eqref{eq:uniform_additive_moment}. The latter moment is finite because \(|X_{(k)}-\mu_{\iota_k}|/\sigma_{\iota_k}\le M_X\) almost surely and \(M_X\) is the maximum of finitely many absolute standard normal variables.

\section{Proofs of the sufficient conditions}
\label{app:certificate-proofs}

\subsection{Proof of Lemma~\ref{lem:active_localization}}
\label{sec:proof-active-localization}

The map \(x\mapsto\mu^i_\cR(x)\) is affine, so \(t_x\) is continuous. Hence the explicit choice of \(h(x)\) given in the lemma is continuous and strictly positive. For a general choice of \(h\), Borel measurability and strict positivity are assumed. Fix \(x\in\RR\) and write \(h=h(x)\). By \eqref{eq:cert-active-only-choices} and \eqref{eq:cert-auxiliary-localization}, both cases satisfy \(h\le\lambda/(1+t_x)\). For \(z,w\in C_h^{\cR}(x)\), put
\[
    a_x:=\bigl(\Sigma^i_{\cR,\cR}\bigr)^{-1/2}
       \{x\mathbf1_{\cR}-\mu^i_{\cR}(x)\},
    \qquad
    \delta_z:=\bigl(\Sigma^i_{\cR,\cR}\bigr)^{-1/2}(z-x\mathbf1_{\cR}),
\]
and define \(\delta_w\) analogously.  By \eqref{eq:cert-active-quantities}, $\|a_x\|_2=\sqrt{|\cR|}\,t_x$. Moreover, \(\|\bigl(\Sigma^i_{\cR,\cR}\bigr)^{-1/2}\|_{\rm op}=1/\lambda\), and every coordinate of \(z-x\mathbf1_{\cR}\), \(w-x\mathbf1_{\cR}\), and \(w-z\) has absolute value at most \(h\).  Hence
\begin{equation}
\label{eq:proof-active-norm-bounds}
    \|\delta_z\|_2
    \vee\|\delta_w\|_2
    \vee\|\delta_w-\delta_z\|_2
    \le\frac{\sqrt{|\cR|}\,h}{\lambda}
    \le\frac{\sqrt{|\cR|}}{1+t_x}.
\end{equation}
By the Gaussian density formula, Cauchy--Schwarz, and \eqref{eq:proof-active-norm-bounds},
\begin{align}
    \log\frac{f_{i,\cR}(z\mid x)}{f_{i,\cR}(w\mid x)}
    &=-\frac12\Big[
    \langle z-\mu^i_\cR(x),(\Sigma^i_{\cR,\cR})^{-1}\{z-\mu^i_\cR(x)\}\rangle \notag\\
    & \qquad \qquad -\langle w-\mu^i_\cR(x),(\Sigma^i_{\cR,\cR})^{-1}\{w-\mu^i_\cR(x)\}\rangle
    \Big]\notag\\
    &=-\frac12\left\{\|a_x+\delta_z\|_2^2-\|a_x+\delta_w\|_2^2\right\}\notag\\
    &=a_x^\top(\delta_w-\delta_z)
    +\frac12\left\{\|\delta_w\|_2^2-\|\delta_z\|_2^2\right\}\notag\\
    &\le\|a_x\|_2\|\delta_w-\delta_z\|_2
    +\frac12\|\delta_w\|_2^2\notag\\
    &\le|\cR|\left\{
    \frac{t_x}{1+t_x}
    +\frac{1}{2(1+t_x)^2}
    \right\}\notag\\
    &\le|\cR|\left\{
    \frac{t_x}{1+t_x}+\frac{1}{1+t_x}
    \right\}
    =|\cR|,
    \label{eq:proof-active-density-oscillation}
\end{align}
where the last inequality uses \(t_x\ge0\). Exponentiating \eqref{eq:proof-active-density-oscillation} and taking the supremum over \(z\) and the infimum over \(w\) proves \eqref{eq:active_density_localization}. Its right-hand infimum is strictly positive: the nondegenerate Gaussian density is continuous and strictly positive on the compact cube \([x,x+h]^\cR\).

It remains to verify the upper bound on $1 / h(x)$.  The formula for the conditional mean gives
\[
    x\mathbf1_\cR-\mu^i_\cR(x)
    =
    \mu_i\mathbf1_\cR-\mu_\cR
    +(x-\mu_i)
    \left(
       \mathbf1_\cR-\frac{\Sigma_{\cR,i}}{\sigma_i^2}
    \right).
\]
For this calculation, set
\[
\begin{aligned}
    a&:=\frac{\sigma_i}{\sqrt{|\cR|}}
       \left\|\bigl(\Sigma^i_{\cR,\cR}\bigr)^{-1/2}
       \left(\mathbf1_\cR-\frac{\Sigma_{\cR,i}}{\sigma_i^2}\right)
       \right\|_2,\\
    b&:=\frac1{\sqrt{|\cR|}}
       \left\|\bigl(\Sigma^i_{\cR,\cR}\bigr)^{-1/2}
       (\mu_i\mathbf1_\cR-\mu_\cR)\right\|_2.
\end{aligned}
\]
The triangle inequality yields
\[
    t_x\le b+a\left|\frac{x-\mu_i}{\sigma_i}\right|.
\]
Combining with \(c_{i,\cR}(\chi)\ge a\) and \(c_{i,\cR}(\chi)(1+\chi)\ge1+b\) by \eqref{eq:cert-active-scale-constant}, we have
\begin{align}
    1+t_x
    &\le
    c_{i,\cR}(\chi)
    \left\{
       1+\left|\frac{x-\mu_i}{\sigma_i}\right|+\chi
    \right\},
    \label{eq:proof-active-affine-bound}
\end{align}
which combined with \eqref{eq:cert-active-only-choices} gives 
\[
    \frac1{h(x)}
    =\frac{1+t_x}{\lambda}
    \le\frac{c_{i,\cR}(\chi)}{\lambda}
       \left\{1+\left|\frac{x-\mu_i}{\sigma_i}\right|+\chi\right\}
    \le\frac1\omega
       \left\{1+\left|\frac{x-\mu_i}{\sigma_i}\right|+\chi\right\}.
\]
In the general case, the positive lower bound on \(h(x)\) in \eqref{eq:cert-auxiliary-localization} gives the same inequality upon taking reciprocals. This proves \eqref{eq:additive_witness_localization}.

\subsection{Proof of Corollary~\ref{cor:mean-diameter-localization}}
\label{sec:proof-mean-diameter}

Since \(\|\bigl(\Sigma^i_{\cR,\cR}\bigr)^{-1/2}\|_{\rm op}=1/\lambda\), covariance Cauchy--Schwarz gives, for every \(j\in\cR\),
\[
    \sigma_i\left|1-\frac{\Sigma_{ji}}{\sigma_i^2}\right|
    \le \sigma_i+\frac{|\Sigma_{ji}|}{\sigma_i}
    \le \sigma_i+\sigma_j.
\]
Consequently,
\begin{align*}
    &\frac{\sigma_i}{\sqrt{|\cR|}}
    \left\|\bigl(\Sigma^i_{\cR,\cR}\bigr)^{-1/2}
    \left(\mathbf1_\cR-\frac{\Sigma_{\cR,i}}{\sigma_i^2}\right)
    \right\|_2\\
    &\quad\le\frac1{\lambda\sqrt{|\cR|}}
       \left\{\sum_{j\in\cR}(\sigma_i+\sigma_j)^2\right\}^{1/2}
    \le\frac{\sigma_i+\max_{j\in\cR}\sigma_j}{\lambda}.
\end{align*}
Similarly,
\begin{align*}
    &\frac1{\sqrt{|\cR|}}
    \left\|\bigl(\Sigma^i_{\cR,\cR}\bigr)^{-1/2}
       (\mu_i\mathbf1_\cR-\mu_\cR)\right\|_2\\
    &\quad\le\frac1{\lambda\sqrt{|\cR|}}
       \left\{\sum_{j\in\cR}(\mu_i-\mu_j)^2\right\}^{1/2}
    \le\frac{\max_{j\in\cR}|\mu_i-\mu_j|}{\lambda}.
\end{align*}
Substitution in \eqref{eq:cert-active-scale-constant} proves \eqref{eq:transparent-active-cost}. Equations \eqref{eq:mean-diameter-composite-scale} and \eqref{eq:transparent-active-cost} yield
\begin{align*}
    \omega&\le
    \frac{\lambda}
    {\max\left(\dfrac{\sigma_i+\max_{j\in\cR}\sigma_j}{\lambda},
       1+\dfrac{\max_{j\in\cR}|\mu_i-\mu_j|}{\lambda(1+\chi)}\right)}\\
    &\le\frac{\lambda}{c_{i,\cR}(\chi)}.
\end{align*}
The choices therefore satisfy \eqref{eq:cert-active-only-choices}, and Lemma~\ref{lem:active_localization} proves the conclusion.

\subsection{Proof of Proposition~\ref{prop:signed_regression_certificate}}\label{sec: proof prop:signed_regression_certificate}
Fix \(x\in\RR\). With \(B\) and \(\Gamma\) defined in \eqref{eq:cert-regression-matrix} and \eqref{eq:cert-residual-covariance}, use the coupled realizations from \eqref{eq:canonical_second_stage_kernel}, namely
\[
    X_{(\cR\cup\{i\})^c}(x,z)
    =
    \mu^i_{(\cR\cup\{i\})^c}(x)
    +B\{z-\mu^i_{\cR}(x)\}+\zeta_{(\cR\cup\{i\})^c},
\]
where \(\zeta_{(\cR\cup\{i\})^c}\sim N(0,\Gamma)\) is the same residual for every \(z\). Each realization has the canonical conditional law of \(X_{(\cR\cup\{i\})^c}\) given \((X_i,X_\cR)=(x,z)\). For \(z'\ge z\), the signs \eqref{eq:cert-regression-signs} give
\[
\begin{aligned}
    X_{(\cA\cup\{i\})^c}(x,z')-X_{(\cA\cup\{i\})^c}(x,z)
       &=B_{(\cA\cup\{i\})^c,\cR}(z'-z)\le0,\\
    X_{\cA\setminus\cR}(x,z')-X_{\cA\setminus\cR}(x,z)
       &=B_{\cA\setminus\cR,\cR}(z'-z)\ge0
\end{aligned}
\]
coordinatewise.  Thus
\[
\begin{aligned}
    &\one(X_{(\cA\cup\{i\})^c}(x,z)\le x,\ X_{\cA\setminus\cR}(x,z)>x)\\
    &\quad\le
    \one(X_{(\cA\cup\{i\})^c}(x,z')\le x,\ X_{\cA\setminus\cR}(x,z')>x).
\end{aligned}
\]
Taking expectations and using \eqref{eq:one_anchor_nuisance_kernel} gives
\begin{equation}
\label{eq:cert-nuisance-monotonicity}
    \mathfrak p_x(z)\le\mathfrak p_x(z'),
    \qquad z\le z'.
\end{equation}

For \(z\in C_u^{\cR}(x)\) and \(z'\in D_{x,u}\), \eqref{eq:cert-sign-witness} gives \(z_\ell\le x+u<z'_\ell\) for every \(\ell\in\cR\). Equation~\eqref{eq:cert-nuisance-monotonicity} therefore gives
\[
    \sup_{z\in C_u^{\cR}(x)}\mathfrak p_x(z)
    \le\inf_{z'\in D_{x,u}}\mathfrak p_x(z'),
\]
which implies \eqref{eq:cert-sign-oscillation}. Since \(\Leb_{|\cR|}(C_u^\cR(x)\cap N_x)>0\), there exists \(z_0\in C_u^\cR(x)\cap N_x\) and \(\mathfrak p_x(z_0)>0\). For every \(z'\in D_{x,u}\), \eqref{eq:cert-nuisance-monotonicity} gives \(\mathfrak p_x(z')\ge\mathfrak p_x(z_0)>0\), so \(D_{x,u}\subseteq N_x\). Since \eqref{eq:cert-sign-witness} expresses \(D_{x,u}\) as the Cartesian product of \(|\cR|\) intervals, each of length \(h(x)-u\), we have \(\Leb_{|\cR|}(D_{x,u})=\{h(x)-u\}^{|\cR|}\), which proves \eqref{eq:cert-sign-volume}.

\subsection{Proof of Corollary~\ref{cor:pairwise_stieltjes_certificate}}
\label{sec:proof-conditional-signs}
We verify \eqref{eq:cert-regression-signs} for the matrix \(B\) defined in \eqref{eq:cert-regression-matrix}. In part~(i), \(\Sigma^i_{\cR,\cR}\) is diagonal with positive diagonal. Thus
\[
\begin{aligned}
    B_{j\ell}&=\frac{\Sigma^i_{j\ell}}{\Sigma^i_{\ell\ell}}\le0
       &&(j\in(\cA\cup\{i\})^c,\ \ell\in\cR),\\
    B_{j\ell}&=\frac{\Sigma^i_{j\ell}}{\Sigma^i_{\ell\ell}}\ge0
       &&(j\in\cA\setminus\cR,\ \ell\in\cR),
\end{aligned}
\]
by \eqref{eq:cert-orthogonal-cross-signs}. This proves \eqref{eq:cert-regression-signs}.

For part~(ii), \eqref{eq:cert-stieltjes-conditions} and Gershgorin's theorem give
\[
    \lambda_{\min}(\Sigma^i_{\cR,\cR})
    \ge\min_{\ell\in\cR}
       \left(\Sigma^i_{\ell\ell}
       -\sum_{j\in\cR\setminus\{\ell\}}|\Sigma^i_{\ell j}|\right)
    \ge\tau_0^2.
\]
Let \(D:=\operatorname{diag}(\Sigma^i_{\cR,\cR})\) and \(P:=D^{-1}(D-\Sigma^i_{\cR,\cR})\).  Then \(P\ge0\) entrywise and strict row diagonal dominance gives
\[
    \|P\|_\infty
    =\max_{\ell\in\cR}
       \frac{\sum_{j\in\cR\setminus\{\ell\}}|\Sigma^i_{\ell j}|}
            {\Sigma^i_{\ell\ell}}<1.
\]
Consequently,
\begin{equation}
\label{eq:proof-stieltjes-inverse}
    \bigl(\Sigma^i_{\cR,\cR}\bigr)^{-1}
    =
    (I-P)^{-1}D^{-1}
    =
    \sum_{\ell=0}^\infty P^\ell D^{-1}
    \ge0
\end{equation}
entrywise. By \eqref{eq:cert-orthogonal-cross-signs}, right multiplication by the entrywise nonnegative matrix \((\Sigma^i_{\cR,\cR})^{-1}\) in \eqref{eq:proof-stieltjes-inverse} gives \(B_{(\cA\cup\{i\})^c,\cR}\le0\) and \(B_{\cA\setminus\cR,\cR}\ge0\). Apply Proposition~\ref{prop:signed_regression_certificate} to verify conditions~\textnormal{(ii)} and~\textnormal{(iii)} with \(Q=0\) and \(\nu=1\).  In both parts, Lemma~\ref{lem:active_localization}, specialized to \(\chi=0\), verifies condition~\textnormal{(i)} with the choices in \eqref{eq:signed-certificate-output}.  Combining the two conclusions proves the corollary.
\subsection{Separating the deterministic rank constraints}
\label{sec:proof-factorization}
\begin{lemma}[Separating the deterministic rank constraints]
\label{lem:cert-factorization}
For the canonical Gaussian conditional kernel,
\begin{equation}
\label{eq:cert-factorization}
    \mathfrak p_x(z)=\mathbf1_{F_x}(z)\mathfrak p_{x,H}(z),
\end{equation}
where \(\zeta_H\sim N(0,\Gamma_{H,H})\) and
\[
    \mathfrak p_{x,H}(z)
    :=
    \PP\left(
       \zeta_{H\setminus\cA}\le c_{H\setminus\cA}(x,z),\
       \zeta_{H\cap\cA}>c_{H\cap\cA}(x,z)
    \right).
\]
The graph \(\{(x,z):z\in F_x\}\), \(\mathfrak p_{x,H}(z)\), and \(\mathfrak p_x(z)\) are Borel.  If \(\mathfrak p_{x,H}(z)>0\) for every \((x,z)\), then \(N_x=F_x\).
\end{lemma}
\begin{proof}
Let \(\mathsf N_\Gamma=N(0,\Gamma)\) be the fixed Gaussian probability measure on \(\RR^{(\cR\cup\{i\})^c}\). By the canonical second-stage kernel in \eqref{eq:canonical_second_stage_kernel}, for every \((x,z)\in\RR\times\RR^{\cR}\),
\begin{equation}
\label{eq:proof-factorization-kernel-integral}
    \mathfrak p_x(z)
    =\int_{\RR^{(\cR\cup\{i\})^c}}
       \prod_{m\in(\cA\cup\{i\})^c}\one(y_m\le c_m(x,z))
       \prod_{m\in\cA\setminus\cR}\one(y_m>c_m(x,z))
       \,\mathsf N_\Gamma(dy).
\end{equation}
An empty product equals one.

Since \(\Gamma\succeq0\), each \(2\times2\) principal minor is nonnegative, and consequently
\[
    |\Gamma_{mn}|^2\le\Gamma_{mm}\Gamma_{nn},
    \qquad m,n\in(\cR\cup\{i\})^c.
\]
Thus \(\Gamma_{mn}=0\) whenever \(m\in H_0\). Moreover, if \(\zeta_{(\cR\cup\{i\})^c}\sim\mathsf N_\Gamma\), then \(\EE\zeta_m^2=\Gamma_{mm}=0\) for such \(m\), which implies \(\zeta_m=0\) almost surely. As \(H_0\) is finite, the closed linear subspace
\[
    S_0:=\{y\in\RR^{(\cR\cup\{i\})^c}:y_{H_0}=0\}
\]
has \(\mathsf N_\Gamma(S_0)=1\). On this single set of full measure, the integrand in \eqref{eq:proof-factorization-kernel-integral} equals
\begin{align*}
    &\prod_{m\in H_0\setminus\cA}\one(c_m(x,z)\ge0)
     \prod_{m\in H_0\cap\cA}\one(c_m(x,z)<0)\\
    &\qquad\times
     \prod_{m\in H\setminus\cA}\one(y_m\le c_m(x,z))
     \prod_{m\in H\cap\cA}\one(y_m>c_m(x,z)).
\end{align*}
The first line is exactly \(\one_{F_x}(z)\), including the strict inequalities for \(H_0\cap\cA\). The projection of \(\mathsf N_\Gamma\) onto \(\RR^H\) is \(\nu_H:=N(0,\Gamma_{H,H})\). Integrating the remaining factors against this marginal measure proves \eqref{eq:cert-factorization} for every \((x,z)\). If \(H=\varnothing\), use \(\RR^H=\{0\}\) and its unit point mass; the remaining product then integrates to one, as stipulated.

For measurability, each \(c_m\) is affine and hence continuous on \(\RR\times\RR^{\cR}\). Therefore
\[
\begin{aligned}
    \mathcal F&:=\{(x,z):z\in F_x\}\\
    &=\bigcap_{m\in H_0\setminus\cA}\{(x,z):c_m(x,z)\ge0\}
      \cap
      \bigcap_{m\in H_0\cap\cA}\{(x,z):c_m(x,z)<0\}
\end{aligned}
\]
is Borel as a finite intersection of closed or open affine half-spaces. In particular, every section \(F_x\) is Borel. Similarly, the set
\[
    \mathcal E_H:=\left\{(x,z,y):
       \begin{array}{l}
       y_m-c_m(x,z)\le0\quad(m\in H\setminus\cA),\\
       y_m-c_m(x,z)>0\quad(m\in H\cap\cA)
       \end{array}\right\}
\]
is Borel in \(\RR\times\RR^{\cR}\times\RR^H\), since its defining maps are continuous. The constant map \(\mathsf K((x,z),B)=\nu_H(B)\), for \(B\in\cB(\RR^H)\), is a probability kernel: it is a probability measure in \(B\) and a constant, hence Borel, function of \((x,z)\). Applying Lemma~\ref{lem:measurable-kernel-sections} to this kernel and the nonnegative Borel function \(\one_{\mathcal E_H}\) shows that
\[
    (x,z)\longmapsto
       \int_{\RR^H}\one_{\mathcal E_H}(x,z,y)\,\nu_H(dy)
       =\mathfrak p_{x,H}(z)
\]
is Borel. Finally, \(\mathfrak p_x(z)=\one_{\mathcal F}(x,z)\mathfrak p_{x,H}(z)\) is a product of Borel functions and is therefore Borel. If \(\mathfrak p_{x,H}(z)>0\) everywhere, this identity gives \(\mathfrak p_x(z)>0\) if and only if \(z\in F_x\), proving \(N_x=F_x\).
\end{proof}

\subsection{Proof of Lemma~\ref{lm: sharp CM lower bd}}
\label{sec:proof-sharp-CM}
Write $C\in\mathbb R^{m\times m}$ and let $d=\operatorname{rank}(C)$. If $d=0$, then $C=0$ and $s=0$, so $Y=0$ almost surely. Since $\alpha>0$, we must have $\alpha=1$, and both sides of \eqref{eq:sharp-shift} equal one. Suppose henceforth that $d\ge1$.

Take a spectral decomposition $C=U\Lambda U^\top$, where $U\in\mathbb R^{m\times d}$ has orthonormal columns and $\Lambda=\operatorname{diag}(\lambda_1,\ldots,\lambda_d)$ with $\lambda_j>0$. Set $T=U\Lambda^{1/2}$, so that $C=TT^\top$ and $\operatorname{range}(T)=\operatorname{range}(C)$. Since $s\in\operatorname{range}(C)$, the vector $v:=\Lambda^{-1/2}U^\top s$ satisfies $Tv=s$. Moreover,
\[
 C^{\dagger/2}s=U\Lambda^{-1/2}U^\top s=Uv,
 \qquad
 \|v\|_2=\|C^{\dagger/2}s\|_2.
\]
If $\|v\|_2=0$, then $v=0$ and $s=0$, and the assertion follows with equality. We may therefore assume that $\|v\|_2>0$.

Let $W\sim N_d(0,I_d)$, so that $TW$ has the same distribution as $Y$, and define
\[
 E:=\{w\in\mathbb R^d:Tw\in A\}.
\]
The set $E$ is Borel because $T$ is continuous, and $\PP(W\in E)=\alpha$. Write $\phi_d(w)=(2\pi)^{-d/2}\exp(-\|w\|_2^2/2)$. Translation invariance of \(\Leb_d\) gives
\begin{align}
 \PP(Y\in A-s)
 &=\int_{\mathbb R^d}\one_E(w+v)\phi_d(w)\,dw\\
 &=\int_{\mathbb R^d}\one_E(w)\phi_d(w-v)\,dw\\
 &=\EE\!\left[\one_E(W)R(W)\right].
\label{eq:proof-sharp-CM-likelihood-integral}
\end{align}
where $R$ is the Radon--Nikodym derivative of the shifted law $N_d(v,I_d)$ with respect to the centered law $N_d(0,I_d)$:
\[
 R(w):=\frac{\phi_d(w-v)}{\phi_d(w)}
      =\exp(v^\top w-\|v\|_2^2/2).
\]
In particular, $R>0$ and $\EE R(W)=1$. If $\alpha=1$, then $\one_E(W)=1$ almost surely, and \eqref{eq:proof-sharp-CM-likelihood-integral} gives \(\PP(Y\in A-s)=\EE R(W)=1\), so \eqref{eq:sharp-shift} holds.

It remains to consider $0<\alpha<1$. Put $c:=\Phi^{-1}(\alpha)$ and define
\[
 \mathcal H:=\{w\in\mathbb R^d:v^\top w\le \|v\|_2 c\},
 \qquad r_c:=\exp(\|v\|_2 c-\|v\|_2^2/2).
\]
Since $v^\top W/\|v\|_2\sim N(0,1)$, we have $\PP(W\in\mathcal H)=\Phi(c)=\alpha$. Furthermore, $R(w)\le r_c$ on $\mathcal H$ and $R(w)>r_c$ on $\mathcal H^c$. Consequently,
\[
 \bigl(\one_E(w)-\one_{\mathcal H}(w)\bigr)
 \bigl(R(w)-r_c\bigr)\ge0,
 \qquad w\in\mathbb R^d.
\]
Indeed, on $E\setminus\mathcal H$ both factors are positive; on $\mathcal H\setminus E$ both are nonpositive; elsewhere the first factor vanishes. The product is integrable, since its absolute value is bounded by $R(w)+r_c$ and $\EE R(W)=1$. Taking expectations and using $\PP(W\in E)=\PP(W\in\mathcal H)$ therefore gives
\begin{align*}
 &\EE\!\left[\one_E(W)R(W)\right]
   -\EE\!\left[\one_{\mathcal H}(W)R(W)\right]\\
 &\quad=
 \EE\!\left[
   \bigl(\one_E(W)-\one_{\mathcal H}(W)\bigr)
   \bigl(R(W)-r_c\bigr)
 \right]\ge0.
\end{align*}
Thus the halfspace $\mathcal H$ minimizes the likelihood-ratio integral among Borel sets of standard Gaussian probability $\alpha$. Writing $\phi$ for the standard normal density, we conclude that
\begin{align}
 \PP(Y\in A-s)
 &\ge\EE\!\left[\one_{\mathcal H}(W)R(W)\right]\\
 &=\int_{-\infty}^c e^{\|v\|_2 z-\|v\|_2^2/2}\phi(z)\,dz\\
 &=\int_{-\infty}^c\phi(z-\|v\|_2)\,dz\\
 &=\Phi(c-\|v\|_2).
\label{eq:proof-sharp-CM-halfspace-value}
\end{align}
which proves \eqref{eq:sharp-shift}.

Finally, for $\|v\|_2>0$ and $0<\alpha<1$, take the Borel halfspace
\[
 A_*:=\{y\in\mathbb R^m:s^\top C^\dagger y\le \|C^{\dagger/2} s\|_2 \Phi^{-1}(\alpha)\}.
\]
The spectral decomposition gives $s^\top C^\dagger Tw=v^\top w$, so $\{w:Tw\in A_*\}=\mathcal H$. Hence $\PP(Y\in A_*)=\alpha$, and \eqref{eq:proof-sharp-CM-likelihood-integral}--\eqref{eq:proof-sharp-CM-halfspace-value} hold with equality for $A_*$. Its intersection with $\operatorname{range}(C)$ is a halfspace in the Gaussian support. Since both $Y$ and $s$ belong to $\operatorname{range}(C)$, this intersection changes neither $\PP(Y\in A_*)$ nor $\PP(Y\in A_*-s)$, proving the asserted sharpness.

\subsection{Proof of Lemma~\ref{lm: CM rt bd}}
\label{sec:proof-CM-ratio}
For $t\in\mathbb R$, define 
\begin{equation}\label{eq: def ell function}
    \rho(t):=\phi(t)/\Phi(t).
\end{equation}
Since $\Phi(t)>0$, $\Phi'(t)=\phi(t)$, and $\phi'(t)=-t\phi(t)$, differentiation gives
\begin{equation}
\label{eq:proof-CM-Mills-derivative}
 \rho'(t)
 =\frac{-t\phi(t)\Phi(t)-\phi(t)^2}{\Phi(t)^2}
 =-t\rho(t)-\rho(t)^2.
\end{equation}
We first show that
\begin{equation}\label{eq: ell deriv bound}
    -1<\rho'(t)<0, \quad \forall t\in\mathbb R.
\end{equation}
Let $Z\sim N(0,1)$. Using $\phi'(z)=-z\phi(z)$ and $\phi(z)\to0$ as $z\to-\infty$, we obtain
\begin{align*}
 \EE(Z\mid Z\le t)
 &=\frac1{\Phi(t)}\int_{-\infty}^t z\phi(z)\,dz\\
 &=-\frac{\phi(t)}{\Phi(t)}
 =-\rho(t).
\end{align*}
Similarly, integration by parts yields
\begin{align*}
 \int_{-\infty}^t z^2\phi(z)\,dz
 &=-\int_{-\infty}^t z\phi'(z)\,dz\\
 &=-[z\phi(z)]_{-\infty}^t
   +\int_{-\infty}^t\phi(z)\,dz\\
 &=-t\phi(t)+\Phi(t),
\end{align*}
where $z\phi(z)\to0$ as $z\to-\infty$. Consequently, $\EE(Z^2\mid Z\le t)=1-t\rho(t)$, and hence
\[
 \operatorname{Var}(Z\mid Z\le t)
 =1-t\rho(t)-\rho(t)^2
 =1+\rho'(t).
\]
The conditional law of $Z$ given $Z\le t$ has a strictly positive density on $(-\infty,t)$, so its variance is strictly positive. Thus $\rho'(t)>-1$. Moreover, $Z<t$ almost surely under this conditional law, and therefore $-\rho(t)=\EE(Z\mid Z\le t)<t$. Since $\rho(t)>0$, it follows that
\[
 \rho'(t)=-\rho(t)\{t+\rho(t)\}<0.
\]
This proves \eqref{eq: ell deriv bound}. Since $\Phi^{-1}$ is continuous and strictly increasing, $L(p)=\rho(\Phi^{-1}(p))$ is continuous and strictly decreasing for $0<p<1$. In particular, for every $s\ge0$,
\begin{equation}
\label{eq:proof-CM-Mills-increment}
 0\le\rho(t-s)-\rho(t)
 =-\int_{t-s}^t\rho'(u)\,du
 \le s.
\end{equation}

Now fix $0<p<1$ and put $t=\Phi^{-1}(p)$, so that $\Phi(t)=p$ and $\rho(t)=L(p)$. Since the derivative of $\log\Phi$ is $\rho$, the fundamental theorem of calculus and \eqref{eq:proof-CM-Mills-increment} give
\begin{equation}\label{eq:depth-bound}
\begin{aligned}
 \log\frac{p}{\Phi(\Phi^{-1}(p)-a)}
 &=\int_0^a\rho(t-s)\,ds\\
 &\le\int_0^a\{\rho(t)+s\}\,ds
 =aL(p)+\tfrac12a^2.
\end{aligned}
\end{equation}
For fixed $a\ge0$, differentiation gives
\[
 \frac{d}{dt}\log\frac{\Phi(t)}{\Phi(t-a)}
 =\rho(t)-\rho(t-a)\le0.
\]
Since $t=\Phi^{-1}(p)$ increases with $p$, this proves the asserted monotonicity of the logarithmic ratio on $(0,1)$. The case $a=0$ in \eqref{eq: CM rt bd} is immediate. Finally, for fixed $a\ge0$, as $p\uparrow1$ we have $\Phi^{-1}(p)\to+\infty$, and therefore $\Phi(\Phi^{-1}(p)-a)\to1$ and $L(p)\to0$. Thus the left-hand side of \eqref{eq:depth-bound} tends to zero, and the inequality and monotonicity also hold at $p=1$ under the stated convention. The same limit proves continuity of $L$ at $1$.

\subsection{Proof of Lemma~\ref{lm: depth propagation}}
\label{sec:proof-CM-depth}
The following lemma establishes the positive homogeneity and subadditivity of \(\kappa_H\).
\begin{lemma}[Properties of \(\kappa_H\)]
\label{lem:cert-support-gauge-properties}
Suppose \(H\ne\varnothing\), and let \(\kappa_H\) be defined by \eqref{eq:cert-support-gauge}.  If \(\kappa_H(q)<\infty\), then the minimum in \eqref{eq:cert-support-gauge} is attained.  Moreover,
\begin{equation}\label{eq: positive homo}
    \kappa_H(0)=0,\qquad
    \kappa_H(aq)=a\kappa_H(q)\quad(a>0),
\end{equation}
and, with the extended-real convention,
\begin{equation}\label{eq: subadd}
     \kappa_H(q_1+q_2)
    \le\kappa_H(q_1)+\kappa_H(q_2).
\end{equation}
\end{lemma}
\begin{proof}
    See Appendix~\ref{sec: proof lem:cert-support-gauge-properties}.
\end{proof}
If \(H=\varnothing\), then \(p_x=p_{\mu_i}=1\) and \(L_0=K_s=0\), so the conclusions are immediate.  Suppose \(H\ne\varnothing\). By Lemma~\ref{lem:cert-factorization}, \((x,z)\mapsto\mathfrak p_{x,H}(z)\) is Borel.  Composition with the continuous map \(x\mapsto(x,x\mathbf1_\cR)\) shows that \(x\mapsto p_x\) is Borel.

For \(U\in\{H,\cR\}\), the conditional mean formula gives
\[
 x\mathbf1_U-\mu^i_U(x)
 =\mu_i\mathbf1_U-\mu_U
  +(x-\mu_i)\left(\mathbf1_U-\frac{\Sigma_{U,i}}{\sigma_i^2}\right).
\]

The rectangles defining \(p_{\mu_i}\) and \(p_x\) have threshold vectors \(c_H(\mu_i,\mu_i\mathbf1_\cR)\) and \(c_H(x,x\mathbf1_\cR)\), respectively. For \(x\in\RR\), substituting the preceding identity into \eqref{eq:cert-affine-thresholds} yields
\begin{equation}
\label{eq:proof-reference-anchor-threshold}
\begin{aligned}
 &q:= c_H(\mu_i,\mu_i\mathbf1_\cR) - c_H(x,x\mathbf1_\cR)\\
 &\quad=-(x-\mu_i)\left[
    \mathbf1_H-\frac{\Sigma_{H,i}}{\sigma_i^2}
    -B_{H,\cR}\left(\mathbf1_\cR-
       \frac{\Sigma_{\cR,i}}{\sigma_i^2}\right)\right].
\end{aligned}
\end{equation}

The positive homogeneity of \(\kappa_H\), stated in \eqref{eq: positive homo}, and the definition of \(K_s\) in \eqref{eq:cert-reference-quantities} imply
\[
    \kappa_H(q)\le K_s|x-\mu_i|.
\]
By the attainment statement of the same lemma, there exists a minimizer \(s\in\operatorname{range}(\Gamma_{H,H})\) satisfying
\begin{equation}
\label{eq:proof-reference-oriented-lift}
    s_{H\setminus\cA}\ge q_{H\setminus\cA},\qquad
    s_{H\cap\cA}\le q_{H\cap\cA},\qquad
    \|\Gamma_{H,H}^{\dagger/2}s\|_2
    \le K_s|x-\mu_i|.
\end{equation}
Let \(A_0\subseteq\RR^H\) be the Borel rectangle defining \(p_{\mu_i}\). For any \(y\in\RR^H\) with \(y+s\in A_0\), and every \(m\in H\setminus\cA\),
\[
\begin{aligned}
 y_m&\le c_m(\mu_i,\mu_i\mathbf1_\cR)-s_m\\
    &\le c_m(\mu_i,\mu_i\mathbf1_\cR)-q_m
     =c_m(x,x\mathbf1_\cR).
\end{aligned}
\]
For \(m\in H\cap\cA\), the corresponding inequalities are
\[
\begin{aligned}
 y_m&>c_m(\mu_i,\mu_i\mathbf1_\cR)-s_m\\
    &\ge c_m(\mu_i,\mu_i\mathbf1_\cR)-q_m
     =c_m(x,x\mathbf1_\cR).
\end{aligned}
\]
Thus \(A_0-s\) is contained in the rectangle defining \(p_x\), including its strict lower constraints. By \eqref{eq: p_x}, \eqref{eq: p_mui}, \eqref{eq:proof-reference-oriented-lift}, and \eqref{eq:sharp-shift},
\begin{align*}
    p_x
    &\ge\PP(\zeta_H\in A_0-s)\\
    &\ge\Phi\left(\Phi^{-1}(p_{\mu_i})
       -\|\Gamma_{H,H}^{\dagger/2}s\|_2\right)\\
    &\ge\Phi(\Phi^{-1}(p_{\mu_i})-K_s|x-\mu_i|),
\end{align*}
which is \eqref{eq:cert-reference-propagation}.

If \(p_{\mu_i}=1\), the same lemma gives \(p_x=1\) for every \(x\), so \eqref{eq:cert-reference-depth} follows.  Suppose \(0<p_{\mu_i}<1\). If \(p_x=1\), then \(L(p_x)=0\) and \eqref{eq:cert-reference-depth} is immediate. Otherwise, recall \(\rho\) defined in \eqref{eq: def ell function}. Monotonicity of \(\Phi^{-1}\) and  the derivative bound of \(\rho\) in \eqref{eq: ell deriv bound} give
\begin{align*}
 L(p_x)
 &=\rho(\Phi^{-1}(p_x))\\
 &\le\rho(\Phi^{-1}(p_{\mu_i})-K_s|x-\mu_i|)\\
 &\le\rho(\Phi^{-1}(p_{\mu_i}))+K_s|x-\mu_i|\\
 &=L_0+K_s|x-\mu_i|.
\end{align*}
The second inequality is \eqref{eq:proof-CM-Mills-increment}. Since \(p_x>0\) for every \(x\) and \(L\) is continuous on \((0,1]\), the function \(x\mapsto L(p_x)\) is Borel.  This completes the proof.

\subsection{Proof of Corollary~\ref{col: nuisance ratio}}
\label{sec:proof-CM-nuisance-ratio}
We first work under the weaker condition \(\bar\kappa_B<\infty\); the local comparison below will additionally require \(p_x>0\) at the given value of \(x\). If \(H=\varnothing\), \(\mathfrak p_{x,H}\equiv1\), so all claims hold. Suppose \(H\ne\varnothing\). For fixed \((x,z)\in\RR\times\RR^\cR\), define the Borel rectangle
\[
 A_x(z):=\left\{y\in\RR^H:
 \begin{array}{ll}
 y_m\le c_m(x,z),&m\in H\setminus\cA,\\
 y_m>c_m(x,z),&m\in H\cap\cA
 \end{array}\right\}.
\]
Then \(\mathfrak p_{x,H}(z)=\PP(\zeta_H\in A_x(z))\).

We first compare arbitrary \(z,z'\in\RR^\cR\). Put \(\delta=z'-z\). By \eqref{eq: positive homo} and \eqref{eq:cert-KB}, \(\kappa_H(B_{H,\cR}\delta)\) is finite. Lemma~\ref{lem:cert-support-gauge-properties} therefore gives a minimizer \(s\in\operatorname{range}(\Gamma_{H,H})\) in \eqref{eq:cert-support-gauge} for \(q=B_{H,\cR}\delta\), with
\[
 \|\Gamma_{H,H}^{\dagger/2}s\|_2
 =\kappa_H(B_{H,\cR}\delta)\le \bar\kappa_B\|\delta\|_2.
\]
Because \(c_H(x,z')=c_H(x,z)-B_{H,\cR}\delta\), the coordinatewise inequalities in \eqref{eq:cert-support-gauge} imply
\begin{equation}
\label{eq:cert-rectangle-containment}
 A_x(z)-s\subseteq A_x(z').
\end{equation}
Indeed, for any \(y\in\RR^H\) with \(y+s\in A_x(z)\), and every \(m\in H\setminus\cA\),
\[
 y_m\le c_m(x,z)-s_m
 \le c_m(x,z)-(B_{H,\cR}\delta)_m=c_m(x,z'),
\]
whereas, for \(m\in H\cap\cA\),
\[
 y_m>c_m(x,z)-s_m
 \ge c_m(x,z)-(B_{H,\cR}\delta)_m=c_m(x,z').
\]
Consequently, whenever \(\mathfrak p_{x,H}(z)>0\), Lemma~\ref{lm: sharp CM lower bd} gives
\begin{equation}
\label{eq:cert-pointwise-sharp-comparison}
 \mathfrak p_{x,H}(z')
 \ge\Phi\left(
 \Phi^{-1}(\mathfrak p_{x,H}(z))
       -\bar\kappa_B\|z'-z\|_2\right).
\end{equation}
At \(\mathfrak p_{x,H}(z)=1\), the right-hand side is one. Now assume \(p_x>0\), fix the side length \(h(x)>0\), and write \(a=\sqrt{|\cR|}\,\bar\kappa_Bh(x)\). Every \(z\in C_{h(x)}^{\cR}(x)\) satisfies \(\|z-x\mathbf1_\cR\|_2\le\sqrt{|\cR|}\,h(x)\). Comparing the corner \(x\mathbf1_\cR\) to \(z\) in \eqref{eq:cert-pointwise-sharp-comparison} yields
\begin{equation}
\label{eq:cert-anchor-to-cube}
 \mathfrak p_{x,H}(z)
 \ge\Phi(\Phi^{-1}(p_x)-a)>0.
\end{equation}
If \(p_x=1\), this forces \(\mathfrak p_{x,H}(z)=1\) throughout \(C_{h(x)}^{\cR}(x)\), so \eqref{eq:cert-nuisance-ratio} holds. Suppose \(0<p_x<1\).

Fix \(z,z'\in C_{h(x)}^{\cR}(x)\).  If \(\mathfrak p_{x,H}(z)\le p_x\), then \eqref{eq:cert-anchor-to-cube}, applied to \(z'\), gives
\[
 \frac{\mathfrak p_{x,H}(z)}{\mathfrak p_{x,H}(z')}
 \le\frac{p_x}{\Phi(\Phi^{-1}(p_x)-a)}.
\]
If \(\mathfrak p_{x,H}(z)>p_x\), use \(\|z'-z\|_2\le\sqrt{|\cR|}\,h(x)\) in \eqref{eq:cert-pointwise-sharp-comparison}, obtaining
\[
 \frac{\mathfrak p_{x,H}(z)}{\mathfrak p_{x,H}(z')}
 \le
 \frac{\mathfrak p_{x,H}(z)}
 {\Phi(\Phi^{-1}(\mathfrak p_{x,H}(z))-a)}
 \le\frac{p_x}{\Phi(\Phi^{-1}(p_x)-a)},
\]
where the last inequality uses the fact that, for fixed \(a\ge0\), the ratio
\[
 p\longmapsto\frac{p}{\Phi(\Phi^{-1}(p)-a)},
 \qquad p\in(0,1],
\]
is nonincreasing by Lemma~\ref{lm: CM rt bd}. Taking logarithms of the comparison in either case and applying \eqref{eq: CM rt bd} with \(p=p_x\) and \(a=\sqrt{|\cR|}\,\bar\kappa_Bh(x)\) gives
\begin{equation}
\label{eq:cert-local-nuisance-ratio}
\begin{split}
    \log\frac{\mathfrak p_{x,H}(z)}{\mathfrak p_{x,H}(z')}
    &\le\log\frac{p_x}{\Phi(\Phi^{-1}(p_x)-a)}\\
    &\le\sqrt{|\cR|}\,\bar\kappa_Bh(x)L(p_x)
       +\tfrac12|\cR|\{\bar\kappa_Bh(x)\}^2.
\end{split}
\end{equation}
At \(p_x=1\), the middle logarithmic ratio is defined as zero by continuity, and the same inequalities hold. Under the hypotheses of the corollary, Lemma~\ref{lm: depth propagation} ensures \(p_x>0\) for every \(x\). Substituting \eqref{eq:cert-reference-depth} into \eqref{eq:cert-local-nuisance-ratio} gives
\[
    \log\frac{\mathfrak p_{x,H}(z)}{\mathfrak p_{x,H}(z')}
    \le\sqrt{|\cR|}\,\bar\kappa_Bh(x)\{L_0+K_s|x-\mu_i|\}
       +\tfrac12|\cR|\{\bar\kappa_Bh(x)\}^2
    =Q_*(x),
\]
with \(Q_*(x)\) as defined in \eqref{eq:new-Q}. Exponentiating proves \eqref{eq:cert-nuisance-ratio}, and \eqref{eq:cert-anchor-to-cube} gives the asserted positivity throughout the localization cube.

Finally, suppose \(\bar\kappa_B=0\). For every \(\delta\in\RR^\cR\), the positive-homogeneity identity \eqref{eq: positive homo} in Lemma~\ref{lem:cert-support-gauge-properties} and \eqref{eq:cert-KB} give
\[
    \kappa_H(B_{H,\cR}\delta)
    =\kappa_H(-B_{H,\cR}\delta)=0.
\]
Since \(s\in\operatorname{range}(\Gamma_{H,H})\) and \(\|\Gamma_{H,H}^{\dagger/2}s\|_2=0\) imply \(s=0\), the attained zero minima show that \(0\) is feasible in both minimization problems defining \(\kappa_H(B_{H,\cR}\delta)\) and \(\kappa_H(-B_{H,\cR}\delta)\). Thus,
\[
\begin{aligned}
    (B_{H,\cR}\delta)_m&\le0,
    \qquad -(B_{H,\cR}\delta)_m\le0,
    &&m\in H\setminus\cA,\\
    (B_{H,\cR}\delta)_m&\ge0,
    \qquad -(B_{H,\cR}\delta)_m\ge0,
    &&m\in H\cap\cA.
\end{aligned}
\]
Consequently,
\[
    (B_{H,\cR}\delta)_m=0\qquad(m\in H).
\]
As \(\delta\) was arbitrary, \(B_{H,\cR}=0\). The thresholds \(c_H(x,z)\), and hence \(\mathfrak p_{x,H}(z)\), are therefore independent of \(z\). Thus, under the corollary's hypotheses, \eqref{eq:cert-nuisance-ratio} holds with equality and \(Q_*(x)=0\).

\subsection{Proof of Lemma~\ref{cor:cert-explicit-rates}}\label{sec:proof-lm-cert-finite-checks}
We first derive a bound for \(\kappa_H\) using shifts along the vector \(\ell\). Since \(\Gamma_{H,H}\succeq\ell\ell^\top\), for any \(u\in\ker(\Gamma_{H,H})\),
\[
    0\le u^\top(\Gamma_{H,H}-\ell\ell^\top)u
    =-(u^\top\ell)^2.
\]
Thus \(\ell\) is orthogonal to \(\ker(\Gamma_{H,H})\), and hence \(\ell\in\operatorname{range}(\Gamma_{H,H})\). Moreover, applying the same covariance inequality to \(u=\Gamma_{H,H}^{\dagger}\ell\) gives
\[
\begin{aligned}
    \bigl(\ell^\top\Gamma_{H,H}^{\dagger}\ell\bigr)^2
    &=
    \ell^\top\Gamma_{H,H}^{\dagger}
        (\ell\ell^\top)\Gamma_{H,H}^{\dagger}\ell\\
    &\le
    \ell^\top\Gamma_{H,H}^{\dagger}
        \Gamma_{H,H}\Gamma_{H,H}^{\dagger}\ell
    =
    \ell^\top\Gamma_{H,H}^{\dagger}\ell.
\end{aligned}
\]
Therefore,
\[
    \|\Gamma_{H,H}^{\dagger/2}\ell\|_2^2
    =\ell^\top\Gamma_{H,H}^{\dagger}\ell
    \le1.
\]

For \(q\in\RR^H\), set
\[
    t:=\max_{m\in H}\frac{|q_m|}{|\ell_m|},
    \qquad s:=t\ell.
\]
Then \(s\in\operatorname{range}(\Gamma_{H,H})\), and
\[
\begin{aligned}
    s_m&\ge |q_m|\ge q_m,
    &&m\in H\setminus\cA,\\
    s_m&\le-|q_m|\le q_m,
    &&m\in H\cap\cA.
\end{aligned}
\]
Thus \(s\) is feasible in the definition of \(\kappa_H(q)\), and
\begin{equation}
\label{eq:cert-direct-factor-gauge}
    \kappa_H(q)
    \le
    \|\Gamma_{H,H}^{\dagger/2}s\|_2
    \le
    \max_{m\in H}\frac{|q_m|}{|\ell_m|}
    \le\frac{\|q\|_\infty}{\ell_0}.
\end{equation}

Applying \eqref{eq:cert-direct-factor-gauge} to \(q=B_{H,\cR}\delta\) and taking the supremum over \(\|\delta\|_2\le1\), we obtain
\[
    \bar\kappa_B
    \le
    \max_{m\in H}\frac{\|B_{m,\cR}\|_2}{|\ell_m|}.
\]
The regression covariance identity
\[
    B_{H,\cR}\Sigma^i_{\cR,\cR}B_{H,\cR}^{\top}
    =
    \Sigma^i_{H,H}-\Gamma_{H,H}
\]
implies, for every \(m\in H\),
\[
\begin{aligned}
    \lambda^2\|B_{m,\cR}\|_2^2
    &\le
    B_{m,\cR}\Sigma^i_{\cR,\cR}B_{m,\cR}^{\top}\\
    &=\Sigma^i_{mm}-\Gamma_{mm}.
\end{aligned}
\]
Consequently,
\[
    \bar\kappa_B
    \le
    \frac1{\lambda}
    \max_{m\in H}
    \frac{\sqrt{\Sigma^i_{mm}-\Gamma_{mm}}}{|\ell_m|}
    \le
    \frac{\bar\delta_H}{\ell_0\lambda},
\]
which proves the bound for \(\bar\kappa_B\) in \eqref{eq:cert-K-anchor}.

We next bound \(K_s\). The assumptions \(\sigma_i^2>0\) and \(\Sigma^i_{\cR,\cR}\succ0\) imply \(\Sigma_{\mathcal J,\mathcal J}\succ0\) by the Schur-complement criterion. In particular, \(\lambda_{\mathcal J}>0\). The block inverse formula gives
\[
    \Sigma_{H,\mathcal J}\Sigma_{\mathcal J,\mathcal J}^{-1}\mathbf1_{\mathcal J}
    =
    \frac{\Sigma_{H,i}}{\sigma_i^2}
    +
    B_{H,\cR}
    \left(
        \mathbf1_\cR-\frac{\Sigma_{\cR,i}}{\sigma_i^2}
    \right).
\]
Hence the vector in \eqref{eq:cert-reference-quantities} multiplying \(\epsilon\) can be written as
\[
    \mathbf1_H-\frac{\Sigma_{H,i}}{\sigma_i^2}
    -
    B_{H,\cR}
    \left(
        \mathbf1_\cR-\frac{\Sigma_{\cR,i}}{\sigma_i^2}
    \right)
    =
    \mathbf1_H-\Sigma_{H,\mathcal J}\Sigma_{\mathcal J,\mathcal J}^{-1}\mathbf1_{\mathcal J}.
\]
Since \(K_s\) is the maximum of \(\kappa_H\) evaluated at the two signs of this vector, \eqref{eq:cert-direct-factor-gauge} yields
\[
    K_s
    \le
    \max_{m\in H}
    \frac{
        \left|1-\Sigma_{m,\mathcal J}
        \Sigma_{\mathcal J,\mathcal J}^{-1}\mathbf1_{\mathcal J}\right|
    }{|\ell_m|}.
\]

For each \(m\in H\), weighted Cauchy--Schwarz gives
\[
\begin{aligned}
    \left|
        \Sigma_{m,\mathcal J}\Sigma_{\mathcal J,\mathcal J}^{-1}\mathbf1_{\mathcal J}
    \right|
    &\le
    \sqrt{
        \Sigma_{m,\mathcal J}\Sigma_{\mathcal J,\mathcal J}^{-1}\Sigma_{\mathcal J,m}
    }\,
    \sqrt{
        \mathbf1_{\mathcal J}^\top\Sigma_{\mathcal J,\mathcal J}^{-1}\mathbf1_{\mathcal J}
    }\\
    &=
    \sqrt{\sigma_m^2-\Gamma_{mm}}\,
    \sqrt{
        \mathbf1_{\mathcal J}^\top\Sigma_{\mathcal J,\mathcal J}^{-1}\mathbf1_{\mathcal J}
    }.
\end{aligned}
\]
Here the equality follows because \(\Gamma_{mm}\) is the conditional variance of \(X_m\) given \(X_{\mathcal J}\). Since \(\lambda_{\mathcal J}^2=\lambda_{\min}(\Sigma_{\mathcal J,\mathcal J})\) and \(|\mathcal J|=r+1\),
\[
    \mathbf1_{\mathcal J}^\top\Sigma_{\mathcal J,\mathcal J}^{-1}\mathbf1_{\mathcal J}
    \le
    \frac{\|\mathbf1_{\mathcal J}\|_2^2}{\lambda_{\mathcal J}^2}
    =
    \frac{r+1}{\lambda_{\mathcal J}^2}.
\]
Combining these estimates with \(|\ell_m|\ge\ell_0\) and \(\sqrt{\sigma_m^2-\Gamma_{mm}}\le\bar\sigma_H\) gives
\[
\begin{aligned}
    K_s
    &\le
    \max_{m\in H}
    \frac{
        1+\sqrt{\sigma_m^2-\Gamma_{mm}}\,
        \sqrt{\mathbf1_{\mathcal J}^\top
              \Sigma_{\mathcal J,\mathcal J}^{-1}\mathbf1_{\mathcal J}}
    }{|\ell_m|}\\
    &\le
    \frac1{\ell_0}
    \left(
        1+\frac{\bar\sigma_H\sqrt{r+1}}{\lambda_{\mathcal J}}
    \right),
\end{aligned}
\]
which proves the bound for \(K_s\) in \eqref{eq:cert-K-anchor}.

Next we prove the reference probability lower bound \eqref{eq:cert-reference-factor-floor}. By the condition $ \Gamma_{H,H}\succeq\ell\ell^\top$, we may represent \(\zeta_H\) in distribution as \(\ell G+\xi\), where
\[
    G\sim N(0,1),
    \qquad
    \xi\sim N(0,\Gamma_{H,H}-\ell\ell^\top)
\]
are independent. We use this representation to compute \(p_{\mu_i}\). Set \(T_H:=\tau_H\sqrt{2\log(2|H|)}\) and define
\[
    E_\xi:=
    \{\xi_m\le T_H\ (m\in H\setminus\cA),\
      \xi_m\ge-T_H\ (m\in H\cap\cA)\}.
\]
Since \(\operatorname{Var}(\xi_m)=\Gamma_{mm}-\ell_m^2\le \tau_H^2\), the Gaussian tail bound and a union bound give, for \(\tau_H>0\),
\begin{equation}
\label{eq:cert-good-residual-event-proof}
    \PP(E_\xi)
    \ge 1-|H|\exp(-T_H^2/(2\tau_H^2))
    =\frac12.
\end{equation}
The same lower bound holds when \(\tau_H=0\), since then \(\xi=0\) almost surely and \(\PP(E_\xi)=1\).

Put \(q_0=(D_0+T_H)/\ell_0\ge0\).  The definition of \(D_0\) gives
\begin{equation}
\label{eq:cert-D0-coordinate-bounds-proof}
\begin{aligned}
 -D_0&\le c_m(\mu_i,\mu_i\mathbf1_\cR)
       &&(m\in H\setminus\cA),\\
 D_0&\ge c_m(\mu_i,\mu_i\mathbf1_\cR)
       &&(m\in H\cap\cA).
\end{aligned}
\end{equation}
On \(E_\xi\cap\{G<-q_0\}\), for \(m\in H\setminus\cA\),
\[
\begin{aligned}
 \zeta_m&=\ell_mG+\xi_m<-\ell_mq_0+T_H\\
 &\le-\ell_0q_0+T_H
  =-D_0\le c_m(\mu_i,\mu_i\mathbf1_\cR).
\end{aligned}
\]
For \(m\in H\cap\cA\), multiplication by the negative \(\ell_m\) instead gives
\[
\begin{aligned}
 \zeta_m&=\ell_mG+\xi_m>-\ell_mq_0-T_H\\
 &\ge\ell_0q_0-T_H
  =D_0\ge c_m(\mu_i,\mu_i\mathbf1_\cR).
\end{aligned}
\]
Consequently,
\begin{equation}
\label{eq:cert-factor-anchor-inclusion-proof}
 E_\xi\cap\{G<-q_0\}
 \subseteq
 \left\{\begin{array}{l}
   \zeta_{H\setminus\cA}\le c_{H\setminus\cA}(\mu_i,\mu_i\mathbf1_\cR),\\
   \zeta_{H\cap\cA}>c_{H\cap\cA}(\mu_i,\mu_i\mathbf1_\cR)
 \end{array}\right\}.
\end{equation}
Since \(G\) and \(E_\xi\) are independent,
\[
 p_{\mu_i}\ge\PP(E_\xi)\PP(G<-q_0)
 \ge\tfrac12\Phi(-q_0)>0,
\]
which proves \eqref{eq:cert-reference-factor-floor}.

It remains to bound \(L_0=L(p_{\mu_i})\) in \eqref{eq:cert-reference-factor-depth}.  By monotonicity of \(L\),
\[
 L_0\le L(\tfrac12\Phi(-q_0)).
\]
We show that \(L(\tfrac12\Phi(-q))\le q+L(1/4)\) for \(q\ge0\). Recall \(\rho(t)=\phi(t)/\Phi(t)\) from \eqref{eq: def ell function}. By \eqref{eq: ell deriv bound}, \(0<-\rho'(-t)<1\). Let
\[
 b(q):=-\Phi^{-1}(\tfrac12\Phi(-q)),\qquad q\ge0.
\]
Since \(\Phi(-b(q))=\tfrac12\Phi(-q)<\Phi(-q)\), one has \(b(q)>q\).  Differentiating this identity gives
\[
 b'(q)=\frac{\phi(q)}{2\phi(b(q))}
       =\frac{\rho(-q)}{\rho(-b(q))}\in(0,1),
\]
where the final inclusion follows because \(\rho\) is positive and strictly decreasing and \(-b(q)<-q\). Since \(L(\tfrac12\Phi(-q))=\rho(-b(q))\), the chain rule yields
\[
 0<\frac{d}{dq}L(\tfrac12\Phi(-q))
   =-\rho'(-b(q))b'(q)<1.
\]
Integrating from \(0\) to \(q_0\) gives
\[
 L_0\le L(\tfrac12\Phi(-q_0))
 \le L(1/4)+q_0
 =L(1/4)+\frac{D_0}{\ell_0}
       +\frac{\tau_H}{\ell_0}\sqrt{2\log(2|H|)}.
\]
This completes \eqref{eq:cert-reference-factor-depth}.

\subsection{Proof of Proposition~\ref{prop:cert-positive-conditional-variance}}
\label{sec:proof-positive-conditional-variance}
Fix \(x\in\RR\) with \(N_x\ne\varnothing\), and choose \(z_0\in N_x\). Since \(\mathfrak p_x(z_0)>0\), \eqref{eq:cert-factorization} forces \(z_0\in F_x\), so \(\mathfrak p_{x,H}(z_0)=\mathfrak p_x(z_0)>0\). Since \(\bar\kappa_B<\infty\), \eqref{eq:cert-pointwise-sharp-comparison} gives, for every \(z\in\RR^\cR\),
\begin{equation}
\label{eq:cert-positive-support-propagation}
    \mathfrak p_{x,H}(z)
    \ge
    \Phi\left(
       \Phi^{-1}(\mathfrak p_{x,H}(z_0))
       -\bar\kappa_B\|z-z_0\|_2
    \right)>0,
\end{equation}
with value one on the right when \(\mathfrak p_{x,H}(z_0)=1\). If \(H=\varnothing\), the same conclusion holds because \(\mathfrak p_{x,H}\equiv1\).  Substituting into \eqref{eq:cert-factorization} yields
\begin{equation}
\label{eq:cert-support-feasible-identity}
    N_x=F_x
    \qquad\text{whenever }\bar\kappa_B<\infty\text{ and }N_x\ne\varnothing.
\end{equation}

Now fix \(x\in\RR\) and \(0<u<h(x)\) such that \(\Leb_{|\cR|}(C_u^\cR(x)\cap N_x)>0\). Then \(N_x\ne\varnothing\). Since \(H_0=\varnothing\), \eqref{eq:cert-feasible-region} and \eqref{eq:cert-support-feasible-identity} give \(N_x=F_x=\RR^\cR\). Thus the Borel cube \(D=C_{h(x)}^\cR(x)\) is contained in \(N_x\), and
\[
    \Leb_{|\cR|}(D)
    =\prod_{\ell\in\cR}\Leb_1((x,x+h(x)])
    =h(x)^{|\cR|}\ge\{h(x)-u\}^{|\cR|}.
\]
This proves \eqref{eq:cert-full-cube-volume} and gives \eqref{eq:two_region_volume_floor} with \(\nu=1\).

\subsection{Proof of Proposition~\ref{prop:cert-recession-LP}}
\label{sec:proof-recession-LP}

Define
\begin{equation}
\label{eq:cert-recession-objects}
\begin{aligned}
    \cK_B&:=\{v\in\RR^\cR:
       B_{H_0\setminus\cA,\cR}v\le0,\quad
       B_{H_0\cap\cA,\cR}v\ge0\},\\
    P_B&:=\cK_B\cap[0,1]^\cR.
\end{aligned}
\end{equation}
Since the uniform distribution has density one on the unit cube, \eqref{eq:cert-oriented-row} gives \(\nu_B=\Leb_{|\cR|}(P_B)\).

We first show that if \(F_x\ne\varnothing\), then
\begin{equation}
\label{eq:cert-recession-identity}
    \cK_B =\operatorname{rec}(F_x),
\end{equation}
where \(\operatorname{rec}(F_x):=\{v:z+tv\in F_x\text{ for every } z\in F_x,\ t\ge0\}\). We will then show that, whenever \(0<u<h(x)\) and \(C_u^{\cR}(x)\cap F_x\ne\varnothing\),
\begin{equation}
\label{eq:cert-recession-volume}
    \Leb_{|\cR|}(C_{h(x)}^{\cR}(x)\cap F_x)
    \ge\nu_B\{h(x)-u\}^{|\cR|}.
\end{equation}

To prove \eqref{eq:cert-recession-identity}, note that \eqref{eq:cert-affine-thresholds} gives
\begin{equation}
\label{eq:cert-recession-threshold-shift}
    c_m(x,z+tv)=c_m(x,z)-tB_{m,\cR}v,
    \qquad m\in H_0.
\end{equation}
Suppose \(F_x\ne\varnothing\). If \(v\in\cK_B\), then for every \(z\in F_x\) and \(t\ge0\),
\[
\begin{aligned}
    c_m(x,z+tv)&\ge c_m(x,z)\ge0 &&(m\in H_0\setminus\cA),\\
    c_m(x,z+tv)&\le c_m(x,z)<0 &&(m\in H_0\cap\cA).
\end{aligned}
\]
These inequalities also hold for zero rows of \(B\). Hence \(z+tv\in F_x\), proving \(\cK_B\subseteq\operatorname{rec}(F_x)\).

Conversely, if \(v\notin\cK_B\), then either \(B_{m,\cR}v>0\) for some \(m\in H_0\setminus\cA\), or \(B_{m,\cR}v<0\) for some \(m\in H_0\cap\cA\). Fix \(z\in F_x\) and choose
\[
    t>\frac{|c_m(x,z)|}{|B_{m,\cR}v|}.
\]
By \eqref{eq:cert-recession-threshold-shift}, the first case gives \(c_m(x,z+tv)<0\), and the second gives \(c_m(x,z+tv)>0\). In either case \(z+tv\notin F_x\), proving \eqref{eq:cert-recession-identity}.

We next prove \eqref{eq:cert-recession-volume}. Fix \(x\in\RR\) and \(0<u<h(x)\) such that \(C_u^{\cR}(x)\cap F_x\ne\varnothing\), and choose \(z_0\in C_u^{\cR}(x)\cap F_x\). For \(v\in P_B\), \eqref{eq:cert-recession-identity} gives \(z_0+\{h(x)-u\}v\in F_x\), and each \(\ell\in\cR\) satisfies
\[
    x<z_{0,\ell}\le z_{0,\ell}+\{h(x)-u\}v_\ell
       \le x+u+\{h(x)-u\}=x+h(x).
\]
Therefore
\begin{equation}
\label{eq:cert-recession-translated-set}
    z_0+\{h(x)-u\}P_B\subseteq C_{h(x)}^{\cR}(x)\cap F_x.
\end{equation}
The set \(P_B\) is compact and hence Borel. Translation invariance and scaling of Lebesgue measure yield
\[
\begin{aligned}
    \Leb_{|\cR|}(C_{h(x)}^{\cR}(x)\cap F_x)
    &\ge\Leb_{|\cR|}\bigl(z_0+\{h(x)-u\}P_B\bigr)\\
    &=\{h(x)-u\}^{|\cR|}\Leb_{|\cR|}(P_B)
     =\nu_B\{h(x)-u\}^{|\cR|},
\end{aligned}
\]
which proves \eqref{eq:cert-recession-volume}.

Each map \(z\mapsto c_m(x,z)\) in \eqref{eq:cert-affine-thresholds} is continuous. By \eqref{eq:cert-feasible-region}, \(F_x\) is a finite intersection of inverse images of \([0,\infty)\) and \((-\infty,0)\). Thus \(F_x\) and \(D=C_{h(x)}^{\cR}(x)\cap F_x\) are Borel. Equation~\eqref{eq:cert-recession-volume} gives
\[
    \Leb_{|\cR|}(D)
    \ge\nu_B\{h(x)-u\}^{|\cR|},
\]
which proves \eqref{eq:cert-LP-witness-volume}.

We now turn to the volume of the largest inscribed box. The pair \((v,\eta)=(0,0)\) satisfies \eqref{eq:cert-box-constraints}. The coordinate constraints imply \(0\le\eta_\ell\le1/2\) and \(0\le v_\ell\le1\) for every \(\ell\in\cR\). Thus the feasible set is a nonempty closed subset of \([0,1]^\cR\times[0,1/2]^\cR\), and hence is compact. The product objective in \eqref{eq:cert-box-optimum} is continuous, so its maximum is attained.

To prove \eqref{eq:cert-box-volume}, fix any pair \((v,\eta)\) satisfying \eqref{eq:cert-box-constraints}, and take \(e\in\RR^\cR\) with \(|e_\ell|\le\eta_\ell\) for every \(\ell\in\cR\). The coordinate constraints give \(v+e\in[0,1]^\cR\), and
\[
    |B_{m,\cR}e|
    \le\sum_{\ell\in\cR}|B_{m,\ell}|\eta_\ell
    =|B_{m,\cR}|\eta,
    \qquad m\in H_0.
\]
Together with the row constraints, this yields
\[
\begin{aligned}
    B_{m,\cR}(v+e)
    &\le-|B_{m,\cR}|\eta+|B_{m,\cR}|\eta=0,
       &&m\in H_0\setminus\cA,\\
    B_{m,\cR}(v+e)
    &\ge|B_{m,\cR}|\eta-|B_{m,\cR}|\eta=0,
       &&m\in H_0\cap\cA.
\end{aligned}
\]
These inequalities also cover zero rows. Therefore
\begin{equation}
\label{eq:cert-anisotropic-box-containment}
    \prod_{\ell\in\cR}[v_\ell-\eta_\ell,v_\ell+\eta_\ell]
    \subseteq P_B.
\end{equation}
Taking volumes gives
\[
\begin{aligned}
    \nu_B
    &=\Leb_{|\cR|}(P_B)\\
    &\ge\Leb_{|\cR|}\left(
       \prod_{\ell\in\cR}[v_\ell-\eta_\ell,v_\ell+\eta_\ell]
       \right)
     =\prod_{\ell\in\cR}2\eta_\ell.
\end{aligned}
\]
This proves \eqref{eq:cert-box-volume}. Maximizing over all feasible pairs yields \(\eta_B\le\nu_B\), as asserted in \eqref{eq:cert-box-optimum}. In particular, \(\eta_B>0\) implies \(\nu_B>0\).

Conversely, suppose \(\nu_B>0\), and put \(M_+:=\{m\in H_0:B_{m,\cR}\ne0\}\). Each of the sets \(\{v:v_\ell=0\}\) and \(\{v:v_\ell=1\}\), \(\ell\in\cR\), and each set \(\{v:B_{m,\cR}v=0\}\), \(m\in M_+\), is a hyperplane of zero \(\Leb_{|\cR|}\)-measure. Since there are finitely many such hyperplanes,
\[
    \Leb_{|\cR|}\left(
       \bigcup_{\ell\in\cR}\{v:v_\ell\in\{0,1\}\}
       \ \cup\
       \bigcup_{m\in M_+}\{v:B_{m,\cR}v=0\}
    \right)=0.
\]
Since \(\Leb_{|\cR|}(P_B)=\nu_B>0\), choose \(v'\in P_B\) outside this union. Then \(0<v'_\ell<1\) for each \(\ell\in\cR\), and
\[
\begin{aligned}
    B_{m,\cR}v'&<0 &&(m\in M_+\setminus\cA),\\
    B_{m,\cR}v'&>0 &&(m\in M_+\cap\cA).
\end{aligned}
\]
Set
\[
    t:=\min\left(
       \frac12,\ \min_{\ell\in\cR}v'_\ell,\
       \min_{\ell\in\cR}(1-v'_\ell),\
       \min_{m\in M_+}
          \frac{|B_{m,\cR}v'|}{\|B_{m,\cR}\|_1}
    \right)>0,
\]
where the last minimum is \(+\infty\) if \(M_+=\varnothing\). Taking \(\eta=t\one_\cR\) gives \(0<\eta_\ell\le v'_\ell\le1-\eta_\ell\) for every \(\ell\in\cR\). Moreover,
\[
\begin{aligned}
    B_{m,\cR}v'&\le-t\|B_{m,\cR}\|_1
       =-|B_{m,\cR}|\eta,
       &&m\in M_+\setminus\cA,\\
    B_{m,\cR}v'&\ge t\|B_{m,\cR}\|_1
       =|B_{m,\cR}|\eta,
       &&m\in M_+\cap\cA.
\end{aligned}
\]
For the zero rows, both sides of the corresponding row constraints vanish. Thus \((v',t\one_\cR)\) satisfies \eqref{eq:cert-box-constraints}, and
\[
    \eta_B\ge\prod_{\ell\in\cR}2t=(2t)^{|\cR|}>0.
\]
This proves \eqref{eq:cert-recession-equivalence}.

Finally, suppose \(\eta_B>0\). Every maximizing pair \((v^*,\eta^*)\) in \eqref{eq:cert-box-optimum} has \(\eta^*_\ell>0\) for every \(\ell\in\cR\), since otherwise its product would vanish. For any pair \((v,\eta)\) satisfying \eqref{eq:cert-box-constraints} with \(\eta_\ell>0\) for every \(\ell\in\cR\),
\[
    \log\left(\prod_{\ell\in\cR}2\eta_\ell\right)
    =\sum_{\ell\in\cR}\log(2\eta_\ell).
\]
Since the logarithm is strictly increasing, \eqref{eq:cert-box-log-program} has the same maximizers as \eqref{eq:cert-box-optimum}, and its maximum is attained. Its feasible set is convex because all constraints are linear, and its objective is independent of \(v\) and concave in \(\eta\). Thus it is a convex optimization problem.

\subsection{Proofs of the final Cameron--Martin corollaries}

\subsubsection{Proof of Corollary~\ref{cor:cert-CM-assumption-output}}
\label{sec:proof-complete-CM}
The Schur-complement criterion gives \(\Sigma_{\mathcal J,\mathcal J}\succ0\), hence \(\lambda_{\mathcal J}>0\). By \eqref{eq:cert-CM-affine-coefficients}, \(b_0\ge\lambda^{-1}>0\) and \(b_1\ge0\). In \eqref{eq:cert-CM-scale}, \(h(x)=\{b_0+b_1m_i(x)\}^{-1}\), so \(h\) is strictly positive and continuous.

We first verify condition~\textnormal{(i)}. For every \(j\in\cR\), substituting \(\mu_j^i(x)=\mu_j+\sigma_{ij}(x-\mu_i)/\sigma_i^2\) gives
\begin{equation}
\label{eq:proof-CM-anchor-displacement}
\begin{aligned}
    x-\mu_j^i(x)
    &=\mu_i-\mu_j+
       \left(1-\frac{\sigma_{ij}}{\sigma_i^2}\right)(x-\mu_i),\\
    |x-\mu_j^i(x)|
    &\le|\mu_i-\mu_j|
       +\frac{|\sigma_i^2-\sigma_{ij}|}{\sigma_i}\,m_i(x).
\end{aligned}
\end{equation}
Using \eqref{eq:proof-CM-anchor-displacement} and the definitions of \(t_x\) and \(\lambda\) in \eqref{eq:cert-active-quantities}, we obtain
\begin{equation}
\label{eq:proof-CM-active-width}
\begin{aligned}
    t_x
    &\le\frac{\|x\mathbf1_\cR-\mu^i_\cR(x)\|_2}
                 {\lambda\sqrt r}
     \le\frac1\lambda
          \max_{j\in\cR}|x-\mu_j^i(x)|,\\
    \frac{1+t_x}{\lambda}
    &\le
       \frac{\lambda+\max_{j\in\cR}|\mu_i-\mu_j|}{\lambda^2}
       +\frac{\max_{j\in\cR}|\sigma_i^2-\sigma_{ij}|}
              {\sigma_i\lambda^2}\,m_i(x)\\
    &\le b_0+b_1m_i(x)=\frac1{h(x)},
\end{aligned}
\end{equation}
where the last inequality follows from \eqref{eq:cert-CM-affine-coefficients}. For every \(b_1\ge0\), \eqref{eq:cert-CM-scale} gives
\begin{equation}
\label{eq:proof-CM-affine-width}
    \frac{1+\chi+m_i(x)}{\omega}
    =\max(b_0,\omega^{-1})+\omega^{-1}m_i(x)
    \ge\frac1{h(x)}.
\end{equation}
Combining \eqref{eq:proof-CM-active-width} with \eqref{eq:proof-CM-affine-width} verifies \eqref{eq:cert-auxiliary-localization}. Lemma~\ref{lem:active_localization} therefore establishes condition~\textnormal{(i)}.

Next we verify the bound \(Q_*(x)\le Q(x)\). Define
\begin{equation}
\label{eq:cert-CM-explicit-cost}
\begin{aligned}
   \tilde Q(x):={}&
       \frac{\sqrt r\,\bar\delta_Hh(x)}{\ell_0\lambda}
       \Bigg[L(1/4)
       +\frac{D_0+\tau_H\sqrt{2\log(2(|H|\vee1))}}{\ell_0}\\
    &\qquad\qquad{}+\frac{|x-\mu_i|}{\ell_0}
        \left(1+\frac{\bar\sigma_H\sqrt{r+1}}
                         {\lambda_{\mathcal J}}\right)\Bigg]
       +\frac r2
       \left\{\frac{\bar\delta_Hh(x)}{\ell_0\lambda}\right\}^2.
\end{aligned}
\end{equation}
We will establish that \(Q_*(x)\le \tilde Q(x) \le Q(x)\), where $Q_*(x)$ is defined in \eqref{eq:new-Q} and used in \eqref{eq:cert-nuisance-ratio}.

Suppose first that \(H\ne\varnothing\). Equations~\eqref{eq:cert-reference-factor-floor} and \eqref{eq:cert-K-anchor} give \(p_{\mu_i}>0\), \(\bar\kappa_B<\infty\), and \(K_s<\infty\). Substituting \eqref{eq:cert-K-anchor} and \eqref{eq:cert-reference-factor-depth} into \eqref{eq:new-Q} gives \(Q_*(x)\le \tilde Q(x)\). Corollary~\ref{col: nuisance ratio} therefore gives \(\mathfrak p_{x,H}(z)>0\) for every \(z\in C_{h(x)}^\cR(x)\), and \eqref{eq:cert-nuisance-ratio} yields
\begin{equation}
\label{eq:proof-CM-nuisance-comparison}
    \mathfrak p_{x,H}(z)
       \le e^{\tilde Q(x)}\mathfrak p_{x,H}(z'),
    \qquad z,z'\in C_{h(x)}^\cR(x).
\end{equation}
When \(H=\varnothing\), the conventions \(\mathfrak p_{x,H}\equiv1\) and \(\bar\delta_H=0\) give \(\tilde Q(x)=0\), and \eqref{eq:proof-CM-nuisance-comparison} holds in this case as well.

It remains to show that \(\tilde Q(x)\le Q(x)\). If \(\bar\delta_H=0\), then \(\tilde Q(x)=Q(x)=0\). If \(\bar\delta_H>0\), define
\begin{equation}
\label{eq:proof-CM-cost-quantities}
\begin{aligned}
    a(x)&:=\frac1{\sqrt r}
       \Bigg[L(1/4)
       +\frac{D_0+\tau_H\sqrt{2\log(2(|H|\vee1))}}{\ell_0}\\
    &\hspace{5em}
       +\frac{|x-\mu_i|}{\ell_0}
        \left(1+\frac{\bar\sigma_H\sqrt{r+1}}
                         {\lambda_{\mathcal J}}\right)\Bigg],\\
    y(x)&:=\frac{\bar\delta_Hh(x)}{\ell_0\lambda}.
\end{aligned}
\end{equation}
Since \(|x-\mu_i|=\sigma_i m_i(x)\), \eqref{eq:cert-CM-affine-coefficients} and \eqref{eq:proof-CM-cost-quantities} give
\begin{equation}
\label{eq:proof-CM-cost-control}
    \frac1{h(x)}
    \ge\frac{\bar\delta_H}{\ell_0\lambda}\{1+a(x)\},
    \qquad
    0\le y(x)\le\frac1{1+a(x)}.
\end{equation}
Using \eqref{eq:cert-CM-explicit-cost} and \eqref{eq:proof-CM-cost-quantities}, we obtain
\[
\begin{aligned}
    0\le\frac{\tilde Q(x)}r
    &=a(x)y(x)+\frac{y(x)^2}{2}\\
    &\le\frac{a(x)}{1+a(x)}
       +\frac1{2\{1+a(x)\}^2}\\
    &=1-\frac{a(x)+1/2}{\{1+a(x)\}^2}\le1.
\end{aligned}
\]

Thus \(\tilde Q(x)\le r\II(\bar\delta_H>0)=Q(x)\) by \eqref{eq:cert-CM-scale}.

It remains to verify conditions~\textnormal{(ii)} and \textnormal{(iii)} on the same set. Fix \(x\in\RR\) and \(u>0\) such that
\[
    u\le h(x)/2,\qquad
    \Leb_r(C_u^\cR(x)\cap N_x)>0.
\]
In both cases, \(\mathfrak p_{x,H}>0\) throughout \(C_{h(x)}^\cR(x)\). Equation~\eqref{eq:cert-factorization} therefore yields
\[
    C_{h(x)}^\cR(x)\cap N_x
    =C_{h(x)}^\cR(x)\cap F_x.
\]
In particular, \(C_u^\cR(x)\cap F_x\ne\varnothing\). Take
\[
    D:=C_{h(x)}^\cR(x)\cap F_x.
\]
By \eqref{eq:cert-feasible-region}, \(F_x\), and hence \(D\), is Borel. Since \(u<h(x)\), \eqref{eq:cert-factorization} and \eqref{eq:cert-LP-witness-volume} give
\begin{equation}
\label{eq:proof-CM-volume-floor}
    D\subseteq N_x,\qquad
    \Leb_r(D)\ge\nu_B\{h(x)-u\}^r.
\end{equation}
For every \(z\in C_u^\cR(x)\) and \(z'\in D\), \eqref{eq:cert-factorization}, \eqref{eq:proof-CM-nuisance-comparison}, and \(\tilde Q(x)\le Q(x)\) give
\[
    \mathfrak p_x(z)
    \le\mathfrak p_{x,H}(z)
    \le e^{Q(x)}\mathfrak p_{x,H}(z')
    =e^{Q(x)}\mathfrak p_x(z').
\]
Taking the essential supremum over \(z\) and the essential infimum over \(z'\) proves condition~\textnormal{(ii)}. Equation~\eqref{eq:proof-CM-volume-floor} proves condition~\textnormal{(iii)} with the same Borel set \(D\) and \(\nu=\nu_B\). Finally, \eqref{eq:effective-certificate-cost} gives
\[
    \Lambda(x)=e^{1+Q(x)/r}\nu_B^{-1/r}
       =e^{1+\II(\bar\delta_H>0)}\nu_B^{-1/r}
       \le e^2\nu_B^{-1/r}.
\]
\subsubsection{Proof of Corollary~\ref{cor:cert-uniform-rate}}
\label{sec:proof-uniform-CM}

We first bound the coefficients in \eqref{eq:cert-CM-affine-coefficients}. Fix a cell \((i,\cA)\) and its selected block \(\cR\), and write \(r:=r_{(i,\cA)}=|\cR|\). Index \(\Sigma_{\mathcal J,\mathcal J}\) with coordinate \(i\) first, followed by the coordinates in \(\cR\). For every \(y\in\RR^\cR\), the Schur-complement formula and \eqref{eq:cert-uniform-mean-spectrum-volume} give
\begin{equation}
\label{eq:cert-uniform-conditional-floor}
    y^\top\Sigma^i_{\cR,\cR}y
    =\min_{t\in\RR}
       \begin{pmatrix}t\\y\end{pmatrix}^{\!\top}
       \Sigma_{\mathcal J,\mathcal J}
       \begin{pmatrix}t\\y\end{pmatrix}
    \ge s^2\|y\|_2^2.
\end{equation}
Thus \(\lambda\ge s\), while \eqref{eq:cert-uniform-mean-spectrum-volume} also gives \(\lambda_{\mathcal J}\ge s\) and \(\sigma_i\ge s\). In particular, \(\bar\sigma\ge s\).

Suppose first that \(H\ne\varnothing\). Equations~\eqref{eq:cert-regression-matrix} and \eqref{eq:cert-residual-covariance} imply, for every \(m\in H\),
\[
    \lambda^2\|B_{m,\cR}\|_2^2
    \le B_{m,\cR}\Sigma^i_{\cR,\cR}B_{m,\cR}^{\top}
    =\Sigma^i_{mm}-\Gamma_{mm}
    \le\bar\delta_H^2.
\]
Since \(\mu^i(\mu_i)=\mu_{-i}\), \eqref{eq:cert-affine-thresholds}, the mean bound in \eqref{eq:cert-uniform-mean-spectrum-volume}, and Cauchy--Schwarz yield
\[
\begin{aligned}
    |c_m(\mu_i,\mu_i\mathbf1_\cR)|
    &=
    \left|\mu_i-\mu_m
       -B_{m,\cR}(\mu_i\mathbf1_\cR-\mu_\cR)\right|\\
    &\le M+\|B_{m,\cR}\|_2M\sqrt r\\
    &\le M\left(1+\frac{\bar\delta_H\sqrt r}{\lambda}\right).
\end{aligned}
\]
The definition of \(D_0\) in Lemma~\ref{cor:cert-explicit-rates} therefore gives
\begin{equation}
\label{eq:cert-uniform-reference-depth}
    D_0\le M\left(1+\frac{\bar\delta_H\sqrt r}{\lambda}\right).
\end{equation}

The inequalities in \eqref{eq: signed factor condition} and the conditional covariance bounds give
\[
    0<\ell_0\le\bar\sigma,\qquad
    0\le\bar\delta_H\le\bar\sigma,\qquad
    0\le \tau_H\le\bar\sigma,\qquad
    \bar\sigma_H\le\bar\sigma.
\]
Consequently, \eqref{eq:cert-uniform-covariance-condition} implies
\begin{equation}
\label{eq:cert-uniform-covariance-ratios}
    \frac{\bar\delta_H}{\ell_0}\le K,\qquad
    \frac{\bar\delta_H}{\ell_0^2}\le\frac K{\bar\sigma},\qquad
    \frac{\bar\delta_H^2}{\ell_0^2}\le K.
\end{equation}
Substituting \eqref{eq:cert-uniform-reference-depth} and \eqref{eq:cert-uniform-covariance-ratios} into \eqref{eq:cert-CM-affine-coefficients}, and using \(\lambda\ge s\), \(r\ge r_0\), and \(\sqrt{2\log(2|H|)}\le\sqrt{2\log(2p)}\), gives
\begin{equation}
\label{eq:cert-uniform-intercept-bound}
\begin{aligned}
    b_0
    &\le\max\Bigg(
       \frac{s+M}{s^2},\\
    &\hspace{3em}
       \frac K s
       \left(1+\frac{L(1/4)+\sqrt{2\log(2p)}}{\sqrt{r_0}}\right)
       +\frac{KM}{s^2}\left(1+\frac1{\sqrt{r_0}}\right)
       \Bigg)\\
    &\le
       \frac{K(s+M)}{s^2}
       \left(1+\frac{L(1/4)+\sqrt{2\log(2p)}}{\sqrt{r_0}}\right)\\
    &\le
       \frac{3K(\bar\sigma+M)}{2s^2}
       \left(\sqrt{2\log(2p)}+2\sqrt{r_0}\right).
\end{aligned}
\end{equation}
The second inequality uses \(K\ge1\) and \(L(1/4)+\sqrt{2\log(2p)}\ge1\). For the last inequality, use \(\bar\sigma\ge s\), \(L(1/4)\le4/\sqrt{2\pi}<2\), and
\[
\begin{aligned}
    1+\frac{L(1/4)+\sqrt{2\log(2p)}}{\sqrt{r_0}}
    &\le \sqrt{2\log(2p)}+3\\
    &\le\frac32
       \left(\sqrt{2\log(2p)}+2\sqrt{r_0}\right).
\end{aligned}
\]

For $b_1$, the covariance inequality \(|\sigma_{ij}|\le\sigma_i\sigma_j\) gives
\[
    \frac{|\sigma_i^2-\sigma_{ij}|}{\sigma_i}
    \le\sigma_i+\sigma_j\le2\bar\sigma.
\]
Using \eqref{eq:cert-uniform-covariance-ratios}, \(\lambda\ge s\), \(\lambda_{\mathcal J}\ge s\), \(\sigma_i\le\bar\sigma\), and \(\bar\sigma_H\le\bar\sigma\) in \eqref{eq:cert-CM-affine-coefficients}, we obtain
\begin{equation}
\label{eq:cert-uniform-slope-bound}
\begin{aligned}
    b_1
    &\le\max\left(
       \frac{2\bar\sigma}{s^2},\
       \frac K s\left(
          \frac1{\sqrt{r_0}}
          +\frac{\bar\sigma}{s}\sqrt{1+\frac1{r_0}}
       \right)\right)\\
    &\le\frac{5K\bar\sigma}{2s^2},
\end{aligned}
\end{equation}
because \(K\ge1\), \(r_0\ge1\), \(\bar\sigma\ge s\), and \(1+\sqrt2<5/2\). If \(H=\varnothing\), the second entry in each maximum in \eqref{eq:cert-CM-affine-coefficients} vanishes, and \eqref{eq:cert-uniform-intercept-bound} and \eqref{eq:cert-uniform-slope-bound} still hold. Thus both bounds hold in every cell.

We next bound the \(r_0\)th moment of \(M_X\), defined in \eqref{eq:linear-standardized-maximum}. The Gaussian tail bound and the union bound give
\[
    \PP(M_X>t)\le2p e^{-t^2/2},\qquad t\ge0.
\]
For \(W:=\bigl(M_X-\sqrt{2\log(2p)}\bigr)_+\) and \(u\ge0\),
\[
    \PP(W>u)
    \le2p\exp\left(
       -\frac{(\sqrt{2\log(2p)}+u)^2}{2}
    \right)
    \le e^{-u^2/2}.
\]
Tonelli's theorem therefore yields
\[
\begin{aligned}
    \EE W^{r_0}
    &=r_0\int_0^\infty u^{r_0-1}\PP(W>u)\,du\\
    &\le r_0\int_0^\infty u^{r_0-1}e^{-u^2/2}\,du\\
    &=2^{r_0/2}\Gamma(r_0/2+1)
     \le(2\sqrt{r_0})^{r_0}.
\end{aligned}
\]
For \(r_0=1\), the last inequality is \(\sqrt{\pi/2}<2\). For \(r_0\ge2\), it follows from Stirling's inequality
\[
    \Gamma(r_0/2+1)
    \le\sqrt{\pi r_0}
       \left(\frac{r_0}{2e}\right)^{r_0/2}
       e^{1/(6r_0)}.
\]
Since \(M_X\le\sqrt{2\log(2p)}+W\), Minkowski's inequality gives
\begin{equation}
\label{eq:cert-uniform-maximum-moment}
    \|M_X\|_{L^{r_0}}
    \le\sqrt{2\log(2p)}+2\sqrt{r_0}.
\end{equation}

For each cell \((i,\cA)\), use the width \(h\) prescribed by Corollary~\ref{cor:cert-CM-assumption-output} and set
\[
    \omega_{(i,\cA)}:=\frac1{\max(\lambda^{-1},b_1)}>0,
\]
where \(\lambda\) and \(b_1\) are evaluated for that cell's selected block, as in \eqref{eq:cert-CM-scale}. Since there are finitely many cells,
\[
    \omega_*:=\min_{(i,\cA)}\omega_{(i,\cA)}>0.
\]
Using \(\omega_*\) in place of each \(\omega_{(i,\cA)}\) preserves \eqref{eq:additive_witness_localization}. Thus Assumption~\ref{ass:rank_adaptive_strip_tail} holds simultaneously for the selected blocks.

In each cell \((i,\cA)\), \eqref{eq:cert-CM-assumption-parameters} and \eqref{eq:cert-uniform-mean-spectrum-volume} imply
\begin{equation}
\label{eq:cert-uniform-coefficient-relaxation}
    1+\Lambda_{i,\cA,\cR}(x)
    \le1+e^2\nu_B^{-1/r_{(i,\cA)}}
    \le\frac{1+e^2}{\rho}.
\end{equation}
Moreover, the prescribed width satisfies
\[
\begin{aligned}
    h(x)^{-1}
    &=b_0+b_1\left|\frac{x-\mu_i}{\sigma_i}\right|\\
    &\le
       \frac{K}{2s^2}
       \Biggl\{
          3(\bar\sigma+M)
          \left(\sqrt{2\log(2p)}+2\sqrt{r_0}\right)+5\bar\sigma
             \left|\frac{x-\mu_i}{\sigma_i}\right|
       \Biggr\},
\end{aligned}
\]
by \eqref{eq:cert-uniform-intercept-bound} and \eqref{eq:cert-uniform-slope-bound}.

For \(a\ge0\) and \(r\ge r_0\), \(1\wedge a^r\le1\wedge a^{r_0}\). Evaluate the infimum in \eqref{eq:delta_free_exact_bound} at the selected block in the random cell \((\iota_k,\cU_k)\). Using \eqref{eq:cert-uniform-coefficient-relaxation}, the preceding width bound, and
\[
    \left|
      \frac{X_{(k)}-\mu_{\iota_k}}{\sigma_{\iota_k}}
    \right|\le M_X,
\]
we obtain
\[
\begin{aligned}
    &\PP(X_{(1)}-X_{(k)}\le\varepsilon)\\
    &\quad\le
       \EE\Biggl[
       1\wedge
       \Biggl\{
          \frac{(1+e^2)K\varepsilon}{2\rho s^2}
          \Bigl[
             3(\bar\sigma+M)
             \left(\sqrt{2\log(2p)}+2\sqrt{r_0}\right)+5\bar\sigma M_X
          \Bigr]
       \Biggr\}^{r_0}
       \Biggr].
\end{aligned}
\]
The function \(t\mapsto1\wedge t\) is concave on \([0,\infty)\). Thus Jensen's inequality gives, for every nonnegative random variable \(Z\),
\[
    \EE[1\wedge Z^{r_0}]
    \le1\wedge\EE Z^{r_0}
    =1\wedge\|Z\|_{L^{r_0}}^{r_0}.
\]
Applying this inequality to the expression inside braces above, then using Minkowski's inequality to bound its \(L^{r_0}\)-norm, yields
\begin{equation}
\label{eq:cert-uniform-weighted-moment}
\begin{aligned}
    &\PP(X_{(1)}-X_{(k)}\le\varepsilon)\\
    &\quad\le
       1\wedge
       \Biggl[
          \frac{(1+e^2)K\varepsilon}{2\rho s^2}
          \Bigl\{
             3(\bar\sigma+M)
             \left(\sqrt{2\log(2p)}+2\sqrt{r_0}\right)+5\bar\sigma\|M_X\|_{L^{r_0}}
          \Bigr\}
       \Biggr]^{r_0}.
\end{aligned}
\end{equation}
Finally, \eqref{eq:cert-uniform-maximum-moment} gives
\[
\begin{aligned}
    &3(\bar\sigma+M)
       \left(\sqrt{2\log(2p)}+2\sqrt{r_0}\right)
       +5\bar\sigma\|M_X\|_{L^{r_0}}\\
    &\quad\le
       (8\bar\sigma+3M)
       \left(\sqrt{2\log(2p)}+2\sqrt{r_0}\right)\\
    &\quad\le
       8(\bar\sigma+M)
       \left(\sqrt{2\log(2p)}+2\sqrt{r_0}\right).
\end{aligned}
\]
Substituting this bound into \eqref{eq:cert-uniform-weighted-moment} proves \eqref{eq:cert-uniform-explicit-rate}.
\subsection{Proof of Corollary~\ref{cor:iid_gaussian_top_gap}}
\label{sec:proof-iid-CM}
We first introduce the following lemma bounding the moment of the $k$th largest Gaussian order statistic.
\begin{lemma}[Moment of a selected Gaussian order statistic]
\label{lem:selected_order_moment}
Let \(Z_1,\ldots,Z_p\) have standard normal marginals, with arbitrary dependence, fix \(1\le k\le p\), let \(Z_{(k)}\) be their \(k\)th largest order statistic, and put \(m_k:=\min(k,p-k+1)\).  For every \(s\ge1\), a universal constant \(C\) satisfies
\begin{equation}
\label{eq:selected_order_moment_dependent}
    \|1+|Z_{(k)}|\|_{L^s}
    \le
    1+\sqrt{2\log(2p/m_k)}+C\sqrt s.
\end{equation}
If the coordinates are independent, then
\begin{equation}
\label{eq:selected_order_moment_independent}
    \|1+|Z_{(k)}|\|_{L^s}
    \le
    1+\sqrt{2\log(ep/m_k)}
      +C\sqrt{s/m_k}.
\end{equation}
\end{lemma}
\begin{proof}
    See Appendix~\ref{sec: proof lem:selected_order_moment}.
\end{proof}
Independence and continuity imply \(\PP(X_i=X_j)=0\) for \(i\ne j\), so the no-tie hypothesis of Theorem~\ref{thm:anti_con_rank_adaptive} holds.  Fix a cell \((i,\cA)\), where \(|\cA|=k-1\), and take \(\cR=\cA\).  Then \(\cA\setminus\cR=\varnothing\), and, conditionally on \(X_i=x\), the coordinates of \(X_{-i}\) remain independent, with \(X_j\sim N(0,\sigma_j^2)\) for every \(j\ne i\).  In particular,
\[
    \mu^i_{\cR}(x)=0,
    \qquad
    \Sigma^i_{\cR,\cR}=\operatorname{diag}(\sigma_j^2:j\in\cR),
    \qquad
    B^i_{(\cA\cup\{i\})^c,\cR}=0.
\]
Consequently, in the notation of Lemma~\ref{lem:active_localization},
\[
    \lambda=\min_{j\in\cR}\sigma_j,
    \qquad
    t_x=|x|\Bigl(\frac1{k-1}\sum_{j\in\cR}\sigma_j^{-2}\Bigr)^{1/2}.
\]
Taking \(\chi=0\) in that lemma gives
\[
    h(x)=\frac{\lambda}{1+t_x}
\]
and
\[
    \sup_{z\in C_{h(x)}^{\cR}(x)}f_{i,\cR}(z\mid x)
    \le e^{k-1}
    \inf_{z\in C_{h(x)}^{\cR}(x)}f_{i,\cR}(z\mid x).
\]
Moreover, \(\lambda\ge\underline\sigma\), \(t_x\le|x|/\underline\sigma\), and \(\underline\sigma\le\sigma_i\le\bar\sigma\), so that
\begin{equation}
\label{eq:iid-width-floor}
    \frac1{h(x)}
    =\frac{1+t_x}{\lambda}
    \le\frac1{\underline\sigma}
       \left(1+\frac{|x|}{\underline\sigma}\right)
    \le\frac{\bar\sigma}{\underline\sigma^2}
       \left(1+\frac{|x|}{\sigma_i}\right).
\end{equation}
Thus the bound on \(1/h(x)\) in Assumption~\ref{ass:rank_adaptive_strip_tail}\textnormal{(i)} holds with \(\omega=\underline\sigma^2/\bar\sigma\).

It remains to verify conditions~\textnormal{(ii)} and~\textnormal{(iii)}.  Since \(B^i_{(\cA\cup\{i\})^c,\cR}=0\) and \(\cA\setminus\cR=\varnothing\), the kernel in \eqref{eq:one_anchor_nuisance_kernel} is independent of \(z\) and is given by
\[
\begin{aligned}
    \mathfrak p_x(z)
       &=\PP(X_{(\cA\cup\{i\})^c}
              \le x\mathbf 1_{(\cA\cup\{i\})^c})\\
       &=\prod_{j\in(\cA\cup\{i\})^c}\Phi(x/\sigma_j),
       \qquad z\in\RR^{\cR},
\end{aligned}
\]
with the convention that the product is one when \(k=p\).  This kernel value is strictly positive for every finite \(x\).  Hence \(N_x=\RR^{\cR}\).  For every \(0<u<h(x)\), take \(D=C_{h(x)}^{\cR}(x)\).  Then
\[
    \operatorname*{ess\,sup}_{C_u^{\cR}(x)}\mathfrak p_x
    =\operatorname*{ess\,inf}_{D}\mathfrak p_x,
    \qquad
    \Leb_{k-1}(D)=h(x)^{k-1}\ge\{h(x)-u\}^{k-1}.
\]
Thus conditions~\textnormal{(ii)} and~\textnormal{(iii)} of Assumption~\ref{ass:rank_adaptive_strip_tail} hold with \(Q=0\) and \(\nu=1\).

The choice \(D=C_{h(x)}^{\cR}(x)\) yields a sharper cellwise comparison than \eqref{eq:direct-cellwise-power-bound}.  We give the calculation explicitly. Let \(S^u_{i,\cA}\) and \(T_{i,\cA}\) be the strip and tail kernels in Lemma~\ref{lem:one_anchor_decomposition}.  If \(0<u<h(x)\), conditional independence and \(\cR=\cA\) give
\begin{align*}
    S^u_{i,\cA}(x)
    &=\int_{C_u^{\cR}(x)}\mathfrak p_x(z)f_{i,\cR}(z\mid x)\,dz\\
    &\le u^{k-1}\prod_{j\in(\cA\cup\{i\})^c}\Phi(x/\sigma_j)
       \sup_{z\in C_{h(x)}^{\cR}(x)}f_{i,\cR}(z\mid x),
\end{align*}
whereas, because \(C_{h(x)}^{\cR}(x)\subset(x,\infty)^{\cR}\),
\begin{align*}
    T_{i,\cA}(x)
    &=\int_{(x,\infty)^{\cR}}
        \mathfrak p_x(z)f_{i,\cR}(z\mid x)\,dz\\
    &\ge h(x)^{k-1}\prod_{j\in(\cA\cup\{i\})^c}\Phi(x/\sigma_j)
       \inf_{z\in C_{h(x)}^{\cR}(x)}f_{i,\cR}(z\mid x).
\end{align*}
The factors on the last line are strictly positive.  Dividing the two displays and applying the density bound \eqref{eq:active_density_localization} yields
\[
    S^u_{i,\cA}(x)
    \le
    \left\{\frac{eu}{h(x)}\right\}^{k-1}
    T_{i,\cA}(x),
    \qquad 0<u<h(x).
\]
Since the strip event is contained in the tail event, one always has \(S^u_{i,\cA}(x)\le T_{i,\cA}(x)\).  If \(u\ge h(x)\), then \(eu/h(x)\ge e>1\).  Therefore, for every \(u>0\),
\[
    S^u_{i,\cA}(x)
    \le
    \left[1\wedge
       \left\{\frac{eu}{h(x)}\right\}^{k-1}
    \right]T_{i,\cA}(x)
    \le
    \left[1\wedge
       \left\{\frac{eu}{\underline\sigma}
          \left(1+\frac{|x|}{\underline\sigma}\right)
       \right\}^{k-1}
    \right]T_{i,\cA}(x),
\]
where the second inequality uses the first inequality in \eqref{eq:iid-width-floor}.  The last factor in square brackets is Borel in \(x\) and is the same for every cell.  Summing this inequality over the finitely many cells and applying Lemma~\ref{lem:one_anchor_decomposition}(ii)--(iii) gives
\[
    \PP(X_{(1)}-X_{(k)}\le\varepsilon)
    \le
    \EE\left[
       1\wedge
       \left\{
          \frac{e\varepsilon}{\underline\sigma}
          \left(1+\frac{|X_{(k)}|}{\underline\sigma}\right)
       \right\}^{k-1}
    \right],
\]
which is \eqref{eq:iid_exact_clipped_bound}.  Next, for every nonnegative random variable \(V\), \(\EE(1\wedge V)\le 1\wedge\EE V\). Applying this inequality to \eqref{eq:iid_exact_clipped_bound} proves \eqref{eq:iid_moment_bound}.

Finally, \(Z_j:=X_j/\sigma_j\) are independent standard normal variables; let \(Z_{(k)}\) denote their \(k\)th largest order statistic.  Fix \(t\ge0\).  Since \(0<\sigma_j\le\bar\sigma\), the inequality \(X_j>t\) implies \(Z_j>t/\bar\sigma\), and \(X_j<-t\) implies \(Z_j<-t/\bar\sigma\).  The \(k\)th largest of \(p\) real numbers exceeds a level if and only if at least \(k\) of them exceed it, and it lies below a level if and only if at least \(p-k+1\) of them lie below it.  Therefore
\begin{align*}
    \{X_{(k)}>t\}
    &=\bigl\{\#\{j:X_j>t\}\ge k\bigr\}\\
    &\subseteq\bigl\{\#\{j:Z_j>t/\bar\sigma\}\ge k\bigr\}
     =\{Z_{(k)}>t/\bar\sigma\},\\
    \{X_{(k)}<-t\}
    &=\bigl\{\#\{j:X_j<-t\}\ge p-k+1\bigr\}\\
    &\subseteq\bigl\{\#\{j:Z_j<-t/\bar\sigma\}\ge p-k+1\bigr\}
     =\{Z_{(k)}<-t/\bar\sigma\}.
\end{align*}
Hence \(\{|X_{(k)}|>t\}\subseteq\{\bar\sigma|Z_{(k)}|>t\}\) for every \(t\ge0\), that is,
\begin{equation}
\label{eq:iid-order-domination}
    |X_{(k)}|\le\bar\sigma\,|Z_{(k)}|.
\end{equation}
Since \(\underline\sigma\le\bar\sigma\), it follows that
\[
    1+\frac{|X_{(k)}|}{\underline\sigma}
    \le1+\frac{\bar\sigma}{\underline\sigma}\,|Z_{(k)}|
    \le\frac{\bar\sigma}{\underline\sigma}\bigl(1+|Z_{(k)}|\bigr).
\]
Applying \eqref{eq:selected_order_moment_independent} with \(s=k-1\), where \(m_k=k\wedge(p-k+1)\), gives
\[
    \left\|1+\frac{|X_{(k)}|}{\underline\sigma}\right\|_{L^{k-1}}
    \le
    \frac{\bar\sigma}{\underline\sigma}
    \left\{
       1+\sqrt{2\log(ep/m_k)}
       +C\sqrt{\frac{k-1}{m_k}}
    \right\}.
\]
Substitution in \eqref{eq:iid_moment_bound} proves \eqref{eq:iid_explicit_order_moment_bound}.  For fixed \(k\), its right-hand side is
\[
    O\bigl(
       [\bar\sigma\varepsilon\sqrt{\log p}/\underline\sigma^2]^{k-1}
    \bigr).
\]
\section{Proofs for the applications}
\label{app:application-proofs}
\subsection{Proof of Corollary~\ref{cor:near_optimal_cardinality}}
\label{sec:proof-near-optimal-cardinality}
For every \(\eta>0\), \eqref{eq:near_optimal_gap_identity} and \eqref{eq:delta_free_relaxed_bound} give
\[
    \PP(|\mathcal N_\eta|\ge k)
    =\PP(X_{(1)}-X_{(k)}\le\eta)
    \le\mathfrak B_k(\eta).
\]
If \(q_\delta(\eta)<p\), its definition and the first assertion give
\[
    \PP(|\mathcal N_\eta|>q_\delta(\eta))
    \le\mathfrak B_{q_\delta(\eta)+1}(\eta)\le\delta.
\]
Taking complements proves the claim; if \(q_\delta(\eta)=p\), the event \(\{|\mathcal N_\eta|\le p\}\) has probability one.

\subsection{Proof of Theorem~\ref{thm:negative-correlation}}
\label{sec:proof-negative-correlation}
The following lemma states that the inverse of a Stieltjes matrix is entrywise nonnegative; see \citet[Chapter~6]{berman1994nonnegative}.  Its proof is provided in Appendix~\ref{sec:proof-stieltjes-inverse} for completeness.
\begin{lemma}[Inverse of a Stieltjes matrix]
\label{lem:stieltjes-inverse}
Let \(A\in\RR^{r\times r}\) be symmetric and positive definite, with \(A_{\ell j}\le0\) for all \(\ell\ne j\).  Then every entry of \(A^{-1}\) is nonnegative.
\end{lemma}

\emph{Part~(a).}  For \(i\ne j\), the sign condition gives
\[
    \Var(X_i-X_j)=\sigma_i^2+\sigma_j^2-2\sigma_{ij}
    \ge\sigma_i^2+\sigma_j^2>0,
\]
which is \eqref{eq:no_pairwise_ties}.  Fix a cell \((i,\cA)\), take \(\cR:=\cA\), and write \(\mathcal J:=\cR\cup\{i\}\), so that \(|\mathcal J|=k\).

We first record the signs of the conditional covariances.  Recall that \(\Sigma^i_{j\ell}=\sigma_{j\ell}-\sigma_{ji}\sigma_{i\ell}/\sigma_i^2\). If \(j,\ell\in\{i\}^c\) are distinct, then \(i,j,\ell\) are pairwise distinct, so \(\sigma_{j\ell}\le0\), \(\sigma_{ji}\le0\), and \(\sigma_{i\ell}\le0\).  Hence \(\sigma_{ji}\sigma_{i\ell}\ge0\) and
\begin{equation}
\label{eq:negcorr-conditional-signs}
    \Sigma^i_{j\ell}\le0
    \qquad\text{for all distinct }j,\ell\in\{i\}^c.
\end{equation}

Next, index \(\Sigma_{\mathcal J,\mathcal J}\) with the coordinate \(i\) first, followed by the coordinates in \(\cR\).  For every \(y\in\RR^{\cR}\), minimizing the quadratic polynomial in \(t\) gives, as in \eqref{eq:cert-uniform-conditional-floor},
\[
\begin{aligned}
    \min_{t\in\RR}
       \begin{pmatrix}t\\y\end{pmatrix}^{\!\top}
       \Sigma_{\mathcal J,\mathcal J}
       \begin{pmatrix}t\\y\end{pmatrix}
    &=\min_{t\in\RR}
       \bigl(\sigma_i^2t^2+2t\,\Sigma_{i,\cR}y
          +y^\top\Sigma_{\cR,\cR}y\bigr)\\
    &=y^\top\Sigma_{\cR,\cR}y
       -\frac{(\Sigma_{i,\cR}y)^2}{\sigma_i^2}
     =y^\top\Sigma^i_{\cR,\cR}y.
\end{aligned}
\]
By the spectral condition in \eqref{eq:negcorr-hypotheses}, the quadratic form on the left is at least \(s^2(t^2+\|y\|_2^2)\ge s^2\|y\|_2^2\) for every \(t\). Therefore \(y^\top\Sigma^i_{\cR,\cR}y\ge s^2\|y\|_2^2\), which proves \(\Sigma^i_{\cR,\cR}\succ0\) and \(\lambda:=\lambda_{\min}^{1/2}(\Sigma^i_{\cR,\cR})\ge s\).  For any \(\ell\in\cR\),
\[
    \lambda^2\le\Sigma^i_{\ell\ell}
    =\sigma_\ell^2-\frac{\sigma_{\ell i}^2}{\sigma_i^2}
    \le\sigma_\ell^2\le\bar\sigma^2.
\]

Finally, by \eqref{eq:negcorr-conditional-signs} and the previous step, the matrix \(\Sigma^i_{\cR,\cR}\) is symmetric and positive definite with nonpositive off-diagonal entries. Lemma~\ref{lem:stieltjes-inverse} shows that \((\Sigma^i_{\cR,\cR})^{-1}\) is entrywise nonnegative.  If \(j\in(\cA\cup\{i\})^c\) and \(\ell\in\cR\), then \(j\ne\ell\) and both indices lie in \(\{i\}^c\), so \(\Sigma^i_{j\ell}\le0\) by \eqref{eq:negcorr-conditional-signs}.  Row \(j\) of \(B=\Sigma^i_{(\cR\cup\{i\})^c,\cR}(\Sigma^i_{\cR,\cR})^{-1}\) is thus the product of a nonpositive row vector and an entrywise nonnegative matrix, and is nonpositive.  Since \(\cR=\cA\), this is the assertion \(B^i_{(\cA\cup\{i\})^c,\cA}\le0\) of part~(a), and the second condition in \eqref{eq:cert-regression-signs} is void.  Hence \eqref{eq:cert-regression-signs} holds, and part~(a) is proved.

\emph{Part~(b).}  By part~(a), Proposition~\ref{prop:signed_regression_certificate} applies to \((i,\cA,\cR)\).  For every Borel \(h:\RR\to(0,\infty)\), every \(x\in\RR\), and every \(0<u<h(x)\) with \(\Leb_{|\cR|}(C_u^{\cR}(x)\cap N_x)>0\), the set \(D_{x,u}\) in \eqref{eq:cert-sign-witness} is contained in \(C_{h(x)}^{\cR}(x)\cap N_x\) and satisfies \eqref{eq:cert-sign-oscillation} and \eqref{eq:cert-sign-volume}. Since Assumption~\ref{ass:rank_adaptive_strip_tail} requires a comparison set only for \(u\le h(x)/2\), this verifies conditions~\textnormal{(ii)} and~\textnormal{(iii)} with \(Q\equiv0\) and \(\nu=1\).

For condition~\textnormal{(i)}, put \(\chi:=\chi_{i,\cA}\) and \(m_0:=\max_{j\in\cR}|\mu_i-\mu_j|\), so that \(\chi=m_0/s\) by \eqref{eq:negcorr-parameters}.  Then
\[
    \frac{m_0}{1+\chi}=\frac{m_0s}{s+m_0}\le s\le\lambda,
\]
and part~(a) gives \(\lambda\le\bar\sigma\).  Consequently,
\[
    \max\Bigl(
       \sigma_i+\max_{j\in\cR}\sigma_j,\
       \lambda+\frac{\max_{j\in\cR}|\mu_i-\mu_j|}{1+\chi}
    \Bigr)
    \le\max(2\bar\sigma,2\lambda)
    =2\bar\sigma,
\]
and hence
\[
    \frac{\lambda^2}
         {\max(\sigma_i+\max_{j\in\cR}\sigma_j,\
            \lambda+\max_{j\in\cR}|\mu_i-\mu_j|/(1+\chi))}
    \ge\frac{\lambda^2}{2\bar\sigma}
    \ge\frac{s^2}{2\bar\sigma}.
\]
Every \(\omega\in(0,s^2/(2\bar\sigma)]\) therefore satisfies \eqref{eq:mean-diameter-composite-scale}, and Corollary~\ref{cor:mean-diameter-localization} gives condition~\textnormal{(i)} for the continuous positive width \(h(x)=\lambda/(1+t_x)\) with this \(\chi\). These verifications hold in every cell, with the common constant \(\omega=s^2/(2\bar\sigma)\) and with \(\chi=\chi_{i,\cA}\) from \eqref{eq:negcorr-parameters}.  Hence Assumption~\ref{ass:rank_adaptive_strip_tail} holds at rank \(k\) with the families \(\mathfrak R_{i,\cA}=\{\cA\}\).  Since \(Q\equiv0\) and \(\nu=1\), \eqref{eq:effective-certificate-cost} gives \(\Lambda_{i,\cA,\cA}\equiv e\).

\emph{Part~(c).}  The equality is \eqref{eq:near_optimal_gap_identity}.  By parts~(a) and~(b), Theorem~\ref{thm:anti_con_rank_adaptive} applies.  Every family consists of the single block \(\cA\), which has \(k-1\) elements, and \(1+\Lambda_{i,\cA,\cA}=1+e\).  Inequality \eqref{eq:delta_free_relaxed_bound} is therefore \eqref{eq:negcorr-cellwise-bound}.

It remains to prove \eqref{eq:negcorr-explicit-bound}.  The definitions in \eqref{eq:negcorr-parameters} give \(\chi_{i,\cA}\le M/s\) in every cell. Since \(X_{(k)}=X_{\iota_k}\), the definition of \(M_X\) in \eqref{eq:linear-standardized-maximum} gives
\[
    \left|\frac{X_{(k)}-\mu_{\iota_k}}{\sigma_{\iota_k}}\right|
    \le M_X.
\]
Hence the expression in braces in \eqref{eq:negcorr-cellwise-bound} is at most
\[
    Z:=\frac{(1+e)\varepsilon}{\omega}
       \Bigl(1+\frac Ms+M_X\Bigr).
\]
The function \(t\mapsto1\wedge t\) is concave on \([0,\infty)\), so Jensen's inequality and Minkowski's inequality give
\[
    \EE\bigl[1\wedge Z^{k-1}\bigr]
    \le1\wedge\|Z\|_{L^{k-1}}^{k-1},
    \qquad
    \|Z\|_{L^{k-1}}
    \le\frac{(1+e)\varepsilon}{\omega}
       \Bigl(1+\frac Ms+\|M_X\|_{L^{k-1}}\Bigr).
\]
Applying \eqref{eq:cert-uniform-maximum-moment} with \(r_0=k-1\) gives
\[
    \|M_X\|_{L^{k-1}}\le\sqrt{2\log(2p)}+2\sqrt{k-1}.
\]
Substituting this bound and \(\omega=s^2/(2\bar\sigma)\) proves \eqref{eq:negcorr-explicit-bound}.

\subsection{Proof of Corollary~\ref{cor:product-multinomial}}
\label{sec:proof-product-multinomial}
We first introduce the following classical limit for independent standard normal variables used in Part~\textnormal{(ii)}.
\begin{lemma}[Near-maximal count of independent normal variables]
\label{lem:iid-near-maximal-count}
Let \(Z_1,\ldots,Z_p\) be independent standard normal variables, with decreasing order statistics \(Z_{(1)}\ge\cdots\ge Z_{(p)}\).  For each fixed \(k\ge1\), as \(p\to\infty\),
\begin{equation}
\label{eq:iid-kth-location}
    \frac{Z_{(k)}}{\sqrt{2\log p}}\longrightarrow1
       \quad\text{in probability}.
\end{equation}
For each fixed \(k\ge2\) and \(t>0\), with \(\delta_p:=t/\sqrt{2\log p}\),
\begin{equation}
\label{eq:iid-count-limit}
    \PP\bigl(\#\{j:Z_j\ge Z_{(1)}-\delta_p\}\ge k\bigr)
    \longrightarrow(1-e^{-t})^{k-1}.
\end{equation}
\end{lemma}
\begin{proof}
    See Appendix~\ref{sec:proof-iid-near-maximal-count}.
\end{proof}
We first verify the rank of \(\Sigma\).  For \(b\in[m]\) and \(y\in\RR^{V_b}\), put \(\bar y:=\sum_{j\in V_b}\pi_jy_j\).  Since \(\sum_{j\in V_b}\pi_j=1\),
\[
    y^\top\bigl\{\operatorname{diag}(\pi_{V_b})
       -\pi_{V_b}\pi_{V_b}^\top\bigr\}y
    =\sum_{j\in V_b}\pi_jy_j^2-\bar y^2
    =\sum_{j\in V_b}\pi_j(y_j-\bar y)^2,
\]
which vanishes if and only if \(y\) is constant on \(V_b\).  Hence block \(b\) of \(\Sigma\) has rank \(p_b-1\), and its kernel is spanned by \(\mathbf 1_{V_b}\).  Therefore \(\Sigma\) has rank \(p-m\), and \(\Var(\sum_{j\in V_b}X_j)=0\) for every \(b\in[m]\).

\emph{Part~(i).}  Let \(2\le k\le p_*-1\), let \(\mathcal J\subseteq[p]\) with \(|\mathcal J|=k\), and write \(\mathcal J_b:=\mathcal J\cap V_b\).  The matrix \(\Sigma_{\mathcal J,\mathcal J}\) is block diagonal, with the blocks \(n_b^{-1}\{\operatorname{diag}(\pi_{\mathcal J_b}) -\pi_{\mathcal J_b}\pi_{\mathcal J_b}^\top\}\) over those \(b\) with \(\mathcal J_b\ne\varnothing\).  For such \(b\) and \(y\in\RR^{\mathcal J_b}\), the Cauchy--Schwarz inequality gives \((\sum_{j\in\mathcal J_b}\pi_jy_j)^2 \le(\sum_{j\in\mathcal J_b}\pi_j)(\sum_{j\in\mathcal J_b}\pi_jy_j^2)\). Since \(\sum_{j\in V_b}\pi_j=1\),
\[
\begin{aligned}
    \sum_{j\in\mathcal J_b}\pi_jy_j^2
    -\Bigl(\sum_{j\in\mathcal J_b}\pi_jy_j\Bigr)^2
    &\ge\Bigl(1-\sum_{j\in\mathcal J_b}\pi_j\Bigr)
        \sum_{j\in\mathcal J_b}\pi_jy_j^2\\
    &\ge\pi_{b,*}\Bigl(\sum_{j\in V_b\setminus\mathcal J}\pi_j\Bigr)
        \|y\|_2^2,
\end{aligned}
\]
where the left-hand side is \(y^\top\{\operatorname{diag}(\pi_{\mathcal J_b}) -\pi_{\mathcal J_b}\pi_{\mathcal J_b}^\top\}y =n_b\,y^\top\Sigma_{\mathcal J_b,\mathcal J_b}\,y\).  Moreover, \(|V_b\setminus\mathcal J|\ge p_b-k\ge1\), so \(\sum_{j\in V_b\setminus\mathcal J}\pi_j\ge(p_b-k)\pi_{b,*}\).  The smallest eigenvalue of a block-diagonal matrix is the smallest of the smallest eigenvalues of its blocks.  Hence
\[
    \lambda_{\min}(\Sigma_{\mathcal J,\mathcal J})
    \ge\min_{b\in[m]}\frac{(p_b-k)\pi_{b,*}^2}{n_b},
\]
which is the spectral condition in \eqref{eq:negcorr-hypotheses} with the constant \eqref{eq:multinomial-scale}.  The sign condition holds because \(\sigma_{j\ell}\in\{-n_b^{-1}\pi_j\pi_\ell,0\}\) for \(j\in V_b\) and \(\ell\ne j\).  Moreover, \(\sigma_j^2=n_b^{-1}\pi_j(1-\pi_j)>0\) for \(j\in V_b\), because \(p_b\ge2\) and the weights are positive, so that \(\pi_j<1\).  Theorem~\ref{thm:negative-correlation} therefore applies with this \(s\) and with \(\bar\sigma^2=\max_{b\in[m]}\max_{j\in V_b}n_b^{-1}\pi_j(1-\pi_j)\), and gives \eqref{eq:negcorr-cellwise-bound} and \eqref{eq:negcorr-explicit-bound}.

\emph{Part~(ii).}  Here \(V_1=[p]\) and \(\Sigma=(n_1p)^{-1}(I_p-p^{-1}\mathbf 1\mathbf 1^\top)\).  Let \(Z\sim N_p(0,I_p)\) and \(\overline Z:=p^{-1}\sum_{j=1}^pZ_j\).  The vector \(Z-\overline Z\mathbf 1\) has covariance \(I_p-p^{-1}\mathbf 1\mathbf 1^\top\), so
\[
    X\overset{d}=(n_1p)^{-1/2}\,(Z-\overline Z\mathbf 1).
\]
Subtracting the common term \(\overline Z\) does not change coordinate differences, and the factor \((n_1p)^{-1/2}\) rescales the window.  Hence \(|\cN_{\varepsilon_p}|\) has the same law as \(\#\{j:Z_j\ge Z_{(1)}-\varepsilon_p\sqrt{n_1p}\}\), and \(\varepsilon_p\sqrt{n_1p}=t/\sqrt{2\log p}\).  Thus \eqref{eq:iid-count-limit} gives \eqref{eq:multinomial-sharpness}.

It remains to evaluate the right-hand side of \eqref{eq:negcorr-explicit-bound} at \(\varepsilon=\varepsilon_p\). Here \(M=0\), \(\bar\sigma^2=(p-1)/(n_1p^2)\), and \eqref{eq:multinomial-scale} is \(s^2=(p-k)/(n_1p^2)\) for \(p\ge k+1\).  Then
\[
    \frac{2(1+e)\bar\sigma\varepsilon_p}{s^2}
    =2(1+e)t\,\frac{\sqrt{p(p-1)}}{p-k}\,
     \frac1{\sqrt{2\log p}}.
\]
 For fixed \(k\), as \(p\to\infty\),
 \[
    \frac{\sqrt{p(p-1)}}{p-k}\longrightarrow1,
    \qquad
    \frac{1+\sqrt{2\log(2p)}+2\sqrt{k-1}}{\sqrt{2\log p}}\longrightarrow1.
\]
The expression in square brackets in \eqref{eq:negcorr-explicit-bound} therefore converges to \(2(1+e)t\), and the bound converges to \(1\wedge\{2(1+e)t\}^{k-1}\).

\subsection{Proof of Theorem~\ref{thm:common-level}}
\label{sec:proof-common-level}
The proof applies Corollary~\ref{cor:cert-uniform-rate} to the vector \(\widetilde X\).  The following lemma computes the conditional covariances of a Gaussian vector after the same independent Gaussian random variable is added to every coordinate.
\begin{lemma}
\label{lem:common-level-schur}
Let \(\Sigma\in\RR^{p\times p}\) be symmetric and positive semidefinite, let \(c>0\), and put \(\widetilde\Sigma:=\Sigma+c^2\mathbf 1_{[p]}\mathbf 1_{[p]}^\top\). Let \(\mathcal J\subsetneq[p]\) be nonempty with \(\Sigma_{\mathcal J,\mathcal J}\succ0\), and define
\[
    w:=\Sigma_{\mathcal J,\mathcal J}^{-1}\mathbf 1_{\mathcal J}
       \in\RR^{\mathcal J},
    \qquad
    g:=\Sigma_{\mathcal J^c,\mathcal J}w\in\RR^{\mathcal J^c}.
\]
Then \(\widetilde\Sigma_{\mathcal J,\mathcal J}\succ0\), \(\mathbf 1_{\mathcal J}^\top w>0\), and
\begin{equation}
\label{eq:common-level-schur}
\begin{aligned}
    &\widetilde\Sigma_{\mathcal J^c,\mathcal J^c}
     -\widetilde\Sigma_{\mathcal J^c,\mathcal J}
      \widetilde\Sigma_{\mathcal J,\mathcal J}^{-1}
      \widetilde\Sigma_{\mathcal J,\mathcal J^c}\\
    &\quad=
    \Sigma_{\mathcal J^c,\mathcal J^c}
     -\Sigma_{\mathcal J^c,\mathcal J}\Sigma_{\mathcal J,\mathcal J}^{-1}
      \Sigma_{\mathcal J,\mathcal J^c}
    +\frac{c^2}{1+c^2\,\mathbf 1_{\mathcal J}^\top w}\,
     (\mathbf 1_{\mathcal J^c}-g)(\mathbf 1_{\mathcal J^c}-g)^\top.
\end{aligned}
\end{equation}
\end{lemma}
\begin{proof}
    See Appendix~\ref{sec:proof-common-level-schur}.
\end{proof}
  Since \(2\le k\le p\), every index belongs to a set \(\mathcal J\) with \(|\mathcal J|=k\), and every pair of distinct indices is contained in such a set.  The first condition in \eqref{eq:common-level-hypotheses} therefore gives \(\sigma_j^2=e_j^\top\Sigma e_j\ge s^2\) for every \(j\), so that \(0<s\le\bar\sigma\), and
\begin{equation}
\label{eq:common-level-no-ties}
    \Var(X_i-X_j)=(e_i-e_j)^\top\Sigma(e_i-e_j)\ge2s^2>0,
    \qquad i\ne j.
\end{equation}

 Since \(G\) is independent of \(X\), the vector \(\widetilde X=X+(\bar\sigma s/\sqrt k)^{1/2}G\mathbf 1_{[p]}\) is Gaussian with mean \(\mu\) and covariance
\[
    \widetilde\Sigma
    :=\Sigma+\frac{\bar\sigma s}{\sqrt k}\,
       \mathbf 1_{[p]}\mathbf 1_{[p]}^\top.
\]
Write \(\widetilde\sigma_j^2:=\widetilde\Sigma_{jj} =\sigma_j^2+\bar\sigma s/\sqrt k\) and \(\widetilde\sigma:=\max_{j\in[p]}\widetilde\sigma_j\).  Since \(k\ge2\) and \(s\le\bar\sigma\),
\begin{equation}
\label{eq:common-level-variance}
    0<\widetilde\sigma_j^2\le\widetilde\sigma^2
    =\bar\sigma^2+\frac{\bar\sigma s}{\sqrt k}
    \le2\bar\sigma^2.
\end{equation}
Adding the same number to every coordinate of a vector adds that number to each of its order statistics.  Hence \(\widetilde X_{(j)}=X_{(j)}+(\bar\sigma s/\sqrt k)^{1/2}G\) for every \(j\in[p]\), and
\begin{equation}
\label{eq:common-level-invariance}
    \widetilde X_{(1)}-\widetilde X_{(k)}=X_{(1)}-X_{(k)}.
\end{equation}
Moreover, \(\Var(\widetilde X_i-\widetilde X_j)=\Var(X_i-X_j)\), so \eqref{eq:common-level-no-ties} shows that \(\widetilde X\) satisfies \eqref{eq:no_pairwise_ties}.  The mean vector of \(\widetilde X\) is \(\mu\), so the mean bound in \eqref{eq:cert-uniform-mean-spectrum-volume} holds for \(\widetilde X\) with the constant \(M\).

In the remainder of the proof, all quantities of Section~\ref{subsec:lower-tail-certificates} are computed for the vector \(\widetilde X\) in place of \(X\); its covariance matrices are marked with a tilde, as in \(\widetilde\Sigma^i\) and \(\widetilde\Gamma\). Fix a cell \((i,\cA)\), take \(\cR:=\cA\), and put \(\mathcal J:=\cA\cup\{i\}\), so that \(|\mathcal J|=k\).  Since \(\widetilde\Sigma_{\mathcal J,\mathcal J} =\Sigma_{\mathcal J,\mathcal J} +(\bar\sigma s/\sqrt k)\mathbf 1_{\mathcal J}\mathbf 1_{\mathcal J}^\top \succeq\Sigma_{\mathcal J,\mathcal J}\), the first condition in \eqref{eq:common-level-hypotheses} gives
\begin{equation}
\label{eq:common-level-floor}
    \lambda_{\min}(\widetilde\Sigma_{\mathcal J,\mathcal J})\ge s^2.
\end{equation}
The matrix \(\widetilde\Sigma^i_{\cA,\cA}\) is the Schur complement of \(\widetilde\sigma_i^2\) in \(\widetilde\Sigma_{\mathcal J,\mathcal J}\), so it is positive definite.  Thus, for \(\cR=\cA\), we have \(\widetilde\sigma_i>0\) and \(\widetilde\Sigma^i_{\cR,\cR}\succ0\).

If \(\mathcal J^c=\varnothing\), then \(H_0=H=\varnothing\), and Remark~\ref{rmk: H empty nu} gives \(\nu_B=1\); there is nothing else to verify in Corollary~\ref{cor:cert-CM-assumption-output}.  Suppose \(\mathcal J^c\ne\varnothing\).  The matrix \(\widetilde\Gamma\) in \eqref{eq:cert-residual-covariance} is the conditional covariance of \(\widetilde X_{\mathcal J^c}\) given \((\widetilde X_i,\widetilde X_\cA)=\widetilde X_{\mathcal J}\), that is, the left-hand side of \eqref{eq:common-level-schur}.  Let \(w\) and \(g\) be as in Lemma~\ref{lem:common-level-schur}, and put
\begin{align*}
    \Gamma^{\circ}
    &:=\Sigma_{\mathcal J^c,\mathcal J^c}
      -\Sigma_{\mathcal J^c,\mathcal J}\Sigma_{\mathcal J,\mathcal J}^{-1}
       \Sigma_{\mathcal J,\mathcal J^c}\succeq0,\\
    \ell
    &:=\Bigl(
        \frac{\bar\sigma s/\sqrt k}
             {1+(\bar\sigma s/\sqrt k)\,\mathbf 1_{\mathcal J}^\top w}
       \Bigr)^{1/2}
       (\mathbf 1_{\mathcal J^c}-g)\in\RR^{\mathcal J^c}.
\end{align*}
Lemma~\ref{lem:common-level-schur}, applied with \(c^2=\bar\sigma s/\sqrt k\), gives
\begin{equation}
\label{eq:common-level-factor}
    \widetilde\Gamma=\Gamma^{\circ}+\ell\ell^\top
    \succeq\ell\ell^\top.
\end{equation}
For \(m\in \mathcal J^c\), the coordinate \(g_m\) equals \(\Sigma_{m,\mathcal J}\Sigma_{\mathcal J,\mathcal J}^{-1} \mathbf 1_{\mathcal J}\), so the second condition in \eqref{eq:common-level-hypotheses} gives \(1-g_m\ge\eta\).  The first condition gives \(\|\Sigma_{\mathcal J,\mathcal J}^{-1}\|_{\rm op}\le s^{-2}\), and therefore \(0<\mathbf 1_{\mathcal J}^\top w =\mathbf 1_{\mathcal J}^\top\Sigma_{\mathcal J,\mathcal J}^{-1} \mathbf 1_{\mathcal J}\le k/s^2\), so that \((\bar\sigma s/\sqrt k)\,\mathbf 1_{\mathcal J}^\top w \le\sqrt k\,\bar\sigma/s\).  With \(\ell_0>0\) defined by \eqref{eq:common-level-margin}, it follows that
\begin{equation}
\label{eq:common-level-loadings}
    \ell_m
    \ge\eta\,\Bigl(
        \frac{\bar\sigma s/\sqrt k}{1+\sqrt k\,\bar\sigma/s}
       \Bigr)^{1/2}
    =\ell_0,
    \qquad m\in \mathcal J^c.
\end{equation}
By \eqref{eq:common-level-factor} and \eqref{eq:common-level-loadings}, \(\widetilde\Gamma_{mm}\ge\ell_m^2\ge\ell_0^2>0\) for every \(m\in \mathcal J^c\).  Hence \(H_0=\varnothing\) and \(H=\mathcal J^c=(\cA\cup\{i\})^c\), and \(\nu_B=1\) by Remark~\ref{rmk: H empty nu}.  Since \(\cR=\cA\), the set \(H\) is disjoint from \(\cA\), so \(H\cap\cA=\varnothing\) and \(H\setminus\cA=H\).  Thus \eqref{eq:common-level-factor} and \eqref{eq:common-level-loadings} are precisely \eqref{eq: signed factor condition} for the vector \(\ell\) and the margin \(\ell_0\).  The hypotheses of Corollary~\ref{cor:cert-CM-assumption-output} therefore hold in the cell \((i,\cA)\) with \(\cR=\cA\).  This proves part~\textnormal{(a)}.

In every cell the selected block has \(|\cR|=k-1\), so \(r_0=k-1\).  The mean bound in \eqref{eq:cert-uniform-mean-spectrum-volume} was verified above, the spectral bound is \eqref{eq:common-level-floor}, and \(\nu_B=1\) by part~\textnormal{(a)}.  Hence \eqref{eq:cert-uniform-mean-spectrum-volume} holds for \(\widetilde X\) with the constants \(M\), \(s\), and \(\rho=1\).  It remains to verify \eqref{eq:cert-uniform-covariance-condition} in the cells with \(H\ne\varnothing\).  For \(m\in H\),
\[
    \widetilde\Sigma^i_{mm}-\widetilde\Gamma_{mm}
    \le\widetilde\Sigma^i_{mm}
    =\widetilde\sigma_m^2
     -\frac{\widetilde\Sigma_{mi}^2}{\widetilde\sigma_i^2}
    \le\widetilde\sigma^2,
\]
so the quantity \(\bar\delta_H\) of Lemma~\ref{cor:cert-explicit-rates} for \(\widetilde X\) is at most \(\widetilde\sigma\).  By \eqref{eq:common-level-margin} and \eqref{eq:common-level-variance},
\[
    \frac1{\eta^2}
    \Bigl(1+\frac{\sqrt k\,\bar\sigma}{s}\Bigr)^2\ell_0^2
    =\frac{\bar\sigma s}{\sqrt k}
     \Bigl(1+\frac{\sqrt k\,\bar\sigma}{s}\Bigr)
    =\frac{\bar\sigma s}{\sqrt k}+\bar\sigma^2
    =\widetilde\sigma^2
    \ge\bar\delta_H\,\widetilde\sigma .
\]
This is \eqref{eq:cert-uniform-covariance-condition} for \(\widetilde X\), whose largest standard deviation is \(\widetilde\sigma\), with \(\eta^{-2}(1+\sqrt k\,\bar\sigma/s)^2\) in place of \(K\).  This constant is at least one because \(0<\eta\le1\).

By the above, the vector \(\widetilde X\) satisfies the hypotheses of Corollary~\ref{cor:cert-uniform-rate} with \(r_0=k-1\), \(\rho=1\), the constants \(M\) and \(s\), and \(\eta^{-2}(1+\sqrt k\,\bar\sigma/s)^2\) in place of \(K\).  That corollary and \eqref{eq:common-level-invariance} give, for every \(\varepsilon>0\),
\[
\begin{aligned}
    &\PP(X_{(1)}-X_{(k)}\le\varepsilon)
    =\PP(\widetilde X_{(1)}-\widetilde X_{(k)}\le\varepsilon)\\
    &\quad\le
    1\wedge
    \Biggl[
       (1+e^2)\varepsilon
       \Bigl(\sqrt{2\log(2p)}+2\sqrt{k-1}\Bigr)
       \frac{4(\widetilde\sigma+M)}{\eta^2s^2}
       \Bigl(1+\frac{\sqrt k\,\bar\sigma}{s}\Bigr)^2
    \Biggr]^{k-1}.
\end{aligned}
\]
Since \(\widetilde\sigma\le\sqrt2\,\bar\sigma\) by \eqref{eq:common-level-variance}, this is \eqref{eq:common-level-bound}.  The identity \(\PP(|\cN_\varepsilon|\ge k) =\PP(X_{(1)}-X_{(k)}\le\varepsilon)\) holds because \(|\cN_\varepsilon|\ge k\) if and only if \(X_{(k)}\ge X_{(1)}-\varepsilon\).  This proves part~\textnormal{(b)}.
\subsection{Proofs of Corollary~\ref{cor:residual-vector} and Example~\ref{ex:two-way-layout}}
\label{sec:proof-residual-vector}

\begin{proof}[Proof of Corollary~\ref{cor:residual-vector}]
Put \(t:=k\Pi_{\max}\in[0,1/4]\).  The matrix \(\Pi\) is symmetric and idempotent, hence positive semidefinite, so
\begin{equation}
\label{eq:residual-projection-entries}
    0\le\Pi_{jj}\le\Pi_{\max},
    \qquad
    \Pi_{j\ell}^2\le\Pi_{jj}\Pi_{\ell\ell}\le\Pi_{\max}^2,
    \qquad j,\ell\in[p].
\end{equation}
In particular, \(\sigma_j^2=\sigma_0^2(1-\Pi_{jj})\le\sigma_0^2\), so \(\bar\sigma\le\sigma_0\).

Fix \(\mathcal J\subseteq[p]\) with \(|\mathcal J|=k\).  The matrix \(\Pi_{\mathcal J,\mathcal J}\) is positive semidefinite, so its largest eigenvalue is at most its trace:
\[
    \lambda_{\max}(\Pi_{\mathcal J,\mathcal J})
    \le\sum_{j\in\mathcal J}\Pi_{jj}\le k\Pi_{\max}=t.
\]
Since \(\Sigma_{\mathcal J,\mathcal J} =\sigma_0^2(I_k-\Pi_{\mathcal J,\mathcal J})\), this gives
\begin{equation}
\label{eq:residual-floor}
    \lambda_{\min}(\Sigma_{\mathcal J,\mathcal J})
    \ge\sigma_0^2(1-t),
    \qquad
    \|(I_k-\Pi_{\mathcal J,\mathcal J})^{-1}\|_{\rm op}
    \le\frac1{1-t}.
\end{equation}
The first bound is the first condition in \eqref{eq:common-level-hypotheses} with \(s^2=\sigma_0^2(1-t)\).  Let \(m\in[p]\setminus\mathcal J\).  Then \(\Sigma_{m,\mathcal J}=-\sigma_0^2\Pi_{m,\mathcal J}\), and \eqref{eq:residual-projection-entries} gives \(\|\Pi_{m,\mathcal J}\|_2\le\sqrt k\,\Pi_{\max}\).  By the Cauchy--Schwarz inequality, \eqref{eq:residual-floor}, and \(\|\mathbf 1_{\mathcal J}\|_2=\sqrt k\),
\[
\begin{aligned}
    \Sigma_{m,\mathcal J}\Sigma_{\mathcal J,\mathcal J}^{-1}
    \mathbf 1_{\mathcal J}
    &=-\Pi_{m,\mathcal J}
      (I_k-\Pi_{\mathcal J,\mathcal J})^{-1}\mathbf 1_{\mathcal J}\\
    &\le\frac{\sqrt k\,\Pi_{\max}\sqrt k}{1-t}
    =\frac t{1-t}
    =1-\frac{1-2t}{1-t}.
\end{aligned}
\]
This is the second condition in \eqref{eq:common-level-hypotheses} with \(\eta=(1-2t)/(1-t)\).  Since \(0\le t\le1/4\) and \((1-2t)/(1-t)\) is decreasing in \(t\), we have \(2/3\le\eta\le1\) and \(s^2=\sigma_0^2(1-t)\ge3\sigma_0^2/4\).  This proves \eqref{eq:residual-constants}.  Together with \(\bar\sigma\le\sigma_0\), these bounds give
\[
    \frac1{\eta^2}\Bigl(1+\frac{\sqrt k\,\bar\sigma}{s}\Bigr)^2
     \le\frac94\Bigl(1+2\sqrt{k/3}\Bigr)^2,
    \qquad
    \frac{\sqrt2\,\bar\sigma+M}{s^2}
    \le\frac{4}{3\sigma_0}\Bigl(\sqrt2+\frac M{\sigma_0}\Bigr).
\]
Substituting these bounds into \eqref{eq:common-level-bound}, and using \(4\cdot(9/4)\cdot(4/3)=12\), gives \eqref{eq:residual-bound} with the constant \(c_k\) stated there.
\end{proof}

\begin{proof}[Verification of Example~\ref{ex:two-way-layout}]
Identify \(\RR^p\) with the space of \(p_1\times p_2\) tables, let \(\Pi_1\) be the linear map that replaces every entry of a table by the average of its column, and let \(\Pi_2\) be the map that replaces every entry by the average of its row.  Both maps are orthogonal projections, they commute, and \(\Pi_1\Pi_2\) replaces every entry by the average of the whole table.  Hence \(I_p-\Pi=(I_p-\Pi_1)(I_p-\Pi_2)\) is an orthogonal projection, where
\begin{equation}
\label{eq:two-way-projection}
    \Pi:=\Pi_1+\Pi_2-\Pi_1\Pi_2,
    \qquad
    (\Pi y)_{ab}
    =\bar y_{\cdot b}+\bar y_{a\cdot}-\bar y_{\cdot\cdot}.
\end{equation}
Thus \(\Pi\) is an orthogonal projection, and its range consists of additive tables.  Conversely, if \(y_{ab}=\alpha_a+\beta_b\), then \(I_p-\Pi_2\) annihilates the table \((\alpha_a)_{a,b}\), which is constant along rows, and \(I_p-\Pi_1\) annihilates the table \((\beta_b)_{a,b}\), which is constant along columns; since the two factors commute, \((I_p-\Pi)y=0\).  Hence \(\Pi\) is the orthogonal projection onto \(\mathcal L\), and \(X_{ab}=Y_{ab}-(\Pi Y)_{ab}\) has the form stated in the example.

The entry of \(\Pi_1\) in row \((a,b)\) and column \((a',b')\) is \(\II(b=b')/p_1\), and that of \(\Pi_2\) is \(\II(a=a')/p_2\).  Thus \(I_p-\Pi_1\) has the entries \((\II(a=a')-1/p_1)\,\II(b=b')\), and \(I_p-\Pi_2\) has the entries \(\II(a=a')\,(\II(b=b')-1/p_2)\).  The first matrix acts on the row index only and the second on the column index only, so their product \(I_p-\Pi\) has the entries \((\II(a=a')-1/p_1)(\II(b=b')-1/p_2)\), which gives \eqref{eq:two-way-covariance}.  For two distinct cells in the same row this entry is \(-(1-1/p_1)/p_2<0\), for two distinct cells in the same column it is \(-(1-1/p_2)/p_1<0\), and for two cells in different rows and different columns it is \(1/(p_1p_2)>0\).  The diagonal entries of \(\Pi\) are
\[
    \Pi_{(a,b),(a,b)}
    =\frac1{p_1}+\frac1{p_2}-\frac1{p_1p_2}
    =\frac{p_1+p_2-1}{p_1p_2},
\]
and their sum, the dimension of \(\mathcal L\), is \(p_1+p_2-1\).  If \(2\le k\le\min(p_1,p_2)/8\), then \(k\Pi_{\max}<k(1/p_1+1/p_2)\le2k/\min(p_1,p_2)\le1/4\), and Corollary~\ref{cor:residual-vector} applies.
\end{proof}

\section{Proofs of auxiliary results}
\label{app:auxiliary-claim-proofs}

This section proves Lemmas~\ref{lem:cert-support-gauge-properties}, \ref{lem:selected_order_moment}, \ref{lem:stieltjes-inverse}, \ref{lem:iid-near-maximal-count}, and \ref{lem:common-level-schur}.

\subsection{Proof of Lemma~\ref{lem:cert-support-gauge-properties}}\label{sec: proof lem:cert-support-gauge-properties}
For \(q\in\RR^H\), let \(\mathcal C(q)\) be the feasible set in \eqref{eq:cert-support-gauge}.  It is a closed subset of the finite-dimensional vector space \(\operatorname{range}(\Gamma_{H,H})\).  The map
\[
    \|s\|_{\Gamma_H}:=
    \|\Gamma_{H,H}^{\dagger/2}s\|_2,
    \qquad s\in \operatorname{range}(\Gamma_{H,H}),
\]
is a norm on \(\operatorname{range}(\Gamma_{H,H})\):  the kernel of \(\Gamma_{H,H}^{\dagger/2}\) is \(\ker(\Gamma_{H,H})=\operatorname{range}(\Gamma_{H,H})^\perp\), which intersects \(\operatorname{range}(\Gamma_{H,H})\) only at zero. Moreover, for \(s\in \operatorname{range}(\Gamma_{H,H})\),
\begin{equation}
\label{eq:proof-support-gauge-euclidean-control}
    s=\Gamma_{H,H}^{1/2}\Gamma_{H,H}^{\dagger/2}s,
    \qquad
    \|s\|_2
    \le\|\Gamma_{H,H}^{1/2}\|_{\rm op}\|s\|_{\Gamma_H}.
\end{equation}

If \(\kappa_H(q)<\infty\), choose \(s_n\in\mathcal C(q)\) such that \(\|s_n\|_{\Gamma_H}\downarrow\kappa_H(q)\). This sequence is bounded in \(\|\cdot\|_{\Gamma_H}\), hence bounded in Euclidean norm by \eqref{eq:proof-support-gauge-euclidean-control}. A subsequence converges to some \(s_*\in \operatorname{range}(\Gamma_{H,H})\).  Closedness of \(\mathcal C(q)\) gives \(s_*\in\mathcal C(q)\), and continuity gives \(\|s_*\|_{\Gamma_H}=\kappa_H(q)\).

Since \(0\in\mathcal C(0)\), \(\kappa_H(0)=0\). For \(a>0\), scaling the defining constraints by \(a\) gives
\[
    \mathcal C(aq)=a\mathcal C(q),
    \qquad
    \inf_{s\in a\mathcal C(q)}\|s\|_{\Gamma_H}
       =a\inf_{v\in\mathcal C(q)}\|v\|_{\Gamma_H},
\]
which proves \eqref{eq: positive homo}. If either term on the right side of \eqref{eq: subadd} is infinite, the claim is immediate.  Otherwise, let \(s_j\) attain \(\kappa_H(q_j)\). For \(m\in H\setminus\cA\), \((s_1+s_2)_m\ge(q_1+q_2)_m\), whereas for \(m\in H\cap\cA\), \((s_1+s_2)_m\le(q_1+q_2)_m\). Hence \(s_1+s_2\in\mathcal C(q_1+q_2)\), and the triangle inequality gives
\begin{align*}
    \kappa_H(q_1+q_2)
    &\le\|s_1+s_2\|_{\Gamma_H}\\
    &\le\|s_1\|_{\Gamma_H}+\|s_2\|_{\Gamma_H}
     =\kappa_H(q_1)+\kappa_H(q_2).
\end{align*}

\subsection{Proof of Lemma~\ref{lem:selected_order_moment}}\label{sec: proof lem:selected_order_moment}
Write
\[
    N_t^+:=\sum_{j=1}^p\mathbf 1(Z_j>t),
    \qquad
    N_t^-:=\sum_{j=1}^p\mathbf 1(Z_j<-t),
    \qquad t\ge0.
\]
The deterministic equivalences are
\[
    \{Z_{(k)}>t\}=\{N_t^+\ge k\},
    \qquad
    \{Z_{(k)}<-t\}=\{N_t^-\ge p-k+1\}.
\]
Markov's inequality and the Gaussian bound \(\overline\Phi(t)\le e^{-t^2/2}\), \(t\ge0\), give
\begin{align*}
    \PP(Z_{(k)}>t)
    &\le \frac{p\overline\Phi(t)}{k},\\
    \PP(Z_{(k)}<-t)
    &\le \frac{p\overline\Phi(t)}{p-k+1}.
\end{align*}
Because \(m_k\le k\) and \(m_k\le p-k+1\), it follows that
\begin{equation}
\label{eq:proof-selected-dependent-tail}
    \PP(|Z_{(k)}|>t)
    \le \frac{2p}{m_k}e^{-t^2/2}.
\end{equation}
Set
\[
    a:=\sqrt{2\log(2p/m_k)},
    \qquad
    W:=(|Z_{(k)}|-a)_+.
\]
For every \(u\ge0\), \eqref{eq:proof-selected-dependent-tail} yields
\[
    \PP(W>u)
    \le\frac{2p}{m_k}e^{-(a+u)^2/2}
    =e^{-au-u^2/2}
    \le e^{-u^2/2}.
\]
By Tonelli's theorem applied to \(W^s=\int_0^W s u^{s-1}\,du\),
\begin{align*}
    \EE W^s
    &=s\int_0^\infty u^{s-1}\PP(W>u)\,du\\
    &\le s\int_0^\infty u^{s-1}e^{-u^2/2}\,du
      =2^{s/2}\Gamma(s/2+1).
\end{align*}
The function \(v\mapsto v^{s/2}e^{-v/2}\) on \([0,\infty)\) is maximized at \(v=s\), where it equals \((s/e)^{s/2}\).  Hence
\[
    \Gamma(s/2+1)
    =\int_0^\infty v^{s/2}e^{-v}\,dv
    \le(s/e)^{s/2}\int_0^\infty e^{-v/2}\,dv
    =2(s/e)^{s/2},
\]
and therefore, with \(C_0:=2\sqrt{2/e}\),
\begin{equation}
\label{eq:proof-selected-gamma-bound}
    \{2^{s/2}\Gamma(s/2+1)\}^{1/s}
    \le2^{1/s}\sqrt{2s/e}
    \le C_0\sqrt s,
    \qquad s\ge1.
\end{equation}
Since \(|Z_{(k)}|\le a+W\), Minkowski's inequality now gives
\[
    \|1+|Z_{(k)}|\|_{L^s}
    \le1+a+\|W\|_{L^s}
    \le1+\sqrt{2\log(2p/m_k)}+C_0\sqrt s,
\]
which proves \eqref{eq:selected_order_moment_dependent}.

Suppose next that \(Z_1,\ldots,Z_p\) are independent.  If at least \(q\) specified exceedances occur, some \(q\)-element subset realizes them. The union bound, independence, and \(\binom pq\le(ep/q)^q\) therefore give
\begin{align*}
    \PP(Z_{(k)}>t)
    &\le\binom pk\overline\Phi(t)^k
      \le\left(\frac{ep}{k}\right)^k e^{-kt^2/2},\\
    \PP(Z_{(k)}<-t)
    &\le\binom p{p-k+1}\overline\Phi(t)^{p-k+1}\\
    &\le\left(\frac{ep}{p-k+1}\right)^{p-k+1}
      e^{-(p-k+1)t^2/2}.
\end{align*}
Put \(a:=\sqrt{2\log(ep/m_k)}\) and again let \(W=(|Z_{(k)}|-a)_+\).  For either \(q=k\) or \(q=p-k+1\), one has \(q\ge m_k\), and hence
\begin{align*}
    \left(\frac{ep}{q}\right)^q
    e^{-q(a+u)^2/2}
    &=\left(\frac{m_k}{q}\right)^q
      e^{-qau-qu^2/2}\\
    &\le e^{-m_ku^2/2}.
\end{align*}
Adding the two tail bounds yields
\begin{equation}
\label{eq:proof-selected-independent-tail}
    \PP(W>u)\le2e^{-m_ku^2/2},
    \qquad u\ge0.
\end{equation}
As before, Tonelli's theorem and \eqref{eq:proof-selected-independent-tail} give
\begin{align*}
    \EE W^s
    &=s\int_0^\infty u^{s-1}\PP(W>u)\,du\\
    &\le2s\int_0^\infty u^{s-1}e^{-m_ku^2/2}\,du
      =2\left(\frac2{m_k}\right)^{s/2}
      \Gamma(s/2+1),
\end{align*}
where the last equality follows from the substitution \(v=m_ku^2/2\).  By \eqref{eq:proof-selected-gamma-bound} and \(2^{1/s}\le2\),
\[
    \|W\|_{L^s}
    \le2^{1/s}m_k^{-1/2}\{2^{s/2}\Gamma(s/2+1)\}^{1/s}
    \le2C_0\sqrt{s/m_k}.
\]
Since \(|Z_{(k)}|\le a+W\), Minkowski's inequality gives
\[
    \|1+|Z_{(k)}|\|_{L^s}
    \le1+a+\|W\|_{L^s}
    \le1+\sqrt{2\log(ep/m_k)}+2C_0\sqrt{s/m_k}.
\]
This proves \eqref{eq:selected_order_moment_independent}, and both bounds of the lemma hold with \(C=2C_0\).

\subsection{Proof of Lemma~\ref{lem:stieltjes-inverse}}\label{sec:proof-stieltjes-inverse}
Put \(c:=\lambda_{\max}(A)>0\) and \(N:=cI_r-A\).  The off-diagonal entries of \(N\) are \(-A_{\ell j}\ge0\).  Its diagonal entries are \(c-A_{\ell\ell}\ge0\), because \(A_{\ell\ell}=e_\ell^\top Ae_\ell\le\lambda_{\max}(A)\).  Thus \(N\ge0\) entrywise.  Moreover, \(N\) is symmetric, and its eigenvalues are the numbers \(c-\lambda\), where \(\lambda\) ranges over the eigenvalues of \(A\).  They lie in \([0,c-\lambda_{\min}(A)]\), so
\[
    \|N\|_{\rm op}=c-\lambda_{\min}(A)<c.
\]
The Neumann series therefore converges in operator norm, and
\[
    A^{-1}
    =c^{-1}\bigl(I_r-c^{-1}N\bigr)^{-1}
    =\sum_{n=0}^{\infty}c^{-(n+1)}N^{n}.
\]
Every term of the series is entrywise nonnegative, which proves the claim.

\subsection{Proof of Lemma~\ref{lem:iid-near-maximal-count}}\label{sec:proof-iid-near-maximal-count}
We first prove \eqref{eq:iid-kth-location}.  Fix \(k\ge1\) and \(0<a<1\), and for \(p\ge\max(2,k)\) put
\[
    z_p^{\pm}:=(1\pm a)\sqrt{2\log p}.
\]
For every \(x\ge0\),
\begin{equation}
\label{eq:iid-elementary-tails}
    \phi(x+1)\le\overline\Phi(x)\le e^{-x^2/2}.
\end{equation}
The first inequality holds because \(\phi\) is decreasing on \([0,\infty)\), so that \(\overline\Phi(x)\ge\int_x^{x+1}\phi(y)\,dy\ge\phi(x+1)\).  The second is the Chernoff bound \(\overline\Phi(x)\le e^{-x^2}\,\EE e^{xZ_1}=e^{-x^2/2}\).

Since \(Z_{(k)}\le Z_{(1)}\), a union bound and the second inequality in \eqref{eq:iid-elementary-tails} give
\begin{equation}
\label{eq:iid-upper-deviation}
    \PP(Z_{(k)}>z_p^+)
    \le\PP(Z_{(1)}>z_p^+)
    \le p\,\overline\Phi(z_p^+)
    \le p^{1-(1+a)^2}
    =p^{-a(2+a)}.
\end{equation}

On the other hand, let \(S_p:=\#\{j\in[p]:Z_j>z_p^-\}\).  The inequality \(Z_{(k)}>z_p^-\) holds if and only if at least \(k\) of the variables \(Z_j\) exceed \(z_p^-\); that is,
\begin{equation}
\label{eq:iid-exceedance-identity}
    \{Z_{(k)}\le z_p^-\}=\{S_p\le k-1\}.
\end{equation}
The variable \(S_p\) has the binomial distribution with \(p\) trials and success probability \(\overline\Phi(z_p^-)\), so that \(\EE S_p=p\,\overline\Phi(z_p^-)\) and \(\Var(S_p)\le\EE S_p\). Since \((z_p^-+1)^2/2=(1-a)^2\log p+(1-a)\sqrt{2\log p}+1/2\), the first inequality in \eqref{eq:iid-elementary-tails} gives
\begin{equation}
\label{eq:iid-exceedance-mean}
    \EE S_p
    \ge p\,\phi(z_p^-+1)
    =\frac1{\sqrt{2\pi e}}
     \exp\bigl(a(2-a)\log p-(1-a)\sqrt{2\log p}\bigr).
\end{equation}
The right-hand side tends to infinity as \(p\to\infty\), because \(a(2-a)>0\) and \(\sqrt{\log p}=o(\log p)\).  Let \(p\) be so large that \(\EE S_p\ge2k\).  Then \(k-1<\EE S_p/2\), so that \(\{S_p\le k-1\}\subseteq\{|S_p-\EE S_p|\ge\EE S_p/2\}\), and Chebyshev's inequality gives
\begin{equation}
\label{eq:iid-lower-deviation}
    \PP(S_p\le k-1)
    \le\frac{4\Var(S_p)}{(\EE S_p)^2}
    \le\frac4{\EE S_p}.
\end{equation}

Therefore, by \eqref{eq:iid-upper-deviation}, \eqref{eq:iid-exceedance-identity}, and \eqref{eq:iid-lower-deviation}, for all sufficiently large \(p\),
\[
    \PP\left(\left|\frac{Z_{(k)}}{\sqrt{2\log p}}-1\right|>a\right) \le \PP(Z_{(k)}>z_p^+) + \PP(Z_{(k)}\le z_p^-)
    \le p^{-a(2+a)}+\frac4{\EE S_p},
\]
and the right-hand side tends to zero by \eqref{eq:iid-exceedance-mean}.  Since \(a\in(0,1)\) is arbitrary, this proves \eqref{eq:iid-kth-location}. Next, we turn to \eqref{eq:iid-count-limit}.  For \(\delta>0\), define
\[
    \Psi_\delta(y):=1-\frac{\overline\Phi(y+\delta)}
                          {\overline\Phi(y)},\qquad y\in\RR.
\]
The denominator is positive, and \(0\le\Psi_\delta\le1\).  There are almost surely no ties among the \(Z_j\).  For \(i\in[p]\) and \(A\subseteq\{i\}^c\) with \(|A|=k-1\), let \(F_{i,A}\) denote the cell in which \(Z_i=Z_{(k)}\) and \(\{j:Z_j>Z_{(k)}\}=A\).  Then
\begin{align*}
    \PP(F_{i,A})
    &=\int_{\RR}\phi(x)\,\Phi(x)^{p-k}\,\overline\Phi(x)^{k-1}\,dx,\\
    \PP\bigl(F_{i,A}\cap\{Z_{(1)}-Z_{(k)}\le\delta\}\bigr)
    &=\int_{\RR}\phi(x)\,\Phi(x)^{p-k}\,
       \{\Phi(x+\delta)-\Phi(x)\}^{k-1}\,dx\\
    &=\int_{\RR}\phi(x)\,\Phi(x)^{p-k}\,\overline\Phi(x)^{k-1}\,
       \Psi_\delta(x)^{k-1}\,dx.
\end{align*}
Summing over the cells gives the exact identity
\begin{equation}
\label{eq:iid-count-ratio-exact}
    \PP\bigl(\#\{j:Z_j\ge Z_{(1)}-\delta\}\ge k\bigr)
    =\PP(Z_{(1)}-Z_{(k)}\le\delta)
    =\EE(\Psi_{\delta}(Z_{(k)})^{k-1}).
\end{equation}
Since the derivative of \(u\mapsto\log\overline\Phi(y+u)\) is \(-\phi(y+u)/\overline\Phi(y+u)\),
\[
    \Psi_\delta(y)
    =1-\exp\left(-\int_0^\delta
            \frac{\phi(y+u)}{\overline\Phi(y+u)}\,du\right).
\]
The Gaussian Mills inequalities give \(\phi(y)/\overline\Phi(y)\sim y\) as \(y\to\infty\). Together with \eqref{eq:iid-kth-location}, they imply
\[
    \int_0^{\delta_p}
       \frac{\phi(Z_{(k)}+u)}{\overline\Phi(Z_{(k)}+u)}\,du
       \longrightarrow t
       \quad\text{in probability}.
\]
Hence \(\Psi_{\delta_p}(Z_{(k)})\to1-e^{-t}\) in probability. The integrand in \eqref{eq:iid-count-ratio-exact} is bounded by one, so its expectation converges to \((1-e^{-t})^{k-1}\).  This proves \eqref{eq:iid-count-limit}.

\subsection{Proof of Lemma~\ref{lem:common-level-schur}}\label{sec:proof-common-level-schur}
Write \(\mathbf 1\) for \(\mathbf 1_{\mathcal J}\) and put \(a:=\mathbf 1^\top w=\mathbf 1^\top \Sigma_{\mathcal J,\mathcal J}^{-1}\mathbf 1\).  Since \(\Sigma_{\mathcal J,\mathcal J}^{-1}\succ0\) and \(\mathbf 1\ne0\), \(a>0\).  The matrix \(\widetilde\Sigma_{\mathcal J,\mathcal J} =\Sigma_{\mathcal J,\mathcal J}+c^2\mathbf 1\mathbf 1^\top\) is the sum of a positive definite and a positive semidefinite matrix, so it is positive definite, and the Sherman--Morrison formula gives
\[
    \widetilde\Sigma_{\mathcal J,\mathcal J}^{-1}
    =\Sigma_{\mathcal J,\mathcal J}^{-1}
     -\frac{c^2}{1+c^2a}\,ww^\top.
\]
Moreover, \(\widetilde\Sigma_{\mathcal J^c,\mathcal J} =\Sigma_{\mathcal J^c,\mathcal J}+c^2\mathbf 1_{\mathcal J^c}\mathbf 1^\top\) and \(\widetilde\Sigma_{\mathcal J^c,\mathcal J^c}=\Sigma_{\mathcal J^c,\mathcal J^c}+c^2\mathbf 1_{\mathcal J^c}\mathbf 1_{\mathcal J^c}^\top\). Using \(\Sigma_{\mathcal J^c,\mathcal J}w=g\), \(\mathbf 1^\top\Sigma_{\mathcal J,\mathcal J}^{-1}=w^\top\), and \(\mathbf 1^\top w=a\), we obtain
\[
\begin{aligned}
    \widetilde\Sigma_{\mathcal J^c,\mathcal J}
    \widetilde\Sigma_{\mathcal J,\mathcal J}^{-1}
    &=\Sigma_{\mathcal J^c,\mathcal J}\Sigma_{\mathcal J,\mathcal J}^{-1}
      -\frac{c^2}{1+c^2a}\,gw^\top
      +c^2\mathbf 1_{\mathcal J^c}w^\top
      -\frac{c^4a}{1+c^2a}\,\mathbf 1_{\mathcal J^c}w^\top\\
    &=\Sigma_{\mathcal J^c,\mathcal J}\Sigma_{\mathcal J,\mathcal J}^{-1}
      +\frac{c^2}{1+c^2a}\,(\mathbf 1_{\mathcal J^c}-g)w^\top.
\end{aligned}
\]
Multiplying on the right by \(\widetilde\Sigma_{\mathcal J,\mathcal J^c} =\Sigma_{\mathcal J,\mathcal J^c}+c^2\mathbf 1\mathbf 1_{\mathcal J^c}^\top\), and using \(w^\top\Sigma_{\mathcal J,\mathcal J^c}=g^\top\) and \(\Sigma_{\mathcal J^c,\mathcal J}\Sigma_{\mathcal J,\mathcal J}^{-1}\mathbf 1=g\), gives
\[
\begin{aligned}
    \widetilde\Sigma_{\mathcal J^c,\mathcal J}
    \widetilde\Sigma_{\mathcal J,\mathcal J}^{-1}
    \widetilde\Sigma_{\mathcal J,\mathcal J^c}
    &=\Sigma_{\mathcal J^c,\mathcal J}\Sigma_{\mathcal J,\mathcal J}^{-1}
      \Sigma_{\mathcal J,\mathcal J^c}
      +c^2g\mathbf 1_{\mathcal J^c}^\top\\
    &\quad
      +\frac{c^2}{1+c^2a}\,
       (\mathbf 1_{\mathcal J^c}-g)(g+c^2a\mathbf 1_{\mathcal J^c})^\top.
\end{aligned}
\]
Subtracting this identity from \(\widetilde\Sigma_{\mathcal J^c,\mathcal J^c}=\Sigma_{\mathcal J^c,\mathcal J^c}+c^2\mathbf 1_{\mathcal J^c}\mathbf 1_{\mathcal J^c}^\top\), and writing \(c^2\mathbf 1_{\mathcal J^c}\mathbf 1_{\mathcal J^c}^\top-c^2g\mathbf 1_{\mathcal J^c}^\top =c^2(\mathbf 1_{\mathcal J^c}-g)\mathbf 1_{\mathcal J^c}^\top\), we find that the left-hand side of \eqref{eq:common-level-schur} equals
\[
    \Sigma_{\mathcal J^c,\mathcal J^c}
    -\Sigma_{\mathcal J^c,\mathcal J}\Sigma_{\mathcal J,\mathcal J}^{-1}
     \Sigma_{\mathcal J,\mathcal J^c}
    +\frac{c^2}{1+c^2a}\,
     (\mathbf 1_{\mathcal J^c}-g)
     \bigl\{(1+c^2a)\mathbf 1_{\mathcal J^c}-g-c^2a\mathbf 1_{\mathcal J^c}\bigr\}^\top,
\]
which is the right-hand side of \eqref{eq:common-level-schur}.

\end{document}